\documentclass[11pt]{amsart}
\usepackage[margin=1.4in]{geometry}
\usepackage{amsmath,amssymb,amsthm,mathtools}
\usepackage{microtype}
\usepackage{tikz}
\usetikzlibrary{arrows.meta}

\usepackage
{hyperref}
\mathtoolsset{showonlyrefs=false}
\hypersetup{pdftitle={A generalized Schwarz lemma and isoperimetric inequalities for clusters},
 pdfsubject={Harmonic maps, Ricci curvature, first moments, and weighted isoperimetry}}
\newtheorem{theorem}{Theorem}[section]
\newtheorem{maintheorem}{Theorem}[section]
\newtheorem{proposition}[theorem]{Proposition}
\newtheorem{lemma}[theorem]{Lemma}
\numberwithin{equation}{section}
\allowdisplaybreaks[1]
\theoremstyle{definition}
\newtheorem{definition}[theorem]{Definition}
\theoremstyle{plain}
\newtheorem{corollary}[theorem]{Corollary}
\newcommand{\firstproofpart}[2]{\textbf{#1.}\enspace\emph{#2}\par\nobreak}
\newcommand{\proofpart}[2]{\par\addvspace{.5\baselineskip}\noindent\firstproofpart{#1}{#2}}
\title{L\'evy--Gromov isoperimetric inequalities for clusters}

\date{\today}
\author[Lu]{Chenghang Lu}\address[C.L]{Math. Inst.\\
Uni. Freiburg\\
Ernst-Zermelo-Str.1\\
79104, Freiburg\\ Germany}
\email{chenghang.lu@math.uni-freiburg.de}
\thanks{C.L is supported by  DFG,  through
IRTG 3132 (Grant No.~545046569).}

\author[Wang]{Gaoming Wang}
\address[G.W]{Beijing Institute of Mathematical Sciences and Applications\\Huairou District\\101408\\Beijing\\China}
\email{wanggaoming@bimsa.cn}

\author[Wang]{Guofang Wang}
\address[G.W]
{Math. Inst.\\
Uni. Freiburg\\
Ernst-Zermelo-Str.1\\
79104, Freiburg\\ Germany}
\email{guofang.wang@math.uni-freiburg.de}

\author[Xia]{Chao Xia}
\address[C.X]
{School of Mathematical Sciences\\
Xiamen University\\
361005, Xiamen, P.R. China}
\email{chaoxia@xmu.edu.cn}
\thanks{C.X is supported by NSFC (Grant No. 12271449, 12671069, 12526203, 12526102) and the Natural Science Foundation of Fujian Province of China (Grant No. 2024J011008).}

\author[Zhang]{Xuwen Zhang}
	\address[X.Z]{Math. Inst.\\
Uni. Freiburg\\
Ernst-Zermelo-Str.1\\
79104, Freiburg\\ Germany}
\email{xuwen.zhang@math.uni-freiburg.de}

\begin{document}
\begin{abstract}
Let $I\colon\mathcal V_q\to\mathbb R$ denote the perimeter of the standard spherical $q$-cluster as a function of the chamber volume vector $v$. We prove a sharp Schwarz lemma: for any harmonic map $v$ from a complete $(n+1)$-manifold with $\mathrm{Ric}\ge -ng$ into $\mathcal V_q$,
\begin{equation*}
 -\sum_{i,j=1}^q \partial_{ij}I(v)\,\left<\nabla v_i,\nabla v_j\right>\le (n-1)I(v),
\end{equation*}
and  characterize the equality case. On hyperbolic space this implies a sharp first-moment inequality for measurable partitions of the sphere. As applications we establish generalized L\'evy--Gromov isoperimetric comparison theorems for clusters under positive Ricci lower bounds, under nonnegative Ricci lower bounds, and under Bakry--\'Emery Ricci lower bounds. These results recover the multi-bubble conjectures in $\mathbb S^n$, $\mathbb R^n$, and Gaussian space.

\end{abstract}
\maketitle
\tableofcontents

\section{Introduction}\label{sec:introduction}

Generalized Schwarz lemmas are maximum principles asserting that, under a lower Ricci curvature bound on the domain and an appropriate negativity condition on the target, holomorphic maps---and, more generally, harmonic maps---are nonexpanding for an appropriate geometric quantity. In Yau's Schwarz lemma, the Ricci assumption enters via a maximum principle on complete manifolds, while the target curvature appears through a Bochner identity for the energy density; see \cite{Yau,Royden} and, in the harmonic-map setting, \cite{GIP,Shen}. In the scalar case, sharp gradient estimates go back to Cheng--Yau \cite{RicciCY,LiWang}, and the corresponding rigidity was characterized by Li and Wang \cite{LiWang}.

In this paper the role of the target geometry is played by a function $I$ (in fact by its negative Hessian) on the volume simplex. Here  $I(v)$ is the perimeter of the standard spherical $q$-cluster with chamber-volume vector $v$. We prove a sharp Schwarz lemma for harmonic maps  from a complete manifold with  Ricci lower bound 
into this simplex (Theorem~\ref{thm:schwarz}) and characterize the equality case. 
As applications we  then prove sharp  isoperimetric inequalities for clusters
in the spirit of L\'evy--Gromov: cluster analogues of the L\'evy-Gromov isoperimetric inequality, of the Euclidean isoperimetric inequality under ${\rm Ric}\ge 0$ with Euclidean volume growth, and of the Bakry--Ledoux isoperimetric inequality (Theorems~\ref{thm:ricci-positive}, \ref{thm:ricci-zero}, and~\ref{thm:main}).

The main idea is to encode a partition by its volume vector.
On hyperbolic space, harmonic measure gives a canonical harmonic extension of the chamber indicator functions; assembling these $q$ extensions produces a harmonic map into the volume simplex. Theorem~\ref{thm:schwarz} shows that the composition with the model perimeter profile $I$ is a subsolution of $(\Delta+n-1)$, with a rigid equality case.

Let $n\ge2$ and $2\le q\le n+2$. Let $\mathbf{a}_1,\ldots,\mathbf{a}_q$ be the vertices of a
regular simplex spanning a $(q-1)$-plane $ W\subset\mathbb R^{n+1}$,  normalized by
\begin{equation}
\label{eq:simplex-sites}
 \sum_i \mathbf{a}_i=0,\qquad |\mathbf{a}_i-\mathbf{a}_j|=1\quad\forall i\ne j,\qquad
 W=\operatorname{span}\{\mathbf{a}_i-\mathbf{a}_q:i<q\}.
\end{equation}
Such a simplex exists precisely when $q\le n+2$, see below. 
Throughout, we use bold lowercase letters  to denote vectors in $W$.

The corresponding reference chambers on the unit sphere are given by
\begin{equation}\label{eq:reference-chambers}
 \mathcal C_i=\{\xi\in\mathbb S^n:\left<\mathbf{a}_i,\xi\right> < \left<\mathbf{a}_j,\xi\right>
                           \quad\forall j\ne i\}.
\end{equation}
A \emph{standard spherical cluster} is a M\"obius image of $(\mathcal C_i)_i$,
allowing both orientations. Its interfaces are pieces of round spheres meeting in
threes at $120^\circ$.
Set \begin{equation}\label{eq:volume-simplex}
 \mathcal V_q=\bigl\{v=(v_1,\dots, v_q) \in(0,\infty)^q:\textstyle\sum_i v_i=|\mathbb S^n|\bigr\}.
\end{equation}
For a standard spherical cluster $E=(E_i)_i$ with volume vector $v=(v_1,v_2,\dots, v_q)\in\mathcal V_q$,
define $I(v)$ by counting each interface once:
\begin{equation}\label{eq:spherical-model-area}
 v_i=|E_i|,\qquad
 I(v)=\tfrac12\sum_{i=1}^q\mathcal H^{n-1}(\partial E_i).
\end{equation}
The standard spherical cluster with prescribed volumes exists and is unique up to a
label-preserving isometry \cite[Corollary~10.12]{MN}. In Section~\ref{sec2} we
construct it for each $v\in\mathcal V_q$ and show that $I$ is smooth.

We work in the hyperboloid model
$\mathbb H^{n+1}=\{p=(p_0,\mathbf p)\in\mathbb R\times\mathbb R^{n+1}:p_0^2-|\mathbf p|^2=1,\ p_0>0\}$
with base point $o=(1,0)$ (Section~\ref{sec2}). The ideal boundary is identified
with $\mathbb S^n$ via the null rays $\mathbb R_+(1,\xi)$. For $p\in\mathbb
H^{n+1}$ let $\omega_p$ denote harmonic measure on $\mathbb S^n$ seen from $p$;
thus, for measurable $E\subset\mathbb S^n$, the function
$p\mapsto|\mathbb S^n|\,\omega_p(E)$ is the harmonic extension of
$|\mathbb S^n|\mathbf1_E$ (Lemma~\ref{lem:visual-transform}).

The slice
\[
 \mathbb H^{q-1}=\mathbb H^{n+1}\cap(\mathbb R\times W)
 =\{x=(x_0,\mathbf y):\mathbf y\in W,\ x_0=\sqrt{1+|\mathbf y|^2}\}
\]
is a totally geodesic copy of hyperbolic $(q-1)$-space through $o$; write
$g_{\mathbb H}$ for the induced metric. The map $p:W\to\mathbb H^{q-1}$,
$p(\mathbf y)=(\sqrt{1+|\mathbf y|^2},\mathbf y)$, is a diffeomorphism with
inverse the projection $\pi(x_0,\mathbf y)=\mathbf y$. Define the model volume
map $\Phi:W\to\mathcal V_q$ by
\begin{equation}\label{eq:model-volume-map}
 [\Phi(\mathbf{y})]_i=|\mathbb S^n|\,\omega_{p(\mathbf{y})}(\mathcal C_i),
 \qquad i=1,\dots,q,\quad \mathbf{y}\in W.
\end{equation}

Given a complete connected Riemannian manifold $(F^{n+2-q},g_F)$ (a point if
$q=n+2$), the corresponding \emph{model} over $F$ is
\begin{equation}\label{eq:schwarz-warped-model}
 M_F=\bigl(\mathbb H^{q-1}\times F,\ g_{\mathbb H}+\cosh^2(r)\,g_F\bigr),\quad
 r(x)=d_{\mathbb H}(o,x),\qquad
 v_F(x,\zeta)=\Phi(\pi(x)).
\end{equation}

We use the convention $\Delta={\rm div}\nabla$ for the Laplacian. For a smooth map
$v:M\to\mathcal V_q$, the constraint \eqref{eq:volume-simplex} implies
\begin{equation}\label{eq:volume-tangent}
 \sum_i dv_i=0,\qquad dv_x(T_xM)\subset\mathbf1^\perp,\qquad
 \mathbf1=(1,\ldots,1)\in\mathbb R^q,
\end{equation}
so in \eqref{eq:schwarz} below only the restriction of $D^2I$ to
$\mathbf1^\perp\times\mathbf1^\perp$ appears; in particular, it is independent
of how $I$ is extended off $\mathcal V_q$. We now have the following generalized Schwarz Lemma

\begin{maintheorem}
\label{thm:schwarz}
Let $n\ge2$ and let $(M^{n+1},g)$ be complete without boundary with
\begin{equation}\label{eq:schwarz-curvature}
 {\rm Ric}_M\ge-ng .
\end{equation}
If $2\le q\le n+2$ and $v:M\to\mathcal V_q$ is a harmonic map, then
\begin{subequations}
\begin{equation}\label{eq:schwarz}
 -\sum_{i,j=1}^q \partial_{ij}I(v)
       \left<\nabla v_i,\nabla v_j\right>\le(n-1)I(v),
\end{equation}
which is equivalent to
\begin{equation}\label{eq:schwarz-laplacian}
 (\Delta+n-1)(I\circ v) \ge0 .
\end{equation}
\end{subequations}
Suppose $M$ is connected. Equality holds in \eqref{eq:schwarz} at one point of
$M$ if and only if there exist a complete connected Riemannian manifold
$(F^{n+2-q},g_F)$ with
\begin{equation}\label{eq:fiber-bound}
 {\rm Ric}_F\ge-(n+1-q)g_F
\end{equation}
and an isometry $\iota:M_F\to M$ such that $v\circ\iota=v_F$, where $M_F$ and
$v_F$ are given  as in \eqref{eq:schwarz-warped-model}. Conversely, 
for every such $F$
the model $M_F$ is complete with ${\rm Ric}\ge-ng$,  $v_F$ is
harmonic, equality holds in \eqref{eq:schwarz} everywhere on $M_F$, and
$v_F(M_F)=\mathcal V_q$. 
For $q=n+2$ the fiber is just a point and $M$ is isometric to
$\mathbb H^{n+1}$. For $q=n+1$ condition \eqref{eq:fiber-bound} is empty.
\end{maintheorem}

The negeative Hessian $-D^2I$ is positive definite on $\mathbf1^\perp$ by
\eqref{eq:profile-hessian} below. As in Yau's Schwarz lemma, \eqref{eq:schwarz} thus
bounds the energy density of $v$,  measured using the Hessian metric $-D^2I$ on
$\mathcal V_q$.
The models include
$\mathbb H^{n+1}$ itself: for $F=\mathbb H^{n+2-q}$ write
$p=(x_0\zeta_0,\mathbf y,x_0\zeta')$ with $x=(x_0,\mathbf y)\in\mathbb H^{q-1}$
and $(\zeta_0,\zeta')\in\mathbb H^{n+2-q}$. Then $v(p)=\Phi(\mathbf y)$ records
the volumes of the reference chambers as seen from $p$.

The proof of  Theorem~\ref{thm:schwarz} 
is based on  a Bochner formula for  the map $\widehat v=\Phi^{-1}\circ v$.
We
express
$(-\Delta+n+1)$ applied to the deficit in \eqref{eq:schwarz} as a sum of
weighted squares, a Ricci term, and a quadratic form whose positivity is implied by
the Borell--Brascamp--Lieb inequality \cite{Borell75b,BL}
(Appendix~\ref{app:standard}). The Omori--Yau maximum principle then yields
\eqref{eq:schwarz}. In the equality case, $\widehat v$ solves an Obata-type system, which
forces the warped-product structure (Lemma~\ref{lem:schwarz-splitting};
cf.\ \cite[Theorems~5.4 and~5.6]{WY}).

 Two special cases are considered  in Section~\ref{sec:schwarz-analysis}. For two
chambers, i.e., $q=2$,  Theorem~\ref{thm:schwarz} becomes a sharp gradient estimate for
harmonic functions with values in $(0,1)$, improving the Cheng--Yau estimate
(Corollary~\ref{cor:scalar}). On $M=\mathbb H^{n+1}$, evaluated at a point for
the harmonic extension of an arbitrary measurable partition of $\mathbb S^n$,
it yields the moment inequality (Corollary~\ref{cor:moment}), a central step in
recent proofs of the critical case of the multi-bubble conjecture
\cite{Wang2,MB,Xu}.

\medskip

\noindent\textit{Isoperimetric inequalities for clusters.}
Three classical isoperimetric comparison theorems assume only a lower Ricci-curvature bound, and in each case the extremizers are explicit subsets of a model space: spherical caps in $\mathbb S^n$ under ${\rm Ric}\ge(n-1)g$ (L\'evy--Gromov), Euclidean balls in $\mathbb R^n$ under ${\rm Ric}\ge0$ together with Euclidean volume growth, and half-spaces in Gaussian space under a positive lower bound on the Bakry--\'Emery Ricci tensor (Bakry--Ledoux). As applications of the generaliezed Schwarz lemma, we prove 
cluster analogues of all three, using the standard clusters in the corresponding model spaces as comparison objects, and we include rigidity in the equality cases.

A $q$-cluster $\Omega=(\Omega_i)_{i=1}^q$ is a labelled measurable partition, understood up to null sets. In the unweighted setting we assume each chamber has finite perimeter in $M$. On a (compact or noncompact) Riemannian manifold $(M^n,g)$ we count each interface exactly once by
\begin{equation}\label{eq:cluster-perimeter}
 P(\Omega)=\frac12\sum_{i=1}^q\operatorname{Per}_M(\Omega_i).
\end{equation}

\smallskip
\noindent\textit{The L\'evy--Gromov inequality for clusters.}
When the Ricci lower bound is positive,
the comparison objects are the standard spherical clusters,
with perimeter $I(v)$ given by \eqref{eq:spherical-model-area}.

\begin{maintheorem}[L\'evy--Gromov inequality for clusters]\label{thm:ricci-positive}
Let $n\ge2$ and $2\le q\le n+2$. Let $(M^n,g)$ be a smooth, complete,
connected Riemannian manifold without boundary. Let $\kappa>0$ and
let $\Omega$ be a $q$-cluster on $M$. Suppose that
\begin{equation}\label{eq:positive-data}
 |M|=|\mathbb S^n|,\qquad
 {\rm Ric}_M\ge(n-1)\kappa g,\qquad
 v=(|\Omega_i|)_{i=1}^q\in\mathcal V_q .
\end{equation}
Then
\begin{equation}\label{eq:ricci-partitions}
 P(\Omega)\ge\sqrt\kappa\,I(v).
\end{equation}
Equality holds if and only if $\kappa=1$ and an isometry
$M\to\mathbb S^n$ carries $\Omega$ to a standard spherical cluster
label by label up to null sets.
\end{maintheorem}

For $c>0$ the relevant scaling relations are
\begin{equation}\label{eq:metric-scaling}
 dV_{c^2g}=c^n dV_g,\qquad
 \operatorname{Per}_{c^2g}(E)=c^{n-1}\operatorname{Per}_g(E),\qquad
 {\rm Ric}_{c^2g}={\rm Ric}_g .
\end{equation}
In particular, a bound ${\rm Ric}_g\ge (n-1)g$ rescales to
${\rm Ric}_{c^2g}\ge (n-1)c^{-2}(c^2g)$. If ${\rm Ric}_g\ge(n-1)g$, we may
normalize the total volume by choosing $c=(|\mathbb S^n|/|M|)^{1/n}$. Then the
metric $c^2g$ satisfies \eqref{eq:positive-data} with $\kappa=c^{-2}$ for every
cluster with positive chamber volumes. Dividing \eqref{eq:ricci-partitions} for
$c^2g$ by $c^{n-1}|M|$ yields
\[
 \frac{P(\Omega)}{|M|}\ge\frac{1}{|\mathbb S^n|}\, I\Bigl(\frac{|\mathbb S^n|}{|M|}\,v\Bigr),
\]
with equality only for standard clusters on the unit round sphere. Conversely,
under \eqref{eq:positive-data} we apply this normalized inequality to the
rescaled metric $\kappa g$: the volume fractions are unchanged, while
$P(\Omega)/|M|$ is multiplied by $\kappa^{-1/2}$, giving
\eqref{eq:ricci-partitions}.

For $q=2$, Theorem~\ref{thm:ricci-positive} reduces to the classical L\'evy--Gromov inequality, comparing the perimeter of a set in a closed manifold with ${\rm Ric}\ge(n-1)g$ to that of a spherical cap with the same volume fraction \cite{Levy,Schmidt43,Gromov}. The rigidity statement is consistent with the characterization of equality via spherical suspensions \cite{CM17}, together with Cheng's maximal diameter theorem \cite{Cheng75}. Versions in weighted and synthetic settings appear, for instance, in \cite{Bayle,MilmanJEMS,CM17}.

\smallskip

\noindent\textit{Generalized L\'evy--Gromov inequality for clusters.}
For a complete connected noncompact manifold with ${\rm Ric}_M\ge0$,
Bishop--Gromov comparison yields the asymptotic volume ratio
\begin{equation}\label{eq:asymptotic-volume-ratio}
 \theta=\lim_{r\to\infty}\frac{|B_r(x)|}{\omega_n r^n}\in[0,1],
 \qquad \omega_n=|B_1^{\mathbb R^n}|,
\end{equation}
which is independent of $x$.

In this case we consider  \emph{standard Euclidean cluster}, which  is the stereographic image of a standard
spherical cluster, with projection pole in the last chamber. Write $E$ for such
a Euclidean cluster and, for its finite volumes $w$, set
\begin{equation}\label{eq:euclidean-model-area}
 w=(|E_i|)_{i<q}\in(0,\infty)^{q-1},\qquad I_{\mathbb R^n}(w)=P(E).
\end{equation}
Proposition~\ref{prop:euclid-profile} below proves that this definition is
well-posed, i.e.
$I_{\mathbb R^n}(w)$ exists and does not depend on the choice of $E$.

We have a generalized   L\'evy--Gromov inequality for clusters.

\begin{maintheorem}
\label{thm:ricci-zero}
Let $n\ge2$ and $2\le q\le n+2$. Let $(M^n,g)$ be a smooth, complete,
connected noncompact Riemannian manifold without boundary. Suppose
that $\Omega$ is a $q$-cluster and
\begin{equation}\label{eq:flat-data}
 {\rm Ric}_M\ge0,\qquad \theta>0,\qquad
 w=(|\Omega_i|)_{i<q}\in(0,\infty)^{q-1},\qquad |\Omega_q|=\infty .
\end{equation}
Then
\begin{equation}\label{eq:ricci-zero}
 P(\Omega)\ge\theta^{1/n}I_{\mathbb R^n}(w).
\end{equation}
Equality holds if and only if an isometry $M\to\mathbb R^n$ carries
$\Omega$ to a standard Euclidean cluster label by label up to null sets.
For fixed $M$ and $q$ the coefficient is optimal as the finite volumes vary,
\begin{equation}\label{eq:horn-best-constant}
 \inf_{\Omega}\frac{P(\Omega)}
 {I_{\mathbb R^n}(|\Omega_1|,\ldots,|\Omega_{q-1}|)}=\theta^{1/n},
\end{equation}
where the infimum runs over all $q$-clusters on $M$ with
$0<|\Omega_i|<\infty$ for every $i<q$.
\end{maintheorem}

For $q=2$, \eqref{eq:ricci-zero} is the sharp isoperimetric inequality on complete noncompact manifolds with ${\rm Ric}\ge0$ and asymptotic volume ratio $\theta>0$, with rigidity in the equality case; see \cite{AFM20,FM22,Brendle,BK,APPS24,CMan} and the references therein.

 Theorems~\ref{thm:ricci-positive}
and~\ref{thm:ricci-zero} are proved in Section 4. After rescaling, we nay assume 
$\mathrm{Ric}_N\ge(n-1)kg_N$ with $k\in\{0,1\}$. Put $h(t)=\sinh t$ for $k=1$
and $h(t)=t$ for $k=0$. By \eqref{eq:un-conjugate}, the manifold
$\mathcal X=((0,\infty)\times N,h^{-2}(dt^2+g_N))$ satisfies
$\mathrm{Ric}_{\mathcal X}\ge-ng_{\mathcal X}$. For $N=\mathbb S^n$ this is
$\mathbb H^{n+1}$ with one point removed, and for $N=\mathbb R^n$ it is the upper
half-space. Using the  Green kernel  we extend the chambers to a harmonic map $v:\mathcal X\to\mathcal V_q$. When $k=0$, completeness allows us to apply
Theorem~\ref{thm:schwarz}; when $k=1$,  $\mathcal X$  is not complete. We use  a barrier argument to obtain the same
estimate (Lemma~\ref{lem:un-sign}). Proposition~\ref{prop:un-main} is a local
perimeter identity: the flux of $I(v)$ through the slices $\{t\}\times N$ converges to the perimeter measure of $\Omega$ as $t\downarrow0$, while the Schwarz deficit enters with a favorable sign. Sending $t\to\infty$ then produces the desired comparison, with the Euclidean constant $\theta^{1/n}$ arising from blow-down. In particular, for $N=\mathbb S^n$ the map $v$ tracks the chamber volumes along the M\"obius orbit of the cluster, as in \cite{Wang2,MB,Xu}. Our argument avoids any appeal to existence or regularity of minimizing clusters.

\smallskip

\noindent\textit{The Bakry--Ledoux isoperimetric inequality.}
For $f\in C^\infty(M)$ consider the weighted probability measure
\begin{equation}\label{eq:weighted-volume}
 d\mu=e^{-f}dV_g,
\end{equation}
with $\mu(M)=1$.
The weighted perimeter of a cluster and its volume vector are
\begin{equation}\label{eq:weighted-per}
 \begin{aligned}
 P_\mu(\Omega)&=\frac12\sum_i\operatorname{Per}_\mu(\Omega_i),\qquad
 \mu(\Omega)=(\mu(\Omega_i))_{i=1}^q,\\
 \operatorname{Per}_\mu(E)&=\sup_{|X|\le1}\int_E
 \bigl({\rm div}X-\left<\nabla f,X\right>\bigr)\,d\mu ,
 \end{aligned}
\end{equation}
with $X\in C_c^\infty(M,TM)$. In this setting the finiteness
condition on each chamber is $\operatorname{Per}_\mu(\Omega_i)<\infty$.
Write $|D\mathbf1_E|_\mu$ for the corresponding
variation measure.

Let $\gamma$ be the standard Gaussian probability on $\mathbb R^{q-1}$.
A standard simplicial cluster is a Voronoi partition of $\mathbb R^{q-1}$
generated by the vertices of a regular simplex. Its Gaussian perimeter
at prescribed probabilities $v\in\Delta_q^\circ$ is denoted by $I_q(v)$, where
\begin{equation}\label{eq:gauss-simplex}
 \Delta_q^\circ=\{v\in[0,1]^q:\textstyle\sum_i v_i=1, v_i>0 \, \forall \,  i\}.
\end{equation}
See Section~\ref{sec:parabolic-heat}. Comparing with \eqref{eq:volume-simplex}, $\mathcal V_q=|\mathbb S^n|\,\Delta_q^\circ$:
both are the open simplex of positive vectors with prescribed sum,
normalized to the volume of $\mathbb S^n$ for the spherical model and to
total probability $1$ in the Gaussian setting.

We generalize the Bakry-Ledoux isoperimetric inequality to clusters
\begin{maintheorem}
\label{thm:main}
Let $(M^n,g,\mu)$ be a smooth complete connected weighted probability
manifold without boundary as in \eqref{eq:weighted-volume}. Suppose that for some $\rho>0$,
\begin{equation}\label{eq:weighted-curvature}
 {\rm Ric}_f:={\rm Ric}+\nabla^2 f\ge\rho g .
\end{equation}
For every $q\ge2$ and every $q$-cluster $\Omega$ with
$\mu(\Omega)\in\Delta_q^\circ$,
\begin{equation}\label{eq:main}
 P_\mu(\Omega)\ge\sqrt{\rho}\,I_q(\mu(\Omega)).
\end{equation}
Equality holds if and only if there is a measure-preserving isometry
\begin{equation}\label{eq:gauss-split}
 (M,g,\mu)\simeq
 (\mathbb R^{q-1}\times N_0,\,g_{\mathrm{Eucl}}+g_{N_0},\,
     \gamma_\rho^{\mathbf y_0}\otimes\mu_{N_0})
\end{equation}
carrying $\Omega_i$ to $C_i\times N_0$ up to null sets for every $i$.
Here $C$ is a standard simplicial cluster and $\gamma_\rho^{\mathbf y_0}$
is the Gaussian probability with mean $\mathbf y_0$ and covariance
$\rho^{-1}{\rm Id}$,
\begin{equation}\label{eq:gaussian-factor-density}
 d\gamma_\rho^{\mathbf y_0}(\mathbf y)
 =\left(\frac{\rho}{2\pi}\right)^{(q-1)/2}
 e^{-\rho|\mathbf y-\mathbf y_0|^2/2}\,d\mathbf y .
\end{equation}
The factor $(N_0,g_{N_0},\mu_{N_0})$ is a complete connected weighted
probability manifold, possibly a point, satisfying
\begin{equation}\label{eq:gaussian-complement}
 d\mu_{N_0}=e^{-f_{N_0}}dV_{N_0},\qquad
 {\rm Ric}_{f_{N_0}}\ge\rho g_{N_0}.
\end{equation}
In particular, the inequality is strict if $q>n+1$.
\end{maintheorem}

For $q=2$, \eqref{eq:main} is the Bakry--Ledoux isoperimetric comparison under ${\rm Ric}_f\ge\rho>0$, with Gaussian half-spaces as extremizers \cite{ST,Borell75,CK01,BL96,BGL14}. Our Theorem~\ref{thm:main} extends this comparison (and the rigidity/splitting phenomenon) to arbitrary $q$-clusters.

In Gauss space with $q\le n+1$, Theorem~\ref{thm:main} is the Gaussian
multi-bubble theorem of Milman and Neeman \cite{MNG}, including uniqueness. For
a measure $e^{-W}dx$ on $\mathbb R^n$ with $\nabla^2W\ge\rho{\rm Id}$ and
$q\le n+1$, Milman and Neeman deduced \eqref{eq:main} from the Gaussian case
by Caffarelli's contraction theorem \cite[Theorem~12.7]{MNG}, without the
equality case, and noted that their method does not apply to such measures
directly. We remark that Theorem~\ref{thm:main} holds on every weighted manifold with
${\rm Ric}_f\ge\rho>0$ and for every $q$.

For the proof we first replaces harmonic extension by the heat flow $P_t$
of the weighted Laplacian, as in \cite{BL96}. Then we prove a parabolic Schwarz lemma
(Lemma~\ref{thm:parabolic}), which bounds the gradient of $P_t(\mathbf 1_{\Omega_i})_i$
by the Gaussian profile; for $q=2$ it is a consequence of the reverse local
Gaussian isoperimetric inequality of Bakry and Ledoux \cite[Proposition~8.6.1]{BGL14}. 
The mechanism is again an identity with boundary terms: we evolve indicator functions by the heat flow, control the gradient by a parabolic Schwarz lemma, and read off the perimeter comparison from the $t\downarrow0$ and $t\to\infty$ limits, yielding \eqref{eq:main}.

\smallskip

\noindent\textit{Multi-bubble problems.}\label{subsec:multibubble.}
The multi-bubble problem asks for the least perimeter needed to enclose and separate $q-1$ prescribed volumes in $\mathbb R^n$, or to partition $\mathbb S^n$ or Gaussian space into $q$ chambers of prescribed measures. A guiding conjecture, due to Sullivan, is that the standard clusters are minimizers in $\mathbb R^n$ \cite[Problem~2]{SM}; see \cite{MN,MNG,Wang1,Wang2,MB,Xu} and \cite[\S1]{MB} for background and history. On the model spaces, our comparison theorems (Theorems~\ref{thm:ricci-positive}, \ref{thm:ricci-zero}, and~\ref{thm:main}) recover these multi-bubble results; see Corollary~\ref{cor:multibubble} in Section~\ref{sec:multibubble}.

\smallskip

From the proofs, one could see that the results obtained in the paper can be generalized to $CD(K, N)$ spaces, which we do not pursue here.

\medskip

\noindent\textit{Organization of the paper.}
In Section~\ref{sec2} we construct standard spherical clusters in Lorentz coordinates, introduce volume coordinates $\mathbf z=\Phi^{-1}(w)$, and establish the relevant model identities. 
The Bochner formulas and the proof of Theorem~\ref{thm:schwarz} 
are given in Section~\ref{sec:schwarz-analysis}, together with Corollaries~\ref{cor:scalar} and~\ref{cor:moment}. 
In Section~\ref{sec:ricci-zero}  we prove Theorems~\ref{thm:ricci-positive} and~\ref{thm:ricci-zero} and show the optimality of $\theta^{1/n}$. 
In Section~\ref{sec:gaussian} we prove the parabolic Schwarz lemma and Theorem~\ref{thm:main}. In Section~\ref{sec:multibubble}  we deduce the multi-bubble theorems. Appendix~\ref{app:kernels} contains kernel and heat semigroup estimates, while Appendix~\ref{app:standard} collects the positivity statements needed in both Bochner arguments, as well as a splitting lemma and a maximum principle.

\medskip

\noindent\textbf{AI disclosure.}
A publicly available LLM was used for proof exploration, literature search, and editing help.
The authors verify the correctness of all proofs and  take full responsibility for the paper.

\section{Preliminaries}\label{sec2}

We denote by $\langle\cdot,\cdot\rangle$ and $|\cdot|$ the inner product and norm induced by the ambient Euclidean or Riemannian metric. We write $D$ and $D^2$ for the first and second Euclidean derivatives. On a Riemannian manifold, for a function $u$ we write $du$, $\nabla u$, $\nabla^2u$, and $\Delta u$ for its differential, gradient, Hessian, and Laplacian. For a measurable set $E$ we write $|E|$ for its volume, and $\mathcal H^k$ for $k$-dimensional Hausdorff measure.

\subsection{Visual measures on the sphere at infinity}

We work in Minkowski space $\mathbb R^{1,n+1}$ with Lorentzian inner product
\begin{equation}\label{eq:lorentz-product}
\langle X,Y\rangle_L=-X_0Y_0+\langle \mathbf X,\mathbf Y\rangle,
\end{equation}
for $X=(X_0,\mathbf X)$ and $Y=(Y_0,\mathbf Y)\in\mathbb R^{1,n+1}$. We use the hyperboloid model
\begin{equation}\label{eq:lorentz-hyperboloid}
\mathbb H^{n+1}=\{p=(p_0,\mathbf p)\in\mathbb R^{1,n+1}:p_0^2-|\mathbf p|^2=1,\ p_0>0\},
\end{equation}
whose induced metric has sectional curvature $-1$, and we fix $o=(1,0)$ as base point.

The future light cone is
\begin{equation}\label{eq:future-null-cone}
\mathcal N^+
:=\{X\in\mathbb R^{1,n+1}:\langle X,X\rangle_L=0,\ X_0>0\}.
\end{equation}
By \eqref{eq:lorentz-product}, every $X\in\mathcal N^+$ satisfies $|\mathbf X|=X_0>0$. It therefore admits the unique representation
\begin{equation}\label{eq:null-ray-representative}
 X=\lambda\ell_\xi,\qquad \ell_\xi:=(1,\xi),\qquad \lambda=X_0,\qquad \xi=\mathbf X/X_0\in\mathbb S^n,
\end{equation}
and we write $[X]:=\mathbb R_{>0}X$ for the corresponding ray.

For $p\in\mathbb H^{n+1}$ let $d\sigma_p$ be the round measure on the unit tangent sphere $S_p\mathbb H^{n+1}$. The geodesic with initial velocity $u\in S_p\mathbb H^{n+1}$ is
\begin{equation}\label{eq:geodesic-null-limit}
 \gamma_{p,u}(t)=\cosh t\,p+\sinh t\,u,\qquad \lim_{t\to\infty}2e^{-t}\gamma_{p,u}(t)=p+u.
\end{equation}
The limit in \eqref{eq:geodesic-null-limit} has nonnegative time component. Since $\langle p+u,p+u\rangle_L=0$ and $\langle p,p+u\rangle_L=-1$, it is a nonzero null vector, hence $p+u\in\mathcal N^+$. For two such rays, write $p_i+u_i=\lambda_i\ell_{\xi_i}$ as in \eqref{eq:null-ray-representative}. Using the distance formula,
\begin{align*}
\cosh d(\gamma_{p_1,u_1}(t),\gamma_{p_2,u_2}(t))
&=-\langle\gamma_{p_1,u_1}(t),\gamma_{p_2,u_2}(t)\rangle_L\\
&=\tfrac14 e^{2t}\lambda_1\lambda_2\bigl(1-\langle\xi_1,\xi_2\rangle\bigr)+O(1).
\end{align*}
Thus the rays remain at bounded distance exactly when $\xi_1=\xi_2$. In \eqref{eq:geodesic-null-limit}, taking $p=o$ and $u=(0,\xi)$ gives $p+u=\ell_\xi$. Hence every future null ray occurs exactly once among
geodesic rays from $o$, which implies the identification
\begin{equation}\label{eq:ideal-boundary-rays}
\partial_\infty\mathbb H^{n+1}
=\mathcal N^+/\mathbb R_{>0}\simeq\mathbb S^n,\quad
[\ell_\xi]\longmapsto\xi .
\end{equation}
Under \eqref{eq:ideal-boundary-rays}, writing $u=(u_0,\mathbf u)$ gives the map
\begin{equation}\label{eq:visual-endpoint-map}
\pi_p:S_p\mathbb H^{n+1}\longrightarrow\mathbb S^n,\quad
\pi_p(u)=[p+u]
=\frac{\mathbf p+\mathbf u}{p_0+u_0}.
\end{equation}
We now define the visual probability measure at $p$ as the pushforward
\begin{equation}\label{eq:visual-pushforward}
\omega_p
:=(\pi_p)_\#\left(\frac{d\sigma_p}{|\mathbb S^n|}\right),
\end{equation}
and clearly $\omega_p(\mathbb S^n)=1$.

If $\pi_p(u)=\xi$, then \eqref{eq:visual-endpoint-map} gives $p+u=\lambda\ell_\xi$ and hence
\begin{equation}\label{eq:visual-ray-scale}
 1=-\langle p,p+u\rangle_L=\lambda\bigl(p_0-\langle \mathbf p,\xi\rangle\bigr).
\end{equation}
Since $p_0>|\mathbf p|$, this determines a smooth positive function $\lambda=\lambda(\xi)$. Conversely, \eqref{eq:visual-ray-scale} yields
\begin{equation}\label{eq:visual-inverse}
 u=\lambda\ell_\xi-p,\qquad \langle p,u\rangle_L=0,\qquad \langle u,u\rangle_L=1.
\end{equation}
Thus $\pi_p$ is a diffeomorphism with inverse $\xi\mapsto\lambda\ell_\xi-p$.

For $v\in T_\xi\mathbb S^n$ we have $\langle\ell_\xi,\ell_\xi\rangle_L=\langle\ell_\xi,(0,v)\rangle_L=0$. Differentiating \eqref{eq:visual-inverse} gives
\begin{equation}\label{eq:visual-inverse-differential}
 d(\pi_p^{-1})_\xi[v]=d\lambda_\xi[v]\,\ell_\xi+\lambda(0,v),\qquad |d(\pi_p^{-1})_\xi[v]|^2=\lambda^2|v|^2.
\end{equation}
In particular, the Jacobian of $\pi_p^{-1}$ equals $\lambda^n$. Changing variables in \eqref{eq:visual-pushforward} and using \eqref{eq:visual-ray-scale} yields
\begin{equation}\label{eq:visual-measure}
 d\omega_p(\xi)=\frac{K(p,\xi)^n}{|\mathbb S^n|}\,d\sigma(\xi),
\end{equation}
where $K(p,\xi):=\bigl(p_0-\langle \mathbf p,\xi\rangle\bigr)^{-1}$.

Now we let $A$ be any future-preserving linear Lorentz isometry of $\mathbb R^{1,n+1}$.
Since $A\mathcal N^+=\mathcal N^+$ and $A(\lambda X)=\lambda AX$ for $\lambda>0$,
$A$ sends each future null ray $[X]$ to $[AX]$.
Under \eqref{eq:ideal-boundary-rays}, this action induces a map $T_A:\mathbb S^n\to\mathbb S^n$.
If $A\ell_\xi=(X_0,\mathbf X)$, then $X_0=|\mathbf X|>0$. Normalizing the time coordinate to one as in \eqref{eq:null-ray-representative} gives
\begin{equation}\label{eq:lorentz-boundary-action}
T_A\xi
=[A\ell_\xi]=\frac{\mathbf X}{X_0},\qquad
A\ell_\xi
=X_0\ell_{T_A\xi}.
\end{equation}
As $A$ varies, the maps $T_A$ are precisely the M\"obius transformations of $\mathbb S^n$ of either orientation, cf. \cite[Section 10.1]{MN}.

\begin{lemma}\label{lem:visual-transform}
For a measurable set $E\subset\mathbb S^n$ put
\begin{equation}\label{eq:visual-volume-definition}
 v_E(p)=|\mathbb S^n|\,\omega_p(E).
\end{equation}
For every future-preserving Lorentz isometry $A$, we have 
\begin{equation}\label{eq:visual-equivariance}
\Delta v_E
=0, \qquad  v_{T_A E}(Ap)
=v_E(p).
\end{equation}
If $Ap=o$, then
\begin{align}
 A\nabla v_E(p)&=\left(0,n\int_{T_A E}x\,d\sigma(x)\right),\label{eq:visual-first-moment}\\
 A\ell_\xi&=K(p,\xi)^{-1}\ell_{T_A\xi}\quad\forall\xi\in\mathbb S^n.\label{eq:visual-null-factor}
\end{align}
For $\eta\in\mathbb S^n$, the visual measures satisfy
\begin{equation}\label{eq:visual-boundary-limit}
\omega_p\rightharpoonup\delta_\eta\quad\text{as }p_0\to\infty,\quad \mathbf p/p_0\to\eta.
\end{equation}
\end{lemma}

\begin{proof}
\firstproofpart{Step 1}{Harmonicity and boundary values}
For a constant vector $u\in\mathbb R^{1,n+1}$ and $X\in T_p\mathbb H^{n+1}$,
tangential projection and differentiation give
\begin{equation}\label{eq:lorentz-linear-hessian}
\begin{aligned}
\nabla\langle u,p\rangle_L
&=u^\top
=u+\langle u,p\rangle_L\,p,\\
\nabla_X\nabla\langle u,p\rangle_L
&=\bigl(\langle u,X\rangle_L\,p+\langle u,p\rangle_L\,X\bigr)^\top
=\langle u,p\rangle_L\,X.
\end{aligned}
\end{equation}
For fixed $\xi$, the definition of $K$ and \eqref{eq:lorentz-product} give
\begin{equation}\label{eq:visual-lorentz-kernel}
 K(p,\xi)^{-1}=\langle-\ell_\xi,p\rangle_L.
\end{equation}
For constant vectors $u,w$, the projection formula in \eqref{eq:lorentz-linear-hessian} yields
\begin{equation}\label{eq:tangent-lorentz-pairing}
\langle u^\top,w^\top\rangle_L
=\langle u,w\rangle_L+\langle u,p\rangle_L\,\langle w,p\rangle_L.
\end{equation}
Taking $u=w=-\ell_\xi$ in \eqref{eq:tangent-lorentz-pairing} and using \eqref{eq:lorentz-linear-hessian}  we have
\[
|\nabla(K^{-1})|^2=K^{-2},\quad
\Delta(K^{-1})=(n+1)K^{-1}.
\]
By the chain rule we obtain
\begin{equation}\label{eq:visual-kernel-harmonic}
\begin{aligned}
\Delta(K^n)
&=n(n+1)K^{n+2}|\nabla(K^{-1})|^2-nK^{n+1}\Delta(K^{-1})\\
&=n(n+1)K^n-n(n+1)K^n
=0.
\end{aligned}
\end{equation}

Note that for $p$ in compact sets, $K(p,\xi)^{-1}\ge p_0-|\mathbf p|>0$ uniformly in $\xi$.
For any bounded Borel function $f$ on $\mathbb S^n$, we may differentiate under the integral.
More precisely, by \eqref{eq:visual-measure} and \eqref{eq:visual-kernel-harmonic},
\begin{equation}\label{eq:visual-harmonic-extension}
 \Delta_p\int_{\mathbb S^n} f\,d\omega_p
 =\frac{1}{|\mathbb S^n|}\int_{\mathbb S^n}f(\xi)\,\Delta_p(K(p,\xi)^n)\,d\sigma(\xi)=0 .
\end{equation}
Taking $f=\mathbf1_E$ proves harmonicity in \eqref{eq:visual-equivariance}.

Let $U\subsetneq\mathbb S^n$ be an open neighborhood of $\eta$ and set
$2c_U=\min_{\xi\notin U}(1-\left<\eta,\xi\right>)>0$.
Under the limits in \eqref{eq:visual-boundary-limit}, for all sufficiently large $p_0$,
\[
 1-\left<\mathbf p/p_0,\xi\right>
 \ge 2c_U-|\mathbf p/p_0-\eta|\ge c_U\quad\forall\xi\notin U.
\]
Thus \eqref{eq:visual-measure} gives $\omega_p(\mathbb S^n\setminus U)\le(c_U p_0)^{-n}$.
For $f\in C(\mathbb S^n)$ we obtain
\[
\left|\int f\,d\omega_p-f(\eta)\right|
\leq\sup_{\xi\in U}|f(\xi)-f(\eta)|+2\|f\|_\infty(c_Up_0)^{-n}.
\]
Letting $p_0\to\infty$ and then shrinking $U$ to $\eta$ proves \eqref{eq:visual-boundary-limit}.

Thus \eqref{eq:visual-harmonic-extension} solves the Dirichlet problem for each $f\in C(\mathbb S^n)$.
For a harmonic function $H$ with continuous zero boundary values, the maximum principle and compactness of $\mathbb S^n$ give
\[
\sup_{|\mathbf p|\le R}|H(p)|\le \sup_{|\mathbf p|=R}|H(p)|\longrightarrow 0\quad\text{as }R\to\infty.
\]
This uniqueness identifies $\omega_p$ as harmonic measure.

\proofpart{Step 2}{The first moment and the action on null rays}
At $p=o$, we have $K(o,\xi)=1$ and $\nabla(K^{-1})(o)=-\ell_\xi+o=(0,-\xi)$ by \eqref{eq:lorentz-linear-hessian}, so that
\begin{equation}\label{eq:first-moment-origin}
\nabla v_E(o)
=-n\int_E\nabla(K^{-1})(o)\,d\sigma(\xi)
=\left(0,n\int_E\xi\,d\sigma(\xi)\right).
\end{equation}

By \eqref{eq:visual-endpoint-map} the isometry $A:S_p\mathbb H^{n+1}\to S_{Ap}\mathbb H^{n+1}$ satisfies
\begin{equation}\label{eq:endpoint-equivariance}
\pi_{Ap}(Au)=[A(p+u)]
=T_A\pi_p(u),\qquad A_\#d\sigma_p=d\sigma_{Ap}.
\end{equation}
Hence \eqref{eq:visual-pushforward} and \eqref{eq:endpoint-equivariance} give
\begin{equation}\label{eq:visual-pushforward-equivariance}
(T_A)_\#\omega_p
=(\pi_{Ap}\circ A)_\#
\left(\frac{d\sigma_p}{|\mathbb S^n|}\right)
=\omega_{Ap}.
\end{equation}
Evaluating on $T_AE$, we conclude the second identity in \eqref{eq:visual-equivariance}.
Differentiating it with $A$ fixed yields
\[
\langle\nabla v_E(p),X\rangle_L=\langle\nabla v_{T_A E}(Ap),AX\rangle_L, 
\quad\forall X\in T_p\mathbb H^{n+1}.
\]
Since $A$ is an isometry, we obtain
\begin{equation}\label{eq:visual-gradient-transport}
 A\nabla v_E(p)=\nabla v_{T_A E}(Ap).
\end{equation}

Suppose $Ap=o$. Then \eqref{eq:visual-gradient-transport} and
\eqref{eq:first-moment-origin} give \eqref{eq:visual-first-moment}.
By \eqref{eq:visual-lorentz-kernel}, the time component of $A\ell_\xi$ is
\[
 -\left<o,A\ell_\xi\right>_L
 =-\left<Ap,A\ell_\xi\right>_L
 =-\left<p,\ell_\xi\right>_L=K(p,\xi)^{-1}.
\]
Substitution in \eqref{eq:lorentz-boundary-action} gives \eqref{eq:visual-null-factor}.
\end{proof}
\subsection{Standard spherical clusters in Lorentz coordinates}

We let $\pi_W\colon\mathbb R^{n+1}\to W$ be the orthogonal projection and set
\begin{equation}\label{eq:model-projection}
 G_*(\mathbf z)={\rm Id}_W+\mathbf z\mathbf z^{\mathsf T}\qquad \forall\,\mathbf z\in W.
\end{equation}
For $p=(p_0,\mathbf p)\in\mathbb H^{n+1}$ we have
\begin{equation}\label{eq:projected-linear-function}
 \left<\mathbf w,\pi_W(\mathbf p)\right>=\left<(0,\mathbf w),p\right>_L
 \quad\forall\mathbf w\in W.
\end{equation}
Fix an orthonormal basis $(\mathbf e_a)_{a=1}^{q-1}$ of $W$.
For $\mathbf w=\mathbf e_a$, \eqref{eq:projected-linear-function}
and \eqref{eq:lorentz-linear-hessian} give
\[
 [\pi_W(\mathbf p)]_a=\left<(0,\mathbf e_a),p\right>_L,\qquad
 \nabla_p^2[\pi_W(\mathbf p)]_a=[\pi_W(\mathbf p)]_a\,g_{\mathbb H^{n+1}}.
\]
Taking the trace and applying \eqref{eq:tangent-lorentz-pairing} to
$(0,\mathbf e_a)$ and $(0,\mathbf e_b)$ yield
\begin{equation}\label{eq:model-coordinate-system}
\begin{aligned}
 \Delta_p\pi_W(\mathbf p)&=(n+1)\pi_W(\mathbf p),\\
 \left<\nabla_p[\pi_W(\mathbf p)]_a,\nabla_p[\pi_W(\mathbf p)]_b\right>
 &=\delta_{ab}+[\pi_W(\mathbf p)]_a[\pi_W(\mathbf p)]_b\\
 &=[G_*(\pi_W(\mathbf p))]_{ab}.
\end{aligned}
\end{equation}

\begin{lemma}\label{lem:fan-geometry}
Let $p\in\mathbb H^{n+1}$ and let $A$ be a future-preserving Lorentz isometry with $Ap=o$.
Write
\begin{equation}\label{eq:lorentz-site-coordinates}
\mathbf z
=\pi_W(\mathbf p),\qquad
E_i
=T_A\mathcal C_i,\qquad
A(0,\mathbf{a}_i)
=(-b_i,c_i),\quad b_i\in\mathbb R,\quad c_i\in\mathbb R^{n+1}.
\end{equation}
The chambers $E_i$ admit the following description in terms of affine functions.
\begin{equation}\label{eq:affine-chambers}
\begin{gathered}
 f_i(x):=b_i+\left<c_i,x\right>,\qquad b_i=\left<\mathbf a_i,\mathbf z\right>,\\
 E_i=\{x\in\mathbb S^n:f_i(x)<f_j(x)\quad\forall j\ne i\}.
\end{gathered}
\end{equation}
On the regular part of the $i,j$ interface the outward unit normal to $E_i$ is
\begin{equation}\label{eq:interface-unit-normal}
\nu_{E_i}(x)
=\nabla_{\mathbb S^n}(f_i-f_j)(x)
=(c_i-c_j)+(b_i-b_j)x.
\end{equation}
Moreover,
\begin{equation}\label{eq:model-chamber-volumes}
|E_i|
=v_{\mathcal C_i}(p).
\end{equation}
\end{lemma}

\begin{proof}
Pair $A(0,\mathbf a_i)$ in \eqref{eq:lorentz-site-coordinates} with $A\ell_\xi$
in \eqref{eq:visual-null-factor} and take the Lorentzian squared norm of $A(0,\mathbf a_i-\mathbf a_j)$.
Lorentz invariance and \eqref{eq:simplex-sites} give
\begin{equation}\label{eq:affine-score-transform}
\begin{aligned}
f_i(T_A\xi)
&=b_i+\left<c_i,T_A\xi\right>
=K(p,\xi)\left<A(0,\mathbf a_i),A\ell_\xi\right>_L\\
&=K(p,\xi)\left<(0,\mathbf a_i),\ell_\xi\right>_L
=K(p,\xi)\left<\mathbf a_i,\xi\right>,\\
|c_i-c_j|^2-(b_i-b_j)^2
&=\left<A(0,\mathbf a_i-\mathbf a_j),A(0,\mathbf a_i-\mathbf a_j)\right>_L\\
&=|\mathbf a_i-\mathbf a_j|^2=1\quad\forall i\ne j .
\end{aligned}
\end{equation}
Since $K(p,\xi)>0$, the inequalities in \eqref{eq:reference-chambers}
give the description of $E_i$ in \eqref{eq:affine-chambers}.
On $\{f_i=f_j\}$ we have $\left<c_i-c_j,x\right>=b_j-b_i$, so \eqref{eq:affine-score-transform} gives
\begin{equation}\label{eq:angular-score-gradient}
\begin{aligned}
\nabla_{\mathbb S^n}(f_i-f_j)
&=c_i-c_j-\left<c_i-c_j,x\right>x
=c_i-c_j+(b_i-b_j)x,\\
|\nabla_{\mathbb S^n}(f_i-f_j)|^2
&=|c_i-c_j|^2-(b_i-b_j)^2
=1.
\end{aligned}
\end{equation}
The gradient in \eqref{eq:angular-score-gradient} points out of $\{f_i<f_j\}$, which proves \eqref{eq:interface-unit-normal}.

Since $Ap=o$, \eqref{eq:lorentz-site-coordinates}, \eqref{eq:projected-linear-function} and \eqref{eq:lorentz-linear-hessian} yield
\begin{equation}\label{eq:affine-score-gradient}
\begin{aligned}
b_i
&=\left<A(0,\mathbf{a}_i),o\right>_L
=\left<(0,\mathbf{a}_i),p\right>_L=\left<\mathbf{a}_i,\mathbf{z}\right>,\\
A\nabla_p\left<\mathbf{a}_i,\pi_W(\mathbf p)\right>
&=(-b_i,c_i)+b_io
=(0,c_i).
\end{aligned}
\end{equation}
Finally \eqref{eq:visual-equivariance} and \eqref{eq:visual-measure} give $v_{\mathcal C_i}(p)=v_{E_i}(o)=|E_i|$, proving \eqref{eq:model-chamber-volumes}.
\end{proof}

For $e\in\mathbb S^n$ and $0<r<\pi$, the spherical cap with center $e$
and angular radius $r$ is the geodesic ball
\begin{equation}\label{eq:cap-definition}
 \{x\in\mathbb S^n:d_{\mathbb S^n}(x,e)<r\}
 =\{x\in\mathbb S^n:\left<e,x\right> >\cos r\}.
\end{equation}
For $i\ne j$, \eqref{eq:affine-chambers} and \eqref{eq:affine-score-transform} give
\begin{equation}\label{eq:pairwise-cap}
\begin{aligned}
 \{f_i<f_j\}
 &=\{x\in\mathbb S^n:\left<c_j-c_i,x\right> > b_i-b_j\}\\
 &=\left\{x\in\mathbb S^n:
 \langle \frac{c_j-c_i}{|c_j-c_i|},x\rangle >
 \frac{b_i-b_j}{\sqrt{1+(b_i-b_j)^2}}\right\}.
\end{aligned}
\end{equation}
Thus by \eqref{eq:cap-definition} this cap has center $(c_j-c_i)/|c_j-c_i|$
and angular radius $r_{ij}$ given by
\begin{equation}\label{eq:cap-radius}
 r_{ij}=\arccos\frac{b_i-b_j}{\sqrt{1+(b_i-b_j)^2}}\in(0,\pi),\qquad
 \sin r_{ij}=\frac1{\sqrt{1+(b_i-b_j)^2}}.
\end{equation}
By \eqref{eq:simplex-sites} we have
\begin{equation}\label{eq:reference-normals}
 \nu_{ij}:=\mathbf a_i-\mathbf a_j=-\nu_{ji},\qquad |\nu_{ij}|=1\quad\forall i\ne j.
\end{equation}
It follows from \eqref{eq:affine-chambers} and \eqref{eq:cap-radius} that
\begin{equation}\label{eq:un-cap-inclusions}
\begin{gathered}
 E_i\subset\{f_i<f_j\}\subset\mathbb S^n\setminus E_j,\\
 \cot r_{ij}=b_i-b_j=\left<\nu_{ij},\mathbf z\right>.
\end{gathered}
\end{equation}

\subsection{Integral representation of the volume map}

The following calculation uses only \eqref{eq:simplex-sites} in a Euclidean space $W$
of dimension $q-1$ and holds for every $q\ge2$. Summing the squared distances from
$\mathbf a_i$ gives
\[
 q-1=\sum_{j=1}^q|\mathbf a_i-\mathbf a_j|^2
 =q|\mathbf a_i|^2-2\langle \mathbf a_i,\sum_j\mathbf a_j\rangle +\sum_j|\mathbf a_j|^2
 =q|\mathbf a_i|^2+\sum_j|\mathbf a_j|^2.
\]
Thus $|\mathbf a_i|^2$ is independent of $i$ and equals $(q-1)/(2q)$. Polarization gives
\begin{equation}\label{eq:site-gram}
 \left<\mathbf a_i,\mathbf a_j\right>
 =\tfrac12\bigl(|\mathbf a_i|^2+|\mathbf a_j|^2-|\mathbf a_i-\mathbf a_j|^2\bigr)
 =\tfrac12\bigl(\delta_{ij}-\tfrac1q\bigr).
\end{equation}

To the open spherical chambers $\mathcal C_i$ in \eqref{eq:reference-chambers}
we associate the closed polyhedral cones $C_i$ in $W$ and their common facets $F_{ij}$.
With $\nu_{ij}$ as in \eqref{eq:reference-normals}, set
\begin{equation}\label{eq:reference-cones}
 C_i=\{\mathbf x\in W:\left<\nu_{ij},\mathbf x\right>\le0\quad\forall j\ne i\},\qquad
 F_{ij}=C_i\cap C_j\quad\forall i\ne j.
\end{equation}
The closures in $\mathbb S^n$ satisfy
\begin{equation}\label{eq:reference-closure}
 \overline{\mathcal C_i}
 =\{\xi\in\mathbb S^n:\pi_W(\xi)\in C_i\}
 =(C_i\oplus W^\perp)\cap\mathbb S^n.
\end{equation}
Indeed, $\left<\nu_{ij},\xi\right>=\left<\nu_{ij},\pi_W(\xi)\right>$,
so the set on the right is closed and contains $\mathcal C_i$.
Conversely, let $\pi_W(\xi)\in C_i$ with $\xi\in\mathbb S^n$.
By \eqref{eq:site-gram}, for every $t>0$ we have
\[
 \left<\nu_{ij},\xi-t\mathbf a_i\right>
 =\left<\nu_{ij},\pi_W(\xi)\right>-\tfrac t2
 \le-\tfrac t2<0\quad\forall j\ne i.
\]
Hence \eqref{eq:reference-chambers} gives
\[
 \frac{\xi-t\mathbf a_i}{|\xi-t\mathbf a_i|}\in\mathcal C_i,\qquad
 \lim_{t\downarrow0}\frac{\xi-t\mathbf a_i}{|\xi-t\mathbf a_i|}=\xi,
\]
which proves \eqref{eq:reference-closure}.

\begin{lemma}\label{lem:reference-faces}
Each $C_i$ has nonempty interior in $W$, and
\begin{equation}\label{eq:triple-faces}
\begin{gathered}
\partial C_i=\bigcup_{j\ne i}F_{ij},\qquad \dim F_{ij}=q-2\quad\forall j\ne i,\\
\partial_{\mathrm{rel}}F_{ij}=\bigcup_{r\ne i,j}(C_i\cap C_j\cap C_r),\qquad
\dim(C_i\cap C_j\cap C_r)=q-3\quad\forall i,j,r\text{ pairwise distinct}.
\end{gathered}
\end{equation}
In particular, $\partial C_i$ has zero volume in $W$, and distinct facets overlap only on $\mathcal H^{q-2}$-null sets.
The outward unit normal to $C_i$ along $F_{ij}$ is $\nu_{ij}$. Moreover,
\begin{equation}\label{eq:cone-intersection}
 \bigcap_{i=1}^q C_i=\{0\}.
\end{equation}
\end{lemma}

The proof of Lemma \ref{lem:reference-faces} is given in Appendix \ref{app:standard}.

Now on $W$ we use the probability density
\begin{equation}\label{eq:fan-density}
\rho_{n,q-1}(\mathbf{x})
=c_{n,q-1}(1+|\mathbf{x}|^2)^{-(n+q-1)/2}, \end{equation}
where $c_{n,q-1}^{-1}=\int_W(1+|\mathbf{u}|^2)^{-(n+q-1)/2}\,d\mathbf{u} .$

\begin{lemma}\label{lem:cone-integral}
For $p\in\mathbb H^{n+1}$ and $\mathbf{z}=\pi_W(\mathbf p)$,
\begin{equation}\label{eq:visual-cone-volume}
v_{\mathcal C_i}(p)
=|\mathbb S^n|\,\int_{C_i}\rho_{n,q-1}(\mathbf{x}-\mathbf{z})\,d\mathbf{x}
=[\Phi(\mathbf{z})]_i.
\end{equation}
\end{lemma}

Appendix \ref{app:kernels} gives the computation.

\subsection{The differential of the volume map}

We wish to differentiate \eqref{eq:visual-cone-volume}.
To this end we define the facet weights and the associated matrix on $W$ by
\begin{equation}\label{eq:facet-weights}
\begin{aligned}
a_{ij}(\mathbf{z})
&=\int_{F_{ij}}\rho_{n,q-1}(\mathbf{x}-\mathbf{z})\,d\mathcal H^{q-2}(\mathbf{x}),\\
J(\mathbf{z})
&=\sum_{i<j}a_{ij}(\mathbf{z})\,\nu_{ij}\otimes\nu_{ij}.
\end{aligned}
\end{equation}
For $q=2$ the integral over a facet is evaluation at its single point. We write $[D\Phi(\mathbf z)]_i$ for the $i$th row of the differential.

\begin{lemma}\label{lem:fan-volume-inverse}
The map $\Phi:W\to\mathcal V_q$ is a diffeomorphism. At $\mathbf{z} \in W$, we compute the differential in the direction $\mathbf{h}\in W$,
\begin{equation}\label{eq:model-volume-differential}
\begin{aligned}
[D\Phi(\mathbf{z})]_i[\mathbf{h}]
&=-|\mathbb S^n|\,\sum_{j\ne i}a_{ij}(\mathbf{z})\left<\nu_{ij},\mathbf{h}\right>,\\
-\frac{1}{|\mathbb S^n|}\sum_i \mathbf{a}_i [D\Phi(\mathbf{z})]_i[\mathbf{h}]
&=J(\mathbf{z})\mathbf{h} .
\end{aligned}
\end{equation}
The matrix $J$ is a positive definite Hessian.

For every $q\ge2$ take $W\simeq\mathbb R^{q-1}$. Replacing $\rho_{n,q-1}$ by the standard Gaussian density and $|\mathbb S^n|$ by $1$ in the cone integral for $\Phi$ in \eqref{eq:visual-cone-volume} gives the Gaussian
volume map $V:W\to\Delta_q^\circ$ of \eqref{eq:weights} in Section \ref{sec:gaussian} below.
The same conclusions hold for $V$ with these replacements in \eqref{eq:facet-weights} and \eqref{eq:model-volume-differential}.
\end{lemma}

\begin{proof}
\firstproofpart{Step 1}{Differentiation on the cones.}
We use the spherical notation for both cases with the replacements above. The proof of Lemma \ref{lem:reference-faces} uses only \eqref{eq:site-gram} and
\eqref{eq:reference-cones}, so the lemma holds in $W\simeq\mathbb R^{q-1}$ for every $q\ge2$.
By \eqref{eq:reference-cones} and Lemma \ref{lem:reference-faces}, the $C_i$ cover $W$ with null overlaps and have nonempty interiors.
Both densities are positive and normalized, so the cone probabilities are positive and sum to one.
The facets have positive $\mathcal H^{q-2}$-measure by \eqref{eq:triple-faces}, hence $a_{ij}>0$.

On compact sets of $\mathbf z$, differentiation of \eqref{eq:fan-density} gives, for each multi-index $\beta$,
\begin{equation}\label{eq:fan-density-derivatives}
|D^\beta\rho_{n,q-1}(\mathbf x-\mathbf z)|
\leq C_\beta(1+|\mathbf x|)^{-(n+q-1)} .
\end{equation}
For the Gaussian density \eqref{eq:fan-density-derivatives} holds with arbitrarily large decay exponent, since every derivative is a polynomial
times the density. The bound is integrable on the cells and facets, so $\Phi$ and $J$ are smooth.

For $\mathbf h\in W$ we have
\begin{equation}\label{eq:density-translation}
D_{\mathbf z}\rho_{n,q-1}(\mathbf x-\mathbf z)[\mathbf h]
=-{\rm div}_{\mathbf x}\big(\rho_{n,q-1}(\mathbf x-\mathbf z)\mathbf h\big).
\end{equation}
Integrate \eqref{eq:density-translation} over $C_i\cap B_R(0)$. 
 \eqref{eq:fan-density-derivatives} assures that we can use the divergence theorem. Noticing that the 
 outward normal vector of $C_i$ along $F_{ij}$ is $\nu_{ij}$, we obtain
\begin{equation}\label{eq:cone-boundary-derivative} 
D_{\mathbf z}\!\left(\int_{C_i}\rho_{n,q-1}(\mathbf x-\mathbf z)\,d\mathbf x\right)[\mathbf h]
=-\sum_{j\ne i}a_{ij}(\mathbf z)\left<\nu_{ij},\mathbf h\right>.
\end{equation}
Combining \eqref{eq:cone-boundary-derivative} with \eqref{eq:visual-cone-volume} we get the first identity in \eqref{eq:model-volume-differential}.
Pairing $F_{ij}$ with $F_{ji}$ and using \eqref{eq:facet-weights} yield the second identity and symmetry,
\begin{equation}\label{eq:volume-jacobian-symmetry}
\begin{aligned}
-\frac{1}{|\mathbb S^n|}\sum_i\mathbf a_i[D\Phi]_i[\mathbf h]
=\sum_{i<j}a_{ij}(\mathbf a_i-\mathbf a_j)\left<\nu_{ij},\mathbf h\right>
=J\,\mathbf h
=J^{\mathsf T}\mathbf h.
\end{aligned}
\end{equation}

Thus $-|\mathbb S^n|^{-1}\sum_i\mathbf a_i[\Phi]_i$ is a gradient on the simply connected space $W$, with derivative $J$. (Hence $J$ is a Hessian.) By \eqref{eq:simplex-sites}, the vectors $\nu_{iq}=\mathbf a_i-\mathbf a_q$, $1\le i<q$, form a basis of $W$.  Since $a_{ij}>0$ for all $i<j$, we have
\begin{equation}\label{eq:fan-j-positive}
\left<\mathbf{h},J\,\mathbf{h}\right>
=\sum_{i<j}a_{ij}\left<\mathbf{h},\nu_{ij}\right>^2>0\quad\forall \mathbf{h}\in W\setminus\{0\}.
\end{equation}

\proofpart{Step 2}{Global inversion.}
Since $J$ is invertible, \eqref{eq:model-volume-differential} implies $\ker D\Phi=\{0\}$. As $\dim W=\dim\mathbf1^\perp$, $\Phi$ is a local
diffeomorphism. For $\mathbf h\in W\setminus\{0\}$, integrating
\eqref{eq:model-volume-differential} from $\mathbf z$ to $\mathbf z+\mathbf h$ we have
\begin{equation}\label{eq:volume-map-monotonicity}
-\frac1{|\mathbb S^n|}\sum_i\left<\mathbf a_i,\mathbf h\right>[\Phi(\mathbf z+\mathbf h)-\Phi(\mathbf z)]_i
=\int_0^1\left<J(\mathbf z+r\mathbf h)\mathbf h,\mathbf h\right>dr
>0,
\end{equation}
thanks to \eqref{eq:fan-j-positive}. The strict inequality in \eqref{eq:volume-map-monotonicity} gives the desired injectivity.

If $|\mathbf z_j|\to\infty$, we can pass to a subsequence with $\mathbf z_j/|\mathbf z_j|\to\mathbf e$.
From \eqref{eq:cone-intersection}, there is some $i$ with  $\mathbf e\notin C_i$. By homogeneity of the distance to $C_i$ and \eqref{eq:visual-cone-volume}, for all large $j$, we have
\begin{equation}\label{eq:cone-escape}
d(\mathbf z_j,C_i)
\geq\tfrac12|\mathbf z_j|\,d(\mathbf e,C_i)\to\infty,\qquad
\frac{[\Phi(\mathbf z_j)]_i}{|\mathbb S^n|}
\leq\int_{|\mathbf x|\ge d(\mathbf z_j,C_i)}\rho_{n,q-1}(\mathbf x)\,d\mathbf x\to0.
\end{equation}

We now show the closedness of $\Phi$.
If $\Phi(\mathbf z_j)\to w\in\mathcal V_q$, then
\[
\min_i[\Phi(\mathbf z_j)]_i\longrightarrow\min_i w_i
>0 .
\]
By \eqref{eq:cone-escape}, $(\mathbf z_j)$ is bounded. Passing to a subsequence then gives $\mathbf z_j\to\mathbf z$ and $w=\Phi(\mathbf z)$. Thus the image is nonempty, open and closed in the connected target simplex.
\end{proof}

\subsection{The spherical perimeter in volume coordinates}

Using the inner product on $W$ we identify each symmetric bilinear form $Y$ on $W$ 
with the unique self-adjoint linear map $Y:W\to W$ satisfying
\begin{equation}\label{eq:model-bilinear-map}
Y[\mathbf a,\mathbf b]=\left<Y\mathbf a,\mathbf b\right>\quad\forall\mathbf a,\mathbf b\in W.
\end{equation}
In orthonormal coordinates we use the following contractions at $\mathbf z\in W$,
\begin{equation}\label{eq:model-gram-contraction}
\begin{aligned}
J:Y&=\sum_{a,b}J_{ab}Y_{ab},&
 (DJ:Y)_a&=\sum_{b,c}\partial_aJ_{bc}Y_{bc},\\
(D^2J:Y)_{ab}&=\sum_{c,e}\partial_c\partial_eJ_{ab}\,Y_{ce},&
 \left<DJ:Y,\mathbf h\right>&=DJ[\mathbf h]:Y\quad\forall\mathbf h\in W.
\end{aligned}
\end{equation}
Thus $DJ:Y\in W$, and the derivatives act only on $J$. Since $J$ is a Hessian by Lemma \ref{lem:fan-volume-inverse},
$DJ$ and $D^2J$ are fully symmetric. In particular,
\begin{equation}\label{eq:model-jacobian-symmetry}
\partial_c J_{ab}
=\partial_a J_{bc},\qquad
\partial_c\partial_e J_{ab}
=\partial_a\partial_b J_{ce}.
\end{equation}
Let $\mathbf z,\mathbf u$ be smooth $W$-valued maps on a Riemannian manifold with $d\mathbf u=J(\mathbf z)\,d\mathbf z$, i.e., $du_a=J_{ab}\,dz_b.$
Differentiating it  we have
\begin{equation}\label{eq:volume-hessian-chain}
\nabla^2u_a
=J_{ab}\nabla^2 z_b+dJ_{ab}\otimes dz_b.
\end{equation}
Taking the trace and using \eqref{eq:model-jacobian-symmetry} we get
\begin{equation}\label{eq:volume-laplacian-chain}
\begin{aligned}
\Delta u_a
&=J_{ab}\Delta z_b+\left<dJ_{ab},dz_b\right>\\
&=J_{ab}\Delta z_b+(\partial_a J_{bc})\left<dz_b,dz_c\right>.
\end{aligned}
\end{equation}
These chain rules apply to both densities.

\begin{proposition}\label{prop:model-equations}
At each $\mathbf{z}\in W$ the matrix $J$ satisfies
\begin{equation}\label{eq:model-j-identities}
DJ:G_*
=-(n+1)J\,\mathbf{z},\qquad
D^2J:G_*
=-(n+1)J-(n+3)DJ[\mathbf{z}].
\end{equation}
The profile $I$ is smooth on $\mathcal V_q$, with
\begin{equation}\label{eq:model-profile-identities}
\begin{aligned}
I(\Phi(\mathbf{z}))
&=|\mathbb S^n|\,J:G_*,\\
D(I\circ\Phi)(\mathbf{z})[\mathbf{h}]
&=-(n-1)|\mathbb S^n|\,\left<\mathbf{z},J\,\mathbf{h}\right>\\
&=(n-1)\sum_i\left<\mathbf{a}_i,\mathbf{z}\right> [D\Phi(\mathbf{z})]_i[\mathbf{h}].
\end{aligned}
\end{equation}
\end{proposition}

\begin{proof}
\firstproofpart{Step 1}{Harmonicity of the model volumes.}

Take $\mathbf z=\pi_W(\mathbf p)$ and $\mathbf u=-|\mathbb S^n|^{-1}\sum_i\mathbf a_i[\Phi(\mathbf z)]_i$. The map $\mathbf u$ is harmonic by \eqref{eq:visual-cone-volume}
and \eqref{eq:visual-equivariance} and satisfies  $d\mathbf u=J\,d\mathbf z$ by \eqref{eq:volume-jacobian-symmetry}. Substituting \eqref{eq:model-coordinate-system} into \eqref{eq:volume-laplacian-chain} we have
\[
0
=\Delta_p\mathbf u=(n+1)J\,\mathbf z+DJ:G_*.
\]
Every $\mathbf{z}\in W$ occurs by taking $p=p(\mathbf{z})$ in \eqref{eq:model-volume-map}.

Recalling   the definition of $G_*$ in \eqref{eq:model-projection}, one has
\begin{equation}\label{eq:model-gram-derivative}
DG_*[\mathbf{h}]
=\mathbf{h}\mathbf{z}^{\mathsf T}+\mathbf{z}\mathbf{h}^{\mathsf T}.
\end{equation}
Differentiating the first identity in \eqref{eq:model-j-identities} and using \eqref{eq:model-jacobian-symmetry} and \eqref{eq:model-gram-derivative}, we get
\[
\begin{aligned}
(D^2J:G_*)\mathbf{h}+2DJ[\mathbf{z}]\mathbf{h}
&=-(n+1)J\,\mathbf{h}-(n+1)DJ[\mathbf{h}]\mathbf{z}\\
&=-(n+1)J\,\mathbf{h}-(n+1)DJ[\mathbf{z}]\mathbf{h}.
\end{aligned}
\]
This proves the second identity.

\proofpart{Step 2}{The perimeter as a sum of first moments.}

Let $p\in\mathbb H^{n+1}$ satisfy $\pi_W(\mathbf p)=\mathbf z$. We choose a future-preserving Lorentz isometry $A$ such that $Ap=o$. The chambers in \eqref{eq:lorentz-site-coordinates} have volumes $[\Phi(\mathbf z)]_i$ by \eqref{eq:model-chamber-volumes} and \eqref{eq:visual-cone-volume}.
Every standard cluster has this form with $p=A^{-1}o$, and $\Phi$ is injective. Hence the computation below shows that the perimeter of a
standard cluster depends only on its volume vector $v$, so $I$ is well defined.

Let $x\in\partial\mathcal C_i$. For each $j\ne i$ such that $\langle\nu_{ij},x\rangle=0$, we have
\[
 \left.\nabla_{\mathbb S^n}\langle\nu_{ij},\xi\rangle\right|_{\xi=x}
 =\nu_{ij}-\langle\nu_{ij},x\rangle x=\nu_{ij}.
\]
 These gradients are linearly independent, since $(\nu_{ij})_{j\ne i}$ is a basis of $W$ by~\eqref{eq:simplex-sites}. 
By \eqref{eq:reference-chambers} and the implicit function theorem, $\overline{\mathcal C_i}$ is a manifold with corners. 
Since $T_A$ is a diffeomorphism, $\overline{E_i}=T_A\overline{\mathcal C_i}$ is also a manifold with corners. On the $i,j$ interface the two outward normals are opposite. By \eqref{eq:interface-unit-normal},
\begin{equation}\label{eq:paired-interface-flux}
\partial_{\nu_{E_i}}f_i+\partial_{\nu_{E_j}}f_j
=\left<\nabla_{\mathbb S^n}(f_i-f_j),\nu_{E_i}\right>
=1.
\end{equation}

For distinct $i,j,r$, \eqref{eq:triple-faces} and \eqref{eq:reference-closure} put the common boundary of $\mathcal C_i,\mathcal C_j,\mathcal C_r$ in the unit sphere of a subspace of dimension $(q-3)+(n+2-q)=n-1$. Its image under $T_A$ is therefore $\mathcal H^{n-1}$-null.
By \eqref{eq:affine-chambers}, $\nabla_{\mathbb S^n}f_i=c_i-\left<c_i,x\right>x$.
Tangential differentiation gives $\Delta_{\mathbb S^n}f_i=-n\left<c_i,x\right>$.
Summing the divergence theorem over the chambers in \eqref{eq:affine-chambers} and using \eqref{eq:paired-interface-flux}
and \eqref{eq:spherical-model-area} gives
\begin{equation}\label{eq:perimeter-first-moments}
I(\Phi(\mathbf{z}))
=\sum_i\int_{E_i}\Delta_{\mathbb S^n}f_i\,d\sigma
=-n\sum_i\langle c_i,\int_{E_i}x\,d\sigma\rangle.
\end{equation}

By \eqref{eq:visual-first-moment} and \eqref{eq:affine-score-gradient},
\begin{equation}\label{eq:transported-model-moment}
\begin{aligned}
n\langle c_i,\int_{E_i}x\,d\sigma\rangle
&=\left<\nabla_p\langle \mathbf{a}_i,\pi_W(\mathbf p)\rangle,\nabla v_{\mathcal C_i}(p)\right>\\
&=[D\Phi(\mathbf{z})]_i[G_*(\mathbf{z})\mathbf{a}_i].
\end{aligned}
\end{equation}
The last equality is the chain rule for \eqref{eq:visual-cone-volume} with the Gram matrix from \eqref{eq:model-coordinate-system}. Substituting \eqref{eq:transported-model-moment} into \eqref{eq:perimeter-first-moments}
and contracting \eqref{eq:model-volume-differential} with $G_*$ give
\[
\begin{aligned}
I(\Phi(\mathbf{z}))
&=-\sum_i [D\Phi(\mathbf{z})]_i[G_*\mathbf{a}_i]\\
&=-{\rm tr}\big(\big(\sum_i\mathbf{a}_i\otimes [D\Phi(\mathbf{z})]_i\big)G_*\big)
=|\mathbb S^n|\,J:G_* .
\end{aligned}
\]
Since $\Phi$ is a diffeomorphism and $J$ is smooth, $I$ is smooth.
This proves the first formula in \eqref{eq:model-profile-identities}.

\proofpart{Step 3}{The first variation}

We differentiate the first identity in \eqref{eq:model-profile-identities}. By \eqref{eq:model-gram-derivative}, \eqref{eq:model-gram-contraction}, \eqref{eq:model-j-identities} and \eqref{eq:model-volume-differential},
\[
\begin{aligned}
\frac{D(I\circ\Phi)(\mathbf{z})[\mathbf{h}]}{|\mathbb S^n|}
&=DJ[\mathbf{h}]:G_*+J:(\mathbf{h}\mathbf{z}^{\mathsf T}+\mathbf{z}\mathbf{h}^{\mathsf T})\\
&=\left<DJ:G_*+2J\,\mathbf{z},\mathbf{h}\right>
=-(n-1)\left<\mathbf{z},J\,\mathbf{h}\right>\\
&=\frac{n-1}{|\mathbb S^n|}\sum_i\left<\mathbf{a}_i,\mathbf{z}\right> [D\Phi(\mathbf{z})]_i[\mathbf{h}].
\end{aligned}
\]
This proves \eqref{eq:model-profile-identities} and completes the proof.
\end{proof}

\mathtoolsset{showonlyrefs=false}
\section{A generalized Schwarz lemma}\label{sec:schwarz-analysis}

\subsection{Volume coordinates and the deficit}
Let $n\ge2$, $2\le q\le n+2$ and let $v:M^{n+1}\to\mathcal V_q$ be
harmonic map from a Riemannian manifold $(M,g)$. We use the diffeomorphism
$\Phi$ of Lemma~\ref{lem:fan-volume-inverse} and the sites $\mathbf a_i$ of
\eqref{eq:simplex-sites} in the commutative diagram
\[
\begin{tikzpicture}[baseline=(current bounding box.center),inner sep=2pt]
 \node (M) at (0,0) {$M$};
 \node (W) at (5,0) {$W$};
 \node (U) at (0,-1.7) {$W$};
 \node (V) at (5,-1.7) {$\mathcal V_q$};
 \draw[->] (M) -- node[above] {$\scriptstyle\widehat v$} (W);
 \draw[->] (M) -- node[left] {$\scriptstyle\mathbf u$} (U);
 \draw[->] (W) -- node[right] {$\scriptstyle\Phi$} (V);
 \draw[->] (M) -- node[fill=white] {$\scriptstyle v$} (V);
 \draw[->] (V) -- node[below] {$\scriptstyle v\mapsto
  -\frac{1}{|\mathbb S^n|}\sum_i\mathbf a_iv_i$} (U);
\end{tikzpicture}
\]
to obtain two maps from $M$ to $W$ by
\begin{equation}\label{eq:schwarz-variables}
 \widehat v=\Phi^{-1}\circ v,\qquad
 \mathbf u=-\frac{1}{|\mathbb S^n|}\sum_i\mathbf a_i v_i.
\end{equation}
In the orthonormal basis $(\mathbf e_a)_{a=1}^{q-1}$ of $W$ used in \eqref{eq:model-coordinate-system},
we write $\widehat v=\sum_a\widehat v_a\mathbf e_a$ and $\mathbf u=\sum_a u_a\mathbf e_a$.
We sum over repeated coordinate indices. Unless otherwise specified, $J$ and
its derivatives are evaluated at $\widehat v$.

By Lemma~\ref{lem:fan-volume-inverse}, $\Phi$ is a diffeomorphism onto $\mathcal V_q$. For $w\in\mathcal V_q$ and $\xi\in\mathbf1^\perp$, put
$\mathbf z=\Phi^{-1}(w)$ and $\mathbf h=D(\Phi^{-1})(w)\xi$. Since $D\Phi(\mathbf z)\mathbf h=\xi$, \eqref{eq:model-profile-identities} gives
\begin{equation}\label{eq:profile-first-variation}
 DI(w)[\xi]=(n-1)\sum_i\xi_i\left<\mathbf a_i,\mathbf z\right>.
\end{equation}
Differentiating \eqref{eq:profile-first-variation} in the direction $\xi$ and using \eqref{eq:model-volume-differential} gives
\begin{equation}\label{eq:profile-hessian}
 -D^2I(w)[\xi,\xi]=-(n-1)\langle\sum_i\xi_i\mathbf a_i,\mathbf h \rangle
 =(n-1)|\mathbb S^n|\left<J(\mathbf z)\mathbf h,\mathbf h\right>.
\end{equation}
Thus $-D^2I$ is positive definite on $\mathbf1^\perp$ by \eqref{eq:fan-j-positive}.

\begin{definition}\label{def:schwarz-gram}
For a smooth map $\widehat v$ from a Riemannian manifold to $W$, let $G$ be the
Gram matrix of the gradients of its components,
\begin{equation}\label{eq:schwarz-tensors}
 G=d\widehat v\,(d\widehat v)^*,\qquad
 G_{ab}=\left<\nabla\widehat v_a,\nabla\widehat v_b\right>
 \quad\forall 1\le a,b\le q-1.
\end{equation}
\end{definition}

\begin{lemma}\label{lem:harmonic-coordinates}
The maps in \eqref{eq:schwarz-variables} satisfy
\begin{equation}\label{eq:harmonic-coordinate-identities}
 \Delta\mathbf u=0,\qquad d\mathbf u=J\,d\widehat v,\qquad
 J\Delta\widehat v=-DJ:G.
\end{equation}
\end{lemma}
\begin{proof}
By \eqref{eq:schwarz-variables} and \eqref{eq:model-volume-differential}, we have 
\[
 \Delta\mathbf u=-\frac{1}{|\mathbb S^n|}\sum_i\mathbf a_i\Delta v_i=0,\qquad
 d\mathbf u=-\frac{1}{|\mathbb S^n|}\sum_i\mathbf a_i[D\Phi(\widehat v)]_i[d\widehat v]
 =J\,d\widehat v,
\]
and by  \eqref{eq:volume-laplacian-chain}, \eqref{eq:schwarz-tensors} and \eqref{eq:model-gram-contraction},
we have \[
 0=\Delta u_a=J_{ab}\Delta\widehat v_b+(\partial_aJ_{bc})G_{bc}
 =(J\Delta\widehat v)_a+(DJ:G)_a.\qedhere
\]
\end{proof}

For a $W$-valued tensor $T=\sum_a T_a\mathbf e_a$ we use the weighted norm
below and use a superscript $\circ$  the denote the trace-free part
\begin{equation}\label{eq:schwarz-tracefree-curvature}
 |T|_J^2=\sum_{a,b}J_{ab}\left<T_a,T_b\right>,\qquad
 (\nabla^2\widehat v_a)^\circ=\nabla^2\widehat v_a-\frac{\Delta\widehat v_a}{n+1}g.
\end{equation}
By \eqref{eq:schwarz-tensors} and \eqref{eq:harmonic-coordinate-identities}, it is clear that 
\begin{equation}\label{eq:schwarz-differential-gram}
 |\nabla\widehat v|_J^2=J:G=\sum_a\left<d\widehat v_a,du_a\right>.
\end{equation}

\begin{lemma}\label{lem:schwarz-gram}
For any harmonic map $v:M\to\mathcal V_q$, we have
\begin{equation}\label{eq:schwarz-gram-deficit}
 \frac{(\Delta+n-1)(I\circ v)}{(n-1)|\mathbb S^n|}
 =\frac{I(v)}{|\mathbb S^n|}-|\nabla\widehat v|_J^2
 =-J:(G-G_*(\widehat v)).
\end{equation}
\end{lemma}
\begin{proof}
By \eqref{eq:profile-first-variation} and \eqref{eq:schwarz-variables},
\[
 d(I\circ v)=(n-1)\sum_i\left<\mathbf a_i,\widehat v\right>\,dv_i
 =-(n-1)|\mathbb S^n|\widehat v_a\,du_a.
\]
Taking divergence and using \eqref{eq:harmonic-coordinate-identities}
and \eqref{eq:schwarz-differential-gram} we obtain
\begin{equation}\label{eq:profile-laplacian-gram}
 \begin{aligned}
 \Delta (I\circ v) &=-(n-1)|\mathbb S^n|\big(\left<d\widehat v_a,du_a\right>+\widehat v_a\Delta u_a\big)\\
 &=-(n-1)|\mathbb S^n|\,J:G\le0,
 \end{aligned}
\end{equation}
since  $J>0$ by \eqref{eq:fan-j-positive} and $G\ge0$ by \eqref{eq:schwarz-tensors}.
Now \eqref{eq:model-profile-identities} gives $I(v)/|\mathbb S^n|=J:G_*(\widehat v)$,
proving \eqref{eq:schwarz-gram-deficit}.
\end{proof}

From 
 \eqref{eq:schwarz-gram-deficit}, 
\begin{equation}\label{defn:mcD}
 \mathcal D:=\frac{(\Delta+n-1)I(v)}{(n-1)|\mathbb S^n|}.
\end{equation} can be viewed as a 
deficit of a cluster to a standard one. 

\subsection{The Bochner formulas}
For $\mathbf z\in W$ and a symmetric bilinear form $Y$ on $W$, set
\begin{equation}\label{eq:fan-quadratic}
 \mathcal Q_{\mathbf z}(Y)=-(D^2J:Y):Y+
 \frac{n+3}{n+1}\left<DJ:Y,J^{-1}(DJ:Y)\right>.
\end{equation}
Here $J$ and its derivatives are evaluated at $\mathbf z$ for the spherical
weights in \eqref{eq:facet-weights}.

\begin{proposition}\label{prop:schwarz-bochner}
Let $(M^{n+1},g)$ be a Riemannian manifold and let $v:M\to\mathcal V_q$ a harmonic map. We have \begin{equation}\label{eq:schwarz-bochner-energy}
 \begin{aligned}
 \Delta|\nabla\widehat v|_J^2
 &=2|(\nabla^2\widehat v)^\circ|_J^2+\mathcal Q_{\widehat v}(G)+2\sum_{a,b}J_{ab}(\widehat v)\,{\rm Ric}_M(\nabla\widehat v_a,\nabla\widehat v_b).
 \end{aligned}
\end{equation}
\end{proposition}

\begin{proof}
We divide the proof into several steps.

\smallskip

\noindent \firstproofpart{Step 1}{Cancellation of the derivatives of the Gram matrix.}
This step applies to either density in Lemma~\ref{lem:fan-volume-inverse} and in any
dimension of the domain. Assume only $d\mathbf u=J\,d\widehat v$ and put
$\mathbf w=J^{-1}(DJ:G)$. Differentiating $J\mathbf w=DJ:G$ and contracting with
$d\widehat v$  we have 
\[
 \left<dw_a,du_a\right>=J_{ab}\left<dw_b,d\widehat v_a\right>
 =\left<d(DJ:G)_a,d\widehat v_a\right>-w_b\left<dJ_{ab},d\widehat v_a\right>.
\]
By \eqref{eq:model-gram-contraction}, \eqref{eq:model-jacobian-symmetry} and \eqref{eq:schwarz-tensors}, it is easy to see
\begin{align*}
 \left<d(DJ:G)_a,d\widehat v_a\right>
 &=(\partial_c\partial_aJ_{be})G_{ca}G_{be}
   +(\partial_aJ_{be})\left<dG_{be},d\widehat v_a\right>\\
 &=(D^2J:G):G+\left<dJ_{ab},dG_{ab}\right>,\\
 \left<dJ_{ab},d\widehat v_a\right>
 &=(\partial_bJ_{ac})G_{ac}=(DJ:G)_b.
\end{align*}
Contracting \eqref{eq:volume-hessian-chain} with $2\nabla^2\widehat v_a$ and using
$J_{ab}=J_{ba}$, we get
\begin{align*}
 2\left<\nabla^2\widehat v_a,\nabla^2u_a\right>-2|\nabla^2\widehat v|_J^2
 &\quad=2\left<dJ_{ab},\nabla^2\widehat v_a(\nabla\widehat v_b,\cdot)\right>\\
 &\quad=\left<dJ_{ab},\nabla^2\widehat v_a(\nabla\widehat v_b,\cdot)
      +\nabla^2\widehat v_b(\nabla\widehat v_a,\cdot)\right>
 =\left<dJ_{ab},dG_{ab}\right>.
\end{align*}
We aim to  cancel the term $\left<dJ_{ab},dG_{ab}\right>$. Since
$\left<\mathbf w,DJ:G\right>=\left<DJ:G,J^{-1}(DJ:G)\right>$, we obtain
\begin{equation}\label{eq:bochner-cancellation}
 \begin{aligned}
 &2\left<\nabla^2\widehat v_a,\nabla^2u_a\right>-\left<dw_a,du_a\right>\\
 &\qquad=2|\nabla^2\widehat v|_J^2-(D^2J:G):G+\left<DJ:G,J^{-1}(DJ:G)\right>.
 \end{aligned}
\end{equation}

\proofpart{Step 2}{The polarized Bochner formula}
Since $J>0$ by \eqref{eq:fan-j-positive}, \eqref{eq:harmonic-coordinate-identities} gives
$\Delta\mathbf u=0$ and $\Delta\widehat v=-J^{-1}(DJ:G)=-\mathbf w$.
Polarizing the Bochner formula for $\widehat v_a$ and $u_a$ and summing
in \eqref{eq:schwarz-differential-gram}, we obtain
\begin{equation}\label{eq:bochner-polarized}
 \begin{aligned}
 \Delta|\nabla\widehat v|_J^2
 &=\left<d\Delta\widehat v_a,du_a\right>+\left<d\widehat v_a,d\Delta u_a\right>+2\left<\nabla^2\widehat v_a,\nabla^2u_a\right>
       +2\,{\rm Ric}_M(\nabla\widehat v_a,\nabla u_a)\\
 &=2\left<\nabla^2\widehat v_a,\nabla^2u_a\right>-\left<dw_a,du_a\right>
       +2J_{ab}\,{\rm Ric}_M(\nabla\widehat v_a,\nabla\widehat v_b).
 \end{aligned}
\end{equation}
By \eqref{eq:schwarz-tracefree-curvature}, the trace and trace-free parts of $\nabla^2\widehat v_a$ are orthogonal.  Thus
\begin{align*}
 |\nabla^2\widehat v|_J^2&=|(\nabla^2\widehat v)^\circ|_J^2+
 \frac{\left<\Delta\widehat v,J\Delta\widehat v\right>}{n+1}\\
 &=|(\nabla^2\widehat v)^\circ|_J^2+
 \frac{\left<DJ:G,J^{-1}(DJ:G)\right>}{n+1}.
\end{align*}
Substituting this decomposition into \eqref{eq:bochner-cancellation} and using
$1+2/(n+1)=(n+3)/(n+1)$ in \eqref{eq:fan-quadratic} gives
\begin{equation}\label{eq:bochner-trace-contraction}
 \begin{aligned}
 &2\left<\nabla^2\widehat v_a,\nabla^2u_a\right>-\left<dw_a,du_a\right>=2|(\nabla^2\widehat v)^\circ|_J^2+\mathcal Q_{\widehat v}(G).
 \end{aligned}
\end{equation}
Substituting \eqref{eq:bochner-trace-contraction} into \eqref{eq:bochner-polarized}
proves \eqref{eq:schwarz-bochner-energy}.
\end{proof}

The following lemma is used in Corollary~\ref{cor:schwarz-bochner} and in the proof
of Theorem~\ref{thm:schwarz}. Its proof is given in Appendix~\ref{app:fan-positive}.

\begin{lemma}\label{lem:fan-positive}
For every $\mathbf z\in W$, the quadratic form $\mathcal Q_{\mathbf z}$ in
\eqref{eq:fan-quadratic} is positive definite on the space of symmetric bilinear
forms on $W$.
\end{lemma}

Let $\mathcal Q_{\widehat v}(\cdot,\cdot)$ be the symmetric bilinear form associated
with \eqref{eq:fan-quadratic}. 
\begin{corollary}\label{cor:schwarz-bochner}
Under the assumptions of Proposition~\ref{prop:schwarz-bochner}, the deficit
in \eqref{defn:mcD} satisfies
\begin{equation}\label{eq:schwarz-bochner}
 \begin{aligned}
 (-\Delta+n+1)\mathcal D
 &=2|(\nabla^2\widehat v)^\circ|_J^2+\mathcal Q_{\widehat v}\big(G-G_*(\widehat v)\big)+2\sum_{a,b}J_{ab}(\widehat v)({\rm Ric}_M+ng)(\nabla\widehat v_a,\nabla\widehat v_b).
 \end{aligned}
\end{equation}
In particular, if $\mathrm{Ric}_M\ge-ng$, then
\begin{equation}\label{eq:deficit-supersolution}
 (-\Delta+n+1)\mathcal D\ge0.
\end{equation}
\end{corollary}
\begin{proof}
For any symmetric bilinear form $Z$ on $W$,
\eqref{eq:model-j-identities} and \eqref{eq:model-gram-contraction} give
\begin{equation}\label{eq:bochner-linear-terms}
 \begin{aligned}
 \mathcal Q_{\widehat v}(Z,G_*(\widehat v))
 &=-(D^2J:G_*(\widehat v)):Z-(n+3)\left<DJ:Z,\widehat v\right>\\
 &=(n+1)J:Z+(n+3)\big(DJ[\widehat v]:Z-\left<DJ:Z,\widehat v\right>\big)\\
 &=(n+1)J:Z.
 \end{aligned}
\end{equation}
Taking $Z=G$ and $Z=G_*(\widehat v)$ in \eqref{eq:bochner-linear-terms} implies
\begin{equation}\label{eq:bochner-quadratic-expansion}
 \mathcal Q_{\widehat v}\big(G-G_*(\widehat v)\big)
 =\mathcal Q_{\widehat v}(G)-2(n+1)J:G+(n+1)J:G_*(\widehat v).
\end{equation}
By \eqref{eq:schwarz-gram-deficit}, \eqref{eq:profile-laplacian-gram} and \eqref{eq:schwarz-differential-gram},  we have
\begin{align*}
 (-\Delta+n+1)\mathcal D
 &=\Delta|\nabla\widehat v|_J^2-\frac{\Delta I(v)}{|\mathbb S^n|}+(n+1)\mathcal D\\
 &=\Delta|\nabla\widehat v|_J^2+(n-1)J:G+(n+1)J:(G_*(\widehat v)-G)\\
 &=\Delta|\nabla\widehat v|_J^2+2nJ:G-2(n+1)J:G+(n+1)J:G_*(\widehat v).
\end{align*}
Substitute \eqref{eq:schwarz-bochner-energy} and \eqref{eq:bochner-quadratic-expansion}.
Since $J:G=J_{ab}g(\nabla\widehat v_a,\nabla\widehat v_b)$, the curvature term
combines with $2nJ:G$ to give \eqref{eq:schwarz-bochner}.

At each point choose an orthonormal basis of $W$ diagonalizing $J$.
If $\mathrm{Ric}_M\ge-ng$, then by \eqref{eq:fan-j-positive} we have for every $W$-valued tensor $T$
\begin{equation}\label{eq:bochner-nonnegative-terms}
 \begin{gathered}
 |T|_J^2=\sum_a J_{aa}|T_a|^2\ge0,\\
 \sum_{a,b}J_{ab}(\mathrm{Ric}_M+ng)(\nabla\widehat v_a,\nabla\widehat v_b)
 =\sum_a J_{aa}(\mathrm{Ric}_M+ng)(\nabla\widehat v_a,\nabla\widehat v_a)\ge0.
 \end{gathered}
\end{equation}
Applying Lemma~\ref{lem:fan-positive} to $G-G_*(\widehat v)$ in
\eqref{eq:schwarz-bochner} now gives \eqref{eq:deficit-supersolution}.
\end{proof}

\subsection{The global estimate}
We use the following splitting lemma, proved in Appendix~\ref{app:standard}.

\begin{lemma}\label{lem:schwarz-splitting}
Let $(M^{n+1},g)$ be complete, connected and without boundary, with
$2\le q\le n+2$. Suppose a smooth map $\widehat v:M\to W$ satisfies
\begin{equation}\label{eq:schwarz-equality-system}
 \nabla^2\widehat v_a=\widehat v_ag,\qquad
 \left<\nabla\widehat v_a,\nabla\widehat v_b\right>=\delta_{ab}+\widehat v_a\widehat v_b
 \quad\forall 1\le a,b\le q-1.
\end{equation}
Then $F=\widehat v^{-1}(0)$ with the induced metric $g_F$ is a complete
connected manifold of dimension $n+2-q$. There is an isometry identifying
$M$ with the warped product in \eqref{eq:schwarz-warped-model}, under
which $\widehat v(x,\zeta)=\mathbf y$ for $x=p(\mathbf y)$ and
$\mathbf y=\sum_a y_a\mathbf e_a$. On each such product,
\begin{equation}\label{eq:warped-coordinate-identities}
 \left<\nabla_g y_a,\nabla_g y_b\right>=\delta_{ab}+y_a y_b,\qquad
 \Delta_g y_a=(n+1)y_a.
\end{equation}
For $q\le n+1$, the curvature bound \eqref{eq:schwarz-curvature} on this product
is equivalent to \eqref{eq:fiber-bound}.
\end{lemma}

\begin{proof}[Proof of Theorem~\ref{thm:schwarz}]
\firstproofpart{Step 1}{The sign of the deficit $\mathcal D$.}
Let $E$ be the standard cluster of Lemma~\ref{lem:fan-geometry} at a point $p$ with
$\pi_W(\mathbf p)=\widehat v$, so that $|E_i|=v_i$ by \eqref{eq:model-chamber-volumes} and
\eqref{eq:visual-cone-volume}. By \eqref{eq:affine-chambers},
$\partial E_i\subset\bigcup_{j\ne i}\{f_i=f_j\}$.
By \eqref{eq:pairwise-cap} and \eqref{eq:cap-radius}, each $\{f_i=f_j\}$ is the intersection
of $\mathbb S^n$ with a hyperplane at distance $|\cos r_{ij}|$ from the origin.
Its Euclidean radius is $\sqrt{1-\cos^2r_{ij}}=\sin r_{ij}\le1$.
Hence $\mathcal H^{n-1}(\partial E_i)\le(q-1)|\mathbb S^{n-1}|$, and
\eqref{eq:spherical-model-area} and \eqref{eq:model-profile-identities} give
\[
 0<J:G_*(\widehat v)=\frac{I(v)}{|\mathbb S^n|}
 \le\binom q2\frac{|\mathbb S^{n-1}|}{|\mathbb S^n|}.
\]
By \eqref{eq:schwarz-gram-deficit} and using \eqref{defn:mcD} and \eqref{eq:bochner-linear-terms},
Cauchy--Schwarz for the positive definite form in Lemma~\ref{lem:fan-positive} we have
\begin{align*}
 (n+1)^2\mathcal D^2
 &=\mathcal Q_{\widehat v}\big(G-G_*(\widehat v),G_*(\widehat v)\big)^2\\
 &\le\mathcal Q_{\widehat v}\big(G-G_*(\widehat v)\big)\,
      \mathcal Q_{\widehat v}\big(G_*(\widehat v)\big)\\
 &=(n+1)\big(J:G_*(\widehat v)\big)\,\mathcal Q_{\widehat v}\big(G-G_*(\widehat v)\big).
\end{align*}
Thus $\mathcal Q_{\widehat v}(G-G_*(\widehat v))\ge c\mathcal D^2$
with $c=(n+1)|\mathbb S^n|/\big(\binom q2|\mathbb S^{n-1}|\big)$.
By \eqref{eq:schwarz-bochner} and \eqref{eq:bochner-nonnegative-terms}, we obtain
the local estimate
\begin{equation}\label{eq:schwarz-local-sign}
 \Delta(-\mathcal D)\ge(n+1)(-\mathcal D)+c\mathcal D^2
 \quad\text{if }{\rm Ric}_M\ge-ng.
\end{equation}

On $\{\mathcal D<0\}$, \eqref{eq:schwarz-local-sign} gives $\Delta(-\mathcal D)\ge c\mathcal D^2$.
Since $M$ is complete with ${\rm Ric}_M\ge-ng$, Lemma~\ref{lem:schwarz-sign} in
Appendix~\ref{app:standard} applied to $u=-\mathcal D$ implies $\mathcal D\ge0$.
By \eqref{defn:mcD}, $(\Delta+n-1)(I\circ v)=(n-1)|\mathbb S^n|\mathcal D\ge0$.
Since $\Delta v=0$, the chain rule and \eqref{eq:volume-tangent} give
\begin{equation}\label{eq:harmonic-profile-chain-rule}
 \Delta(I\circ v)=\sum_{i,j=1}^q\partial_{ij}I(v)\langle\nabla v_i,\nabla v_j\rangle .
\end{equation}
Hence \eqref{eq:schwarz} and \eqref{eq:schwarz-laplacian} are equivalent.

\proofpart{Step 2}{The equality case.}
By \eqref{eq:harmonic-profile-chain-rule} and \eqref{defn:mcD}, equality in \eqref{eq:schwarz} at $x_*$ means $\mathcal D(x_*)=0$. If $\mathcal D(x_*)=0$, then by \eqref{eq:schwarz-laplacian}
and \eqref{eq:deficit-supersolution} we have
\[
 (-\mathcal D)(x_*)=\max_M(-\mathcal D)=0,\qquad
 (\Delta-n-1)(-\mathcal D)\ge0.
\]
By the strong maximum principle, we must have $\mathcal D\equiv0$ on connected $M$.

The remaining argument is local. On any open set where $\mathcal D\equiv0$,
\eqref{eq:schwarz-bochner}, \eqref{eq:bochner-nonnegative-terms} and
Lemma~\ref{lem:fan-positive} give
\begin{equation}\label{eq:bochner-zero-summands}
 0\le2|(\nabla^2\widehat v)^\circ|_J^2+\mathcal Q_{\widehat v}\big(G-G_*(\widehat v)\big)
 \le(-\Delta+n+1)\mathcal D=0.
\end{equation}
By \eqref{eq:fan-j-positive} and the strict positivity of $\mathcal Q_{\widehat v}$,
\eqref{eq:bochner-zero-summands} implies
\[
 (\nabla^2\widehat v)^\circ=0,\qquad G=G_*(\widehat v).
\]
Substituting into \eqref{eq:harmonic-coordinate-identities} awe have
\eqref{eq:model-j-identities} gives
\[
 J\Delta\widehat v=-DJ:G_*(\widehat v)=(n+1)J\widehat v.
\]
Since $J>0$, we have $\Delta\widehat v=(n+1)\widehat v$. Since the trace-free part
vanishes, we have
\[
 \nabla^2\widehat v_a=\frac{\Delta\widehat v_a}{n+1}g=\widehat v_ag
 \quad\forall 1\le a\le q-1.
\]
Consequently on any open set where \eqref{eq:schwarz-curvature} holds,
$v$ is componentwise harmonic and $\mathcal D\equiv0$, we have
\begin{equation}\label{eq:local-zero-deficit}
 \widehat v=\Phi^{-1}\circ v\ \text{satisfies \eqref{eq:schwarz-equality-system}.}
\end{equation}

\proofpart{Step 3}{The warped product and its converse}
Lemma~\ref{lem:schwarz-splitting} now implies \eqref{eq:schwarz-warped-model}, and
for $q\le n+1$ its last assertion gives the fiber bound \eqref{eq:fiber-bound}.

Conversely, the product is complete by \eqref{eq:warped-B35}. It satisfies
\eqref{eq:schwarz-curvature} by \eqref{eq:warped-B38} for $q\le n+1$ and is
hyperbolic for $q=n+2$. Take $v=\Phi(\mathbf y)$ on this product.
By \eqref{eq:warped-coordinate-identities}, $\mathbf y$ has the same Laplacian
and gradient Gram matrix as $\pi_W(\mathbf p)$ in \eqref{eq:model-coordinate-system}
at $p=p(\mathbf y)$. Thus the chain rule and \eqref{eq:visual-cone-volume} give
\[
 \Delta_gv_i=(n+1)D[\Phi]_i(\mathbf y)[\mathbf y]+D^2[\Phi]_i(\mathbf y):G_*(\mathbf y)
 =\Delta_p v_{\mathcal C_i}(p)|_{p=p(\mathbf y)}=0
\]
by \eqref{eq:visual-equivariance}. Since $G=G_*(\mathbf y)$,
\eqref{eq:schwarz-gram-deficit} gives $\mathcal D=0$. All $\mathbf y\in W$ occur on
the base, and $\Phi(W)=\mathcal V_q$ by Lemma~\ref{lem:fan-volume-inverse}.
\end{proof}

\subsection{The scalar case}
For two chambers Theorem~\ref{thm:schwarz} is a gradient estimate for
bounded harmonic functions. Define
\begin{equation}\label{eq:scalar-cdf}
 \Phi_n(s)=\frac{|\mathbb S^{n-1}|}{|\mathbb S^n|}
       \int_{-\infty}^s\frac{dr}{\cosh^n r},\qquad
 \varphi_n=\Phi_n'\circ\Phi_n^{-1}.
\end{equation}
By \eqref{eq:scalar-volume} below, $\Phi_n(s)$ is the volume fraction of the cap
$\mathcal C_1$ seen from the point at signed distance $s$ from $o$ on the
hyperbolic line through $o$ in the direction $\mathbf a_2-\mathbf a_1$.

\begin{corollary}[Schwarz lemma for harmonic functions]\label{cor:scalar}
Let $n\ge2$ and let $(M^{n+1},g)$ be complete without boundary and
satisfy \eqref{eq:schwarz-curvature}. If $u:M\to(0,1)$ is harmonic, then
\begin{equation}\label{eq:scalar-schwarz}
 s:=\Phi_n^{-1}(u),\qquad |\nabla u|\le\varphi_n(u).
\end{equation}
In particular, $s$ is $1$-Lipschitz.

On a connected source, equality at one point holds if and only if, up
to isometry,
\begin{equation}\label{eq:scalar-split}
 (M,g)=(\mathbb R\times F^n,\,dr^2+\cosh^2 r\,g_F),\qquad u(r,\zeta)=\Phi_n(r),
\end{equation}
where $F$ is complete and connected and satisfies \eqref{eq:fiber-bound}
with $q=2$. These maps give equality everywhere.
Moreover,
\begin{equation}\label{eq:scalar-end}
 \varphi_n(a)<n\min\{a,1-a\}\quad\forall 0<a<1,\qquad
 \lim_{a\searrow0}\frac{\varphi_n(a)}a=n .
\end{equation}
\end{corollary}

On $\mathbb H^{n+1}$ the inequality \eqref{eq:scalar-schwarz} is known: at the
centre of the ball model it is the sharp estimate of Khalfallah, Mateljevi\'c
and Mhamdi \cite{KMM} for hyperbolic-harmonic functions (see
\cite[Corollary~1]{KPM}), and M\"obius invariance moves it to every point.
For $n=1$ one has $\varphi_1(a)=\pi^{-1}\sin(\pi a)$. On the disc with its
metric of curvature $-1$ the bound $|\nabla u|\le\varphi_1(u)$ is then, for
$U=2u-1$, the sharp Schwarz--Pick inequality
\begin{equation}\label{eq:disc-schwarz-pick}
 |\nabla U(z)|\le\frac4\pi\,\frac{\cos(\pi U(z)/2)}{1-|z|^2}
\end{equation}
for harmonic $U:\mathbb D\to(-1,1)$ (Euclidean gradient on the left), which
follows from Kalaj and Vuorinen \cite[proof of Theorem 1.8, pp. 163-164]{KV}, see also H. Chen \cite[Theorem 1.2]{HChen}; it sharpens the classical bound
$|U(z)|\le\frac4\pi\arctan|z|$ for $U(0)=0$ (see Heinz \cite{Heinz}), and
Colonna \cite{Colonna} found the sharp Bloch constant $4/\pi$. In higher
dimensions Burgeth \cite{Burgeth} found the sharp gradient bound at the centre
of the ball for harmonic functions with values in $(-1,1)$ vanishing there,
and \cite{KMM} found it as a function of the value at the centre, with a cap as
the extremal. On complete manifolds of bounded geometry the inequality
\eqref{eq:scalar-schwarz} is also contained in a theorem of Andrews and Xiong
proved by their two-point method \cite[Section~8]{AX}, stated there without
proof. By \eqref{eq:scalar-end}, Corollary~\ref{cor:scalar} improves, for
harmonic functions with values in $(0,1)$, the sharp Cheng--Yau bound
$|\nabla u|\le nu$ \cite{RicciCY,LiWang}, and it agrees with it to first order
as $u\searrow0$. Our proof needs $n\ge2$, since the profile is constant for
$n=1$.

\begin{proof}[Proof of Corollary~\ref{cor:scalar}]
\firstproofpart{Step 1}{The two volumes}
For a spherical cap $E$ of angular radius $\alpha$ as in \eqref{eq:cap-definition},
polar coordinates give
\begin{equation}\label{eq:un-cap-measures}
 |E|=|\mathbb S^{n-1}|\int_0^\alpha\sin^{n-1}s\,ds,\qquad
 |\partial E|=|\mathbb S^{n-1}|\sin^{n-1}\alpha .
\end{equation}

For $q=2$ take $\mathbf e=\mathbf a_2-\mathbf a_1=-\nu_{12}$ and $p=p(\sinh r\,\mathbf e)$.
By \eqref{eq:affine-chambers}, $E_1=\{f_1<f_2\}$.
Equations \eqref{eq:un-cap-inclusions} and \eqref{eq:cap-radius} give
\[
 \cot r_{12}=\left<\nu_{12},\sinh r\,\mathbf e\right>=-\sinh r,\qquad
 \cos r_{12}=-\tanh r,\qquad \sin r_{12}=\frac1{\cosh r}.
\]
Substituting $\tau=\cos s$ and then $\tau=-\tanh t$ in \eqref{eq:un-cap-measures}
and using \eqref{eq:model-chamber-volumes} and \eqref{eq:scalar-cdf} gives
\begin{equation}\label{eq:scalar-volume}
 \begin{aligned}
 \frac{[\Phi(\sinh r\,\mathbf e)]_1}{|\mathbb S^n|}
 &=\frac{|\mathbb S^{n-1}|}{|\mathbb S^n|}
     \int_{-\tanh r}^{1}(1-\tau^2)^{(n-2)/2}\,d\tau
 =\Phi_n(r),\\
 I(\Phi(\sinh r\,\mathbf e))&=|\mathbb S^{n-1}|\cosh^{1-n}r .
 \end{aligned}
\end{equation}
By \eqref{eq:scalar-cdf} and \eqref{eq:scalar-volume},
\begin{equation}\label{eq:scalar-cdf-derivative}
 \Phi_n'(r)=\frac{|\mathbb S^{n-1}|}{|\mathbb S^n|}\cosh^{-n}r>0,\quad
 \lim_{r\to-\infty}\Phi_n(r)=0,\quad \lim_{r\to\infty}\Phi_n(r)=1 .
\end{equation}
Thus $\Phi_n:\mathbb R\to(0,1)$ is a diffeomorphism.

\proofpart{Step 2}{The gradient bound and equality}
Take $v=|\mathbb S^n|(u,1-u)$ and $s$ as in \eqref{eq:scalar-schwarz}.
By \eqref{eq:scalar-volume}, \eqref{eq:model-projection} and \eqref{eq:schwarz-tensors},
\begin{equation}\label{eq:scalar-profile-differential}
 \widehat v=\sinh s\,\mathbf e,\qquad
 G_*(\widehat v)=\cosh^2s\,\mathbf e\otimes\mathbf e,\qquad
 G=|\nabla s|^2G_*(\widehat v) .
\end{equation}
Substitute \eqref{eq:scalar-profile-differential} into \eqref{eq:profile-laplacian-gram}.
By \eqref{eq:model-profile-identities} and \eqref{eq:schwarz-laplacian},
\begin{equation}\label{eq:scalar-profile-deficit}
 0\le(\Delta+n-1)I(v)=(n-1)I(v)(1-|\nabla s|^2).
\end{equation}

Since $I(v)>0$, \eqref{eq:scalar-cdf} and \eqref{eq:scalar-profile-deficit} give
\begin{equation}\label{eq:scalar-distance-gradient}
 |\nabla s|=\frac{|\nabla u|}{\Phi_n'(s)}=\frac{|\nabla u|}{\varphi_n(u)}\le1 .
\end{equation}
For any smooth curve $\gamma$ from $x$ to $y$,
\[
 |s(y)-s(x)|\le\int_\gamma|\nabla s|\,d\ell\le\operatorname{Length}(\gamma).
\]
Taking the infimum gives $|s(y)-s(x)|\le d(x,y)$.

Now assume $M$ connected. If $|\nabla u(x)|=\varphi_n(u(x))$, then \eqref{eq:scalar-distance-gradient} and
\eqref{eq:scalar-profile-deficit} give $|\nabla s(x)|=1$ and
$(\Delta+n-1)I(v)(x)=0$. Theorem~\ref{thm:schwarz} gives
\eqref{eq:schwarz-warped-model}. On the hyperbolic line choose the
signed coordinate $r$ with $\mathbf y=\sinh r\,\mathbf e$.
Thus \eqref{eq:scalar-volume} gives $u=\Phi_n(r)$, proving \eqref{eq:scalar-split}.

Conversely, \eqref{eq:scalar-split} gives $s=r$ and $|\nabla r|=1$, hence equality everywhere
in \eqref{eq:scalar-distance-gradient}.

\proofpart{Step 3}{The endpoint constant}
By \eqref{eq:scalar-cdf-derivative}, $\lim_{r\to-\infty}\Phi_n'(r)=0$ and
\[
 \Phi_n'(r)=\int_{-\infty}^r\Phi_n''(t)\,dt
 =-n\int_{-\infty}^r\tanh t\,\Phi_n'(t)\,dt
 <n\int_{-\infty}^r\Phi_n'(t)\,dt=n\Phi_n(r).
\]
Evenness of $\Phi_n'$ gives $\Phi_n(-r)=1-\Phi_n(r)$ and
\[
 \Phi_n'(r)=\Phi_n'(-r)<n\Phi_n(-r)=n(1-\Phi_n(r)).
\]
Finally l'H\^opital's rule gives
\[
 \lim_{r\to-\infty}\frac{\Phi_n'(r)}{\Phi_n(r)}
 =\lim_{r\to-\infty}(-n\tanh r)=n ,
\]
which proves \eqref{eq:scalar-end}.
\end{proof}

\subsection{The moment inequality}
Theorem~\ref{thm:schwarz} contains a sharp inequality for the first moments
of an arbitrary partition of the sphere. It is the case $M=\mathbb H^{n+1}$ at a
single point, for the harmonic extension of the chambers.

\begin{corollary}[Moment inequality]\label{cor:moment}
Let $n\ge2$ and $2\le q\le n+2$. Let $E=(E_i)_{i=1}^q$ be a measurable
partition of $\mathbb S^n$ with $v=(|E_i|)_{i=1}^q\in\mathcal V_q$, and let
$M_i=\int_{E_i}\xi\,d\sigma(\xi)\in\mathbb R^{n+1}$ be the first moments of its
chambers. Then
\begin{equation}\label{eq:moment-inequality}
 -n^2\sum_{i,j=1}^q\partial_{ij}I(v)\left<M_i,M_j\right>\le(n-1)I(v).
\end{equation}
Equality holds if and only if $E$ is a standard spherical cluster up to null sets.
\end{corollary}

The proof below uses the first moment formula of Lemma~\ref{lem:visual-transform}. No regularity of
the chambers is required. For $q=2$, a spherical cap maximizes the norm of the first
moment at fixed volume. For equal volumes, permutation symmetry makes $-D^2I$ a
positive multiple of the identity on $\mathbf1^\perp$. Since $\sum_i M_i=0$, \eqref{eq:moment-inequality} then shows that $(\mathcal C_i)_i$
maximizes $\sum_i|M_i|^2$ uniquely up to a label-preserving isometry of $\mathbb S^n$ (see also \cite[\S1]{MB}).

The moment inequality is a key step in recent proofs of the
critical case of the multi-bubble conjecture.
 Z.~Wang \cite[Theorem~3.5]{Wang2} and
Xu \cite[Theorem~3.8]{Xu} proved it by showing that the largest pairing of the first moments with a
fixed set of sites, over partitions with the prescribed volumes (an optimal
assignment problem), is concave in the Gram matrix of the sites (for Xu,
after squaring). Lu, Wang, Xia and Zhang \cite[Theorem~1.2]{MB} proved it by
a weighted Reilly identity for a Steklov problem on the flat faces of affine
partitions of the ball, combined with Minkowski identities. Here it is
the value at one point of a pointwise estimate that holds for every map into
$\mathcal V_q$ with harmonic components, on every complete manifold
$M^{n+1}$ with ${\rm Ric}\ge-ng$.
This gives a proof of the moment inequality independent of \cite{Wang2,Xu,MB}:
instead of a concavity property at one point, it uses a maximum principle for
the deficit on all of $\mathbb H^{n+1}$.
The argument is also quantitative. By \eqref{eq:schwarz-bochner}, if
${\rm Ric}_M\ge-ng$, then $(-\Delta+n+1)\mathcal D$ bounds both
$2|(\nabla^2\widehat v)^\circ|_J^2$ and $\mathcal Q_{\widehat v}(G-G_*(\widehat v))$
from above, and Step~1 of the proof of Theorem~\ref{thm:schwarz} gives
$\mathcal Q_{\widehat v}(G-G_*(\widehat v))\ge c\,\mathcal D^2$. These bounds measure
the distance of $\widehat v$ from the equality system
\eqref{eq:schwarz-equality-system}, and they are a natural starting point for
quantitative stability of the moment inequality, which we do not pursue here.

\begin{lemma}\label{lem:hyperbolic-equality-chambers}
Let $U\subset\mathbb H^{n+1}$ be connected and open. If
$\widehat v:U\to W$ satisfies \eqref{eq:schwarz-equality-system}, there is a standard spherical cluster $S$ such that
\begin{equation}\label{eq:harmonic-equality-measures}
 [\Phi(\widehat v(p))]_i=|\mathbb S^n|\,\omega_p(S_i)
 \quad\forall p\in U,\quad\forall 1\le i\le q.
\end{equation}
\end{lemma}

\begin{proof}
Let $\overline\nabla$ denote the flat connection of the ambient Lorentz
space. For tangent fields $X,Z$, differentiating
$\left<Z,p\right>_L=0$ gives $\left<\overline\nabla_X Z,p\right>_L=-\left<X,Z\right>$,
so $\overline\nabla_X Z=\nabla_X Z+\left<X,Z\right>p$. Thus \eqref{eq:schwarz-equality-system} gives
\begin{equation}\label{eq:un-constant-frame}
 \begin{aligned}
 L_a&:=\nabla \widehat v_a-\widehat v_ap,\\
 \overline\nabla_XL_a&=\nabla_X\nabla \widehat v_a+
       \left<X,\nabla \widehat v_a\right>p-(X\widehat v_a)p-\widehat v_aX=0 .
 \end{aligned}
\end{equation}
Thus $L_a$ is constant on the connected set $U$.
Using $\left<\nabla \widehat v_a,p\right>_L=0$ and $\left<p,p\right>_L=-1$
in \eqref{eq:un-constant-frame} and applying \eqref{eq:schwarz-equality-system} gives
\begin{equation}\label{eq:hyperbolic-equality-frame}
 \widehat v_a(p)=\left<L_a,p\right>_L,\qquad
 \left<L_a,L_b\right>_L=\left<\nabla \widehat v_a,\nabla \widehat v_b\right>-\widehat v_a\widehat v_b=\delta_{ab}.
\end{equation}

By \eqref{eq:hyperbolic-equality-frame}, the Lorentz orthogonal
complements of $(L_a)_a$ and $((0,\mathbf e_a))_a$ both have signature
$(1,n+2-q)$. Complete both frames to Lorentz orthonormal bases with
future unit time vectors. The linear map $A$ matching these bases satisfies
\begin{equation}\label{eq:un-frame-isometry}
 \left<AX,AY\right>_L=\left<X,Y\right>_L,\qquad
 A\mathbb H^{n+1}=\mathbb H^{n+1},\qquad
 AL_a=(0,\mathbf e_a)\quad\forall 1\le a\le q-1 .
\end{equation}

Write $Ap=(x_0,\mathbf x)$. By \eqref{eq:hyperbolic-equality-frame},
\eqref{eq:un-frame-isometry} and \eqref{eq:projected-linear-function},
\begin{equation}\label{eq:un-frame-projection}
 \widehat v_a(p)=\left<(0,\mathbf{e}_a),Ap\right>_L
 =\left<\mathbf{e}_a,\pi_W(\mathbf x)\right>,\qquad
 \widehat v(p)=\pi_W(\mathbf x).
\end{equation}
Substitution of \eqref{eq:un-frame-projection} into \eqref{eq:visual-cone-volume}
and use of \eqref{eq:visual-pushforward-equivariance} give
\[
[\Phi(\widehat v(p))]_i
=[\Phi(\pi_W(\mathbf x))]_i
=|\mathbb S^n|\,\omega_{Ap}(\mathcal C_i)
=|\mathbb S^n|\,\omega_p(T_A^{-1}\mathcal C_i).
\]

The chambers $S_i=T_A^{-1}\mathcal C_i$ form a standard spherical cluster.
\end{proof}

\begin{proof}[Proof of Corollary \ref{cor:moment}]
\firstproofpart{Step 1}{Evaluation at the origin}
Take $M=\mathbb H^{n+1}$, so that ${\rm Ric}_M=-ng$, and
$v=(v_{E_i})_{i=1}^q$ as in \eqref{eq:visual-volume-definition}.
The components of $v$ are harmonic by \eqref{eq:visual-equivariance}.
Since $\sum_i\omega_p(E_i)=1$ and $\omega_p$ has a positive density by
\eqref{eq:visual-measure},
$v$ takes values in $\mathcal V_q$, and $v(o)=(|E_i|)_{i=1}^q$.
By \eqref{eq:first-moment-origin}, $\nabla v_i(o)=(0,nM_i)$.
Thus \eqref{eq:schwarz} at $o$ is \eqref{eq:moment-inequality}.

\proofpart{Step 2}{Recovery of the chambers}
Suppose that equality holds in \eqref{eq:moment-inequality}. Then
$(\Delta+n-1)I(v)$ vanishes at $o$ by \eqref{eq:harmonic-profile-chain-rule},
so $\mathcal D(o)=0$. Step~2 of the proof of Theorem~\ref{thm:schwarz} gives
$\mathcal D\equiv0$ on $\mathbb H^{n+1}$, and by \eqref{eq:local-zero-deficit}
$\widehat v=\Phi^{-1}\circ v$ satisfies \eqref{eq:schwarz-equality-system} on
$\mathbb H^{n+1}$. Lemma~\ref{lem:hyperbolic-equality-chambers} with
$U=\mathbb H^{n+1}$ gives a standard spherical cluster $S$ with
$v_{E_i}=v_{S_i}$ on $\mathbb H^{n+1}$ for every $i$.

Put
$f=\mathbf 1_{E_i}-\mathbf 1_{S_i}$ and $p_t(\eta)=(\cosh t,\sinh t\,\eta)$
for $\eta\in\mathbb S^n$. By \eqref{eq:visual-measure} the density of
$\omega_{p_t(\eta)}$ at $\xi$ is $|\mathbb S^n|^{-1}(\cosh t-\sinh t\left<\eta,\xi\right>)^{-n}$,
which is symmetric in $\eta$ and $\xi$. For $\varphi\in C(\mathbb S^n)$,
Fubini's theorem therefore gives
\[
 0=\int_{\mathbb S^n}\varphi(\eta)\int f\,d\omega_{p_t(\eta)}\,d\sigma(\eta)
  =\int_{\mathbb S^n}f(\xi)\int\varphi\,d\omega_{p_t(\xi)}\,d\sigma(\xi).
\]
As $t\to\infty$ the inner integral tends to $\varphi(\xi)$ for every $\xi$ by
\eqref{eq:visual-boundary-limit}, and it is bounded by $\|\varphi\|_\infty$.
Dominated convergence gives $\int f\varphi\,d\sigma=0$ for every $\varphi$,
so $E_i=S_i$ up to a null set.

Conversely, let $E=T_B\mathcal C$ be standard. Writing
$B^{-1}p=(x_0,\mathbf x)$, we have by \eqref{eq:visual-equivariance} and \eqref{eq:visual-cone-volume}
\[
 v_i(p)=v_{\mathcal C_i}(B^{-1}p)=[\Phi(\pi_W(\mathbf x))]_i,\qquad
 \widehat v(p)=\pi_W(\mathbf x).
\]
Since $B^{-1}$ is an isometry, \eqref{eq:model-coordinate-system} gives
$G(p)=G_*(\widehat v(p))$. Thus $\mathcal D\equiv0$ by \eqref{eq:schwarz-gram-deficit},
giving equality at $o$.
\end{proof}

\section{L\'evy--Gromov isoperimetric comparison for clusters}\label{sec:ricci-zero}

\subsection{The spherical and Euclidean isoperimetric profiles}
Let $e\in\mathbb S^n$. We denote by $\varrho_e:e^\perp\to\mathbb S^n\setminus\{e\}$ the inverse of the stereographic projection from $e$. Then
\begin{equation}\label{eq:un-st}
 \varrho_e(x)=\frac{2x+(|x|^2-1)e}{1+|x|^2},\qquad
 |d\varrho_e(x)[X]|=\frac{2|X|}{1+|x|^2}
 =(1-\langle e,\varrho_e(x)\rangle)|X|.
\end{equation}
Indeed, for $X\in e^\perp$ we have
\[
 d\varrho_e(x)[X]=\frac{2}{1+|x|^2}
 \left(X-2\frac{\langle x-e,X\rangle}{|x-e|^2}(x-e)\right).
\]
The expression in parentheses is the reflection of $X$ across $(x-e)^\perp$.
For a spherical cap of volume $\tau$ as in \eqref{eq:cap-definition}, let $r(\tau)$
and $P_{\rm cap}(\tau)$ denote its angular radius and perimeter, respectively.
By \eqref{eq:un-cap-measures}, we have
\[
 P_{\rm cap}(\tau)=|\mathbb S^{n-1}|\sin^{n-1}r(\tau),\qquad
 P_{\rm cap}'(\tau)=(n-1)\cot r(\tau)
\]
for $0<\tau<|\mathbb S^n|$. We set
\[
 P_{\rm cap}(0)=P_{\rm cap}(|\mathbb S^n|)=0 .
\]
As $\tau\downarrow0$, we have
\[
 \frac{\tau}{r(\tau)^n}\longrightarrow\omega_n,\qquad
 P_{\rm cap}(\tau)=O(\tau^{(n-1)/n}) .
\] 

\begin{proposition}\label{prop:euclid-profile}
Let $n\ge2$, $2\le q\le n+2$ and $w\in(0,\infty)^{q-1}$.
Up to a label-preserving isometry, there exists a unique standard Euclidean cluster $E$ satisfying $|E_i|=w_i$ for $i<q$.
Moreover, for $w'\in(0,\infty)^{q-1}$,
\begin{equation}\label{eq:un-vertex}
 \lambda^{1-n}I\big(\lambda^nw',|\mathbb S^n|-\lambda^n\sum_{i<q}w'_i\big)
 \longrightarrow I_{\mathbb R^n}(w)\qquad(\lambda\downarrow0,\ w'\to w).
\end{equation}
\end{proposition}
The first statement is due to Montesinos Amilibia
\cite[Theorems~2.1 and~4.2]{Montesinos}; see also \cite[Remark~10.13]{MN}.
We include the short proof because the same computation gives \eqref{eq:un-vertex}.
\begin{proof}
By definition, every standard Euclidean cluster is of the form $\varrho_e^{-1}T_A\mathcal C$, where $A$ is a future-preserving Lorentz isometry and $e\in T_A\mathcal C_q$.
We write $Q=A^{-1}\ell_e=(Q_0,\mathbf Q)$. Since $\mathbf Q/Q_0=T_A^{-1}e\in\mathcal C_q$,
we have $\mathbf c=\pi_W\mathbf Q\in\operatorname{int}C_q$ by \eqref{eq:reference-cones}.
Since $Q$ is null, $-Q_0^2+|\mathbf Q-\mathbf c|^2=-|\mathbf c|^2$.
We can therefore choose a Lorentz isometry $B$ of $(0\times W)^\perp$ sending $(Q_0,\mathbf Q-\mathbf c)$ to $(|\mathbf c|,0)$.
We extend $B$ by the identity on $0\times W$. Since $B$ fixes this subspace pointwise, $T_B$ preserves each $\mathcal C_i$. Hence
\[
 T_{AB^{-1}}\mathcal C_i=T_A\mathcal C_i,\qquad
 (AB^{-1})^{-1}\ell_e=BQ=(|\mathbf c|,\mathbf c).
\]
Thus we may replace $A$ by $AB^{-1}$ and assume that $Q=(|\mathbf c|,\mathbf c)$.
Conversely, for any $\mathbf c\in\operatorname{int}C_q$, a rotation followed by a Lorentz boost gives a future-preserving Lorentz isometry $A$ satisfying $A^{-1}\ell_e=(|\mathbf c|,\mathbf c)$.

Let $X_0$ be the time component of $A\ell_\xi$. By \eqref{eq:lorentz-boundary-action}, we have $A\ell_\xi=X_0\ell_{T_A\xi}$.
For $v\in T_\xi\mathbb S^n$, we differentiate this identity in the direction $v$ and obtain
\[
 A(0,v)=dX_0[v]\ell_{T_A\xi}+X_0(0,dT_A[v]).
\]
Since $\ell_{T_A\xi}$ is null and orthogonal to $(0,dT_A[v])$, we have $|v|^2=X_0^2|dT_A[v]|^2$.
By \eqref{eq:un-st}, the conformal factor of $\varrho_e^{-1}T_A$ is
\[
 \frac1{X_0(1-\langle e,T_A\xi\rangle)}
 =\frac1{-\langle Q,\ell_\xi\rangle_L}
 =\frac1{|\mathbf c|-\langle\mathbf c,\xi\rangle}.
\]
Since $\mathbf c$ determines both the pole $\mathbf c/|\mathbf c|$ and the pullback of the Euclidean metric, it determines the resulting cluster $E(\mathbf c)$ up to a label-preserving isometry.

For $\mathbf z\in W$, let $T_A\mathcal C$ be a standard spherical cluster with $Ap(\mathbf z)=o$.
By \eqref{eq:visual-null-factor}, the conformal factor of $T_A$ is $K(p(\mathbf z),\cdot)$.
As $\lambda\downarrow0$ and $\lambda\mathbf z\to\mathbf c$, we have by \eqref{eq:visual-measure}
\[
 \frac{K(p(\mathbf z),\xi)}{\lambda}
 =\frac1{\sqrt{\lambda^2+|\lambda\mathbf z|^2}-\langle\lambda\mathbf z,\xi\rangle}
 \to\frac1{|\mathbf c|-\langle\mathbf c,\xi\rangle}
\]
uniformly on $\bigcup_{i<q}\overline{\mathcal C_i}$.
Indeed, $\mathbf c\in\operatorname{int}C_q$ implies $\mathbf c\notin C_i$ for $i<q$,
so \eqref{eq:reference-closure} excludes $\mathbf c/|\mathbf c|$ from this compact set.
Since the triple junctions have zero $\mathcal H^{n-1}$-measure, we apply the area formula to the chambers and their interfaces and obtain
\begin{equation}\label{eq:flat-limits}
 \lambda^{-n}[\Phi(\mathbf z)]_i\to |E_i(\mathbf c)|\quad(i<q),\qquad
 \lambda^{1-n}I(\Phi(\mathbf z))\to P(E(\mathbf c)).
\end{equation}

The volumes $|E_i(\mathbf c)|$, $i<q$, determine $\mathbf c$ uniquely.
Indeed, let $\mathbf c,\mathbf c'\in\operatorname{int}C_q$ be distinct.
Since $C_q\cap(-C_q)=\{0\}$, we may assume that $\mathbf c'-\mathbf c\notin C_q$ after interchanging $\mathbf c$ and $\mathbf c'$ if necessary.
As the cones $C_1,\ldots,C_q$ cover $W$, we have $\mathbf c'-\mathbf c\in C_i$ for some $i<q$.
We take $\mathbf z=\mathbf c/\lambda$ and make the change of variables $\mathbf x=\mathbf y/\lambda$
in \eqref{eq:visual-cone-volume}. By the monotone convergence theorem, we obtain
\[
 |E_i(\mathbf c)|=\lim_{\lambda\downarrow0}|\mathbb S^n| c_{n,q-1}
 \int_{C_i}\frac{d\mathbf y}{(\lambda^2+|\mathbf y-\mathbf c|^2)^{(n+q-1)/2}}
 =|\mathbb S^n| c_{n,q-1}\int_{C_i-\mathbf c}\frac{d\mathbf y}{|\mathbf y|^{n+q-1}} .
\]
As $\mathbf c'-\mathbf c\in C_i\setminus\{0\}$ and $C_i\cap(-C_i)=\{0\}$, we have
\[
 C_i-\mathbf c\subset C_i-\mathbf c',\qquad -\mathbf c'\notin C_i-\mathbf c.
\]
Since $C_i-\mathbf c$ is closed, a small ball about $-\mathbf c'$ is disjoint from it and meets the interior of $C_i-\mathbf c'$.
The integrand is positive, so $|E_i(\mathbf c')|>|E_i(\mathbf c)|$.

For $w'$ sufficiently close to $w$ and $\lambda>0$ sufficiently small, we set
$\mathbf z=\Phi^{-1}(\lambda^nw',|\mathbb S^n|-\lambda^n\sum_{i<q}w'_i)$.
Apply Lemma~\ref{lem:fan-geometry} at $p(\mathbf z)$.
For $i<q$, the cap $\{f_i<f_q\}$ in \eqref{eq:pairwise-cap} has angular radius $r_{iq}$.
By \eqref{eq:model-chamber-volumes} and \eqref{eq:un-cap-inclusions},
\[
 \lambda^nw'_i=[\Phi(\mathbf z)]_i
 \le|\{f_i<f_q\}|\le|\mathbb S^n|-[\Phi(\mathbf z)]_q
 =\lambda^n\sum_{j<q}w'_j.
\]
The cap volume in \eqref{eq:un-cap-measures} is strictly increasing in the angular radius. Hence
\[
 r(\lambda^nw'_i)\le r_{iq}\le r\Big(\lambda^n\sum_{j<q}w'_j\Big).
\]
Since $w_i>0$ and $r(\tau)^n\sim\tau/\omega_n$ as $\tau\downarrow0$, we have
\[
 0<c\le\frac{r_{iq}}{\lambda}\le C
 \qquad(w'\to w,\ \lambda\downarrow0).
\]
Using \eqref{eq:un-cap-inclusions} and $r\cot r\to1$ as $r\downarrow0$, we obtain
\begin{equation}\label{eq:flat-bounds}
 0<c\le\langle\nu_{iq},\lambda\mathbf z\rangle
 =\lambda\cot r_{iq}=\frac{\lambda}{r_{iq}}\,r_{iq}\cot r_{iq}\le C .
\end{equation}
Since $(\nu_{iq})_{i<q}$ is a basis of $W$, \eqref{eq:flat-bounds} implies that $\lambda\mathbf z$ remains in a compact subset of $\operatorname{int}C_q$.
By \eqref{eq:flat-limits}, every limit point $\mathbf c$ satisfies $|E_i(\mathbf c)|=w_i$ for $i<q$.
By uniqueness, $\lambda\mathbf z\to\mathbf c$. The second limit in \eqref{eq:flat-limits} gives \eqref{eq:un-vertex}.
\end{proof}

We fix $i$ and regard $I$ as a function of $v_j$, $j\ne i$, with $v_i=|\mathbb S^n|-\sum_{j\ne i}v_j$.
Let $\widehat v=\Phi^{-1}(v)$ and take the spherical cluster in Lemma~\ref{lem:fan-geometry}
at $p(\widehat v)$. By \eqref{eq:profile-first-variation} and \eqref{eq:un-cap-inclusions},
\[
 \partial_{v_j}I=(n-1)\langle\mathbf a_j-\mathbf a_i,\widehat v\rangle
 =(n-1)\langle\nu_{ji},\widehat v\rangle=(n-1)\cot r_{ji}.
\]
By \eqref{eq:un-cap-inclusions}, $E_j\subset\{f_j<f_i\}$, so $r(v_j)\le r_{ji}$.
Since $\cot$ is decreasing on $(0,\pi)$, \eqref{eq:un-cap-measures} gives
\[
 \partial_{v_j}I\le(n-1)\cot r(v_j)=P_{\rm cap}'(v_j).
\]
We set $v_j(s)=sv_j$ for $j\ne i$ and $v_i(s)=|\mathbb S^n|-\sum_{j\ne i}v_j(s)$.
After relabelling the $i$th chamber as the last one, we apply
\eqref{eq:un-vertex} with $\lambda=s^{1/n}$ to obtain $I(v(s))\to0$ as $s\downarrow0$. Thus
\begin{equation}\label{eq:binary-bound}
 I(v)=\int_0^1\sum_{j\ne i}v_j\partial_{v_j}I(v(s))\,ds
 \le\sum_{j\ne i}\int_0^1v_j P_{\rm cap}'(sv_j)\,ds
 =\sum_{j\ne i}P_{\rm cap}(v_j).
\end{equation}

\subsection{Harmonic extension}\label{sec:extension}
We write $N=(M,g_N)$ and take
\[
\begin{aligned}
 g_N&=\kappa g, & k&=1, & h(t)&=\sinh t &&\text{in Theorem~\ref{thm:ricci-positive}},\\
 g_N&=g,        & k&=0, & h(t)&=t       &&\text{in Theorem~\ref{thm:ricci-zero}}.
\end{aligned}
\]
In both cases we have \[\mathrm{Ric}_N\ge(n-1)k g_N.\]
We denote by $P_N$ the perimeter of $\Omega$ in $N$.

For $k=1$, $N$ is closed by the Bonnet--Myers theorem.
Since $|M|=|\mathbb S^n|$, we apply \eqref{eq:metric-scaling} with $c=\sqrt\kappa$ to obtain
\begin{equation}\label{eq:un-values}
 |N|=\kappa^{n/2}|\mathbb S^n|,\qquad
 \bar v_i:=\frac{|\Omega_i|_N}{|N|}|\mathbb S^n|=|\Omega_i|,\qquad
 P_N=\kappa^{(n-1)/2}P(\Omega).
\end{equation}
On $\mathcal X=(0,\infty)\times N$ we define the metrics
\[
 \bar g=dt^2+g_N,\qquad g_{\mathcal X}=h^{-2}\bar g .
\]
We identify $g_N$ and $\mathrm{Ric}_N$ with their pullbacks under the projection $(t,x)\mapsto x$.
The function $h$ satisfies \[h''=kh,\qquad (h')^2-1=kh^2.\]
By the conformal change formulas, we obtain
\begin{equation}\label{eq:un-conjugate}
 \begin{aligned}
 \mathrm{Ric}_{\mathcal X}+ng_{\mathcal X}
 &=\mathrm{Ric}_N+(n-1)\frac{h''}{h}\,dt^2
   +\left(\frac{h''}{h}-n\frac{(h')^2-1}{h^2}\right)\bar g\\
 &=\mathrm{Ric}_N+(n-1)k(dt^2-\bar g)\\
 &=\mathrm{Ric}_N-(n-1)kg_N\ge0,\\[3pt]
 \Delta_{\mathcal X}U
 &=h^{n+1}\partial_t(h^{1-n}U_t)+h^2\Delta_NU\\
 &=h^2\left(U_{tt}-(n-1)\frac{h'}{h}U_t+\Delta_NU\right),
 \qquad U\in C^2(\mathcal X).
 \end{aligned}
\end{equation}

\begin{lemma}\label{lem:un-kernels}
There exists a positive kernel $\mathcal K(t,x;y)$, symmetric in $x,y$, satisfying
\[
 \Delta_{\mathcal X}\mathcal K(\cdot,\cdot;y)=0\quad\text{for every }y\in N,\qquad
 \int_N\mathcal K(t,x;y)\,dV_N(y)=1\quad\text{for every }(t,x)\in\mathcal X.
\]
We define
\begin{equation}\label{eq:un-kernel}
 v_i(t,x)=|\mathbb S^n|\int_{\Omega_i}\mathcal K(t,x;y)\,dV_N(y).
\end{equation}
Then $v:\mathcal X\to\mathcal V_q$ has harmonic components and satisfies
\begin{equation}\label{eq:a1}
 v_i(t,\cdot)/|\mathbb S^n|\longrightarrow\mathbf1_{\Omega_i}
 \quad\text{almost everywhere on }N\quad(t\downarrow0).
\end{equation}
For $r=d_N(x,y)$ and $L_t(r)=2t/(t^2+r^2)$ we have
\begin{equation}\label{eq:un-bounds}
 |\mathbb S^n|\mathcal K(t,x;y)\le C L_t(r)^n,\qquad
 \frac{|\mathbb S^n|\mathcal K(t,x;y)}{L_t(r)^n}\to1\quad(t+r\to0).
\end{equation}
The estimate in \eqref{eq:un-bounds} holds for $0<t\le1$ when $k=1$, and for all $t>0$ when $k=0$.
The convergence in \eqref{eq:un-bounds} is locally uniform in $y$. For $k=0$ and fixed $y$,
\begin{equation}\label{eq:un-end-flat}
 \liminf_{t+r\to\infty}\frac{|\mathbb S^n|\mathcal K(t,x;y)}{L_t(r)^n}
 \ge\frac1\theta .
\end{equation}
\end{lemma}
We prove the lemma in Appendix~\ref{app:kernel-estimates}.
For $i<q$, the symmetry and normalization of $\mathcal K$ imply  $$\int_Nv_i\,dV_N=|\mathbb S^n|\,|\Omega_i|_N.$$
Since $v_i^2\le|\mathbb S^n|v_i$, we have
\begin{align*}
 \big\|v_i-|\mathbb S^n|\mathbf1_{\Omega_i}\big\|_2^2
 &=\int_N v_i^2\,dV_N-2|\mathbb S^n|\int_{\Omega_i}v_i\,dV_N+|\mathbb S^n|^2|\Omega_i|_N\\
 &\le2|\mathbb S^n|\int_{\Omega_i}(|\mathbb S^n|-v_i)\,dV_N\longrightarrow0,
\end{align*}
by  \eqref{eq:a1}  and the dominated convergence theorem.
Since $\sum_i(v_i-|\mathbb S^n|\mathbf1_{\Omega_i})=0$ almost everywhere, we have
\[
 \big\|v_q-|\mathbb S^n|\mathbf1_{\Omega_q}\big\|_2
 \le\sum_{i<q}\big\|v_i-|\mathbb S^n|\mathbf1_{\Omega_i}\big\|_2\longrightarrow0 .
\]
For each $i$ we also have $v_i\to|\mathbb S^n|\mathbf1_{\Omega_i}$ in $L^1_{\rm loc}(N)$, since for every compact $K\subset N$,
\[
 \big\|v_i-|\mathbb S^n|\mathbf1_{\Omega_i}\big\|_{L^1(K)}
 \le |K|_N^{1/2}\big\|v_i-|\mathbb S^n|\mathbf1_{\Omega_i}\big\|_{L^2(N)}\longrightarrow0 .
\]

\begin{lemma}\label{lem:un-sign}
For $k=0,1$, the harmonic extension $v$ in \eqref{eq:un-kernel} satisfies $\mathcal D\ge0$.
If $k=1$, then $v(t,\cdot)\to\bar v$ uniformly on $N$ as $t\to\infty$.
\end{lemma}
\begin{proof}
For $k=0$ we consider a unit-speed curve $s\mapsto(t(s),x(s))$ in $\mathcal X$ with $0\le s<a<\infty$.
Since $g_{\mathcal X}=t^{-2}(dt^2+g_N)$, we have
\[
 (t')^2+|x'|_{g_N}^2=t^2,\qquad
 |(\log t)'|\le1,\qquad |x'|_{g_N}\le t(s)\le e^a t(0).
\]
Since $\log t$ is Lipschitz, $t(s)$ has a positive finite limit as $s\uparrow a$.
The curve $x(s)$ has finite length and converges since $N$ is complete.
Hence $\mathcal X$ is complete. By \eqref{eq:un-conjugate} and Theorem~\ref{thm:schwarz}, we have $\mathcal D\ge0$.

For $k=1$ and fixed $x\in N$, the curve $t\mapsto(t,x)$ on $[1,\infty)$ has finite length $\int_1^\infty dt/\sinh t$.
Thus $\mathcal X$ is incomplete.
More precisely, the substitution $\sinh s=1/\sinh t$ gives $ds=-dt/\sinh t$ and
\[
 g_{\mathcal X}=ds^2+\sinh^2s\,g_N,\qquad s\in(0,\infty).
\]
Hence $\mathcal X$ is the hyperbolic cone over $N$, and its only incomplete end is the vertex $s=0$, that is, $t=\infty$.
For $\kappa=1$ the vertex is a smooth point and the completion of $\mathcal X$ is $\mathbb H^{n+1}$.
We therefore first show that $v$ extends continuously to the vertex with bounded gradient, and then apply the maximum principle with a barrier $h^{n-1}=\sinh^{1-n}s$ that blows up at the vertex.
We fix $i$ and set $B(t)=\|v_i(t,\cdot)-\bar v_i\|_{L^2(N)}$.
By \eqref{eq:un-values} and Lemma~\ref{lem:un-kernels}, we have
\begin{equation}\label{eq:a2}
 \int_N v_i(t,x)\,dV_N(x)=|\mathbb S^n|\,|\Omega_i|_N=|N|\bar v_i .
\end{equation}
Since $\mathrm{Ric}_N\ge(n-1)g_N$, we have $\lambda_1(N)\ge n$ by \cite{Lichnerowicz}. Thus
\begin{equation}\label{eq:a3}
 \int_N|d_Nv_i|^2\,dV_N\ge n\int_N(v_i-\bar v_i)^2\,dV_N=nB^2 .
     \end{equation}

 We differentiate $B^2$ and apply the Cauchy--Schwarz inequality to obtain
\[
 BB'=\int_N(v_i-\bar v_i)\partial_tv_i\,dV_N,\qquad
 (B')^2\le\int_N(\partial_tv_i)^2\,dV_N .
\]
Using \eqref{eq:un-conjugate} and the harmonicity of $v$ on $\mathcal X$, we have
\begin{equation}
\label{eq:a4}
 \partial_t^2v_i-(n-1)\coth t\,\partial_tv_i=-\Delta_Nv_i .
\end{equation}
We differentiate the identity for $BB'$, use \eqref{eq:a4} and
integrate by parts on $N$ to obtain
\begin{align*}
 BB''+(B')^2-(n-1)\coth t\,BB'
 &=\int_N\big((\partial_tv_i)^2-(v_i-\bar v_i)\Delta_Nv_i\big)\,dV_N\\
 &=\int_N\big((\partial_tv_i)^2+|d_Nv_i|^2\big)\,dV_N\\
 &\ge (B')^2+nB^2 ,
\end{align*}
where we have used \eqref{eq:a2} and \eqref{eq:a3}.
Thus, we have $$\mathcal L B\ge0, \quad \hbox{  on } \{B>0\},$$ where $$\mathcal L=\partial_t^2-(n-1)\coth t\,\partial_t-n.$$

We fix $T>1$. One can check readily that 
$\mathcal L (B(1)\frac{\cosh 1}{\cosh t}+B(T)\frac{\cosh t}{\cosh T}) \le 0$.
Apply the maximum principle on each component of $\{B>0\}\cap (1,T)$, we have
\[
 B(t)\le B(1)\frac{\cosh 1}{\cosh t}+B(T)\frac{\cosh t}{\cosh T}.
\]
Since the function $B$ is bounded, we have $B(T)/\cosh T\to0$ as $T\to\infty$.
Hence $B(t)\cosh t\le B(1)\cosh 1$ for all $t\ge1$.

For $t\ge 2$, the  standard interior elliptic estimates for $v_i-\bar v_i$ on $(t-1,t+1)\times N$ give
\[
 \sup_{x\in N}\big(|v_i(t,x)-\bar v_i|+|dv_i(t,x)|_{\bar g}\big)
 \le C\left(\int_{t-1}^{t+1}B(s)^2\,ds\right)^{1/2}\le Ce^{-t},
 \qquad t\ge2 .
\]
We can choose $C$ independently of $t$ since $\coth s$ and its derivatives are bounded for $s\ge1$.

For $0<t\le1$ we have $t\coth s\le t\coth(t/2)\le C$ on the $\bar g$-ball of radius $t/2$ about $(t,x)$.
We rescale this ball to unit size and apply the interior gradient estimate to obtain
\[
 t|dv_i(t,x)|_{\bar g}\le C\|v_i\|_\infty .
\]
The estimate for $t\ge2$ gives $v(t,\cdot)\to\bar v$ uniformly on $N$ as $t\to\infty$.
By the gradient estimates and the compactness of $[1,2]\times N$, we have
\[
 \sup_{\mathcal X}|dv|_{g_{\mathcal X}}
 =\sup_{\mathcal X}\sinh t\,|dv|_{\bar g}<\infty .
\]

For $0<\varepsilon<1$ we set $v_\varepsilon=(1-\varepsilon)v+\varepsilon\bar v$. Then
\[
 \Delta_{\mathcal X}v_\varepsilon=0,\qquad
 dv_\varepsilon=(1-\varepsilon)\,dv,\qquad
 (v_\varepsilon)_i\ge\varepsilon\bar v_i>0 .
\]
Since $v_\varepsilon(\mathcal X)$ lies in a compact subset of $\mathcal V_q$, both $I(v_\varepsilon)$ and $D^2I(v_\varepsilon)$ are bounded.
By \eqref{defn:mcD} and \eqref{eq:harmonic-profile-chain-rule}, the deficit $\mathcal D_\varepsilon$ of $v_\varepsilon$ satisfies
\[
 (n-1)|\mathbb S^n|\,\|\mathcal D_\varepsilon\|_\infty
 \le (n-1)\|I(v_\varepsilon)\|_\infty
 +\|D^2I(v_\varepsilon)\|_\infty\sup_{\mathcal X}|dv_\varepsilon|_{g_{\mathcal X}}^2<\infty .
\]
We apply \eqref{eq:un-conjugate} to $\coth t$ and $h^{n-1}$ and obtain
\[
 (\Delta_{\mathcal X}-n-1)\coth t=0,\qquad
 (\Delta_{\mathcal X}-n-1)\sinh^{n-1}t=-2n\sinh ^{n-1}t.
\]
By \eqref{eq:deficit-supersolution} and the maximum principle on $[a,T]\times N$, we have
\[
 -\mathcal D_\varepsilon(t,x)\le
 \|\mathcal D_\varepsilon\|_\infty
 \left(\frac{\coth t}{\coth a}
 +\frac{\sinh(t)^{n-1}}{\sinh(T)^{n-1}}\right),\qquad 0<a<t<T.
\]
For fixed $t$ and $\varepsilon$ we let $a\downarrow0$ and $T\to\infty$ to obtain $\mathcal D_\varepsilon\ge0$.
Hence $\mathcal D=\lim_{\varepsilon\downarrow0}\mathcal D_\varepsilon\ge0$.
\end{proof}
\subsection{The perimeter identity and rigidity}\label{sec:balance}
Let $\Omega$ be a cluster on a Riemannian manifold and $d\lambda$ a smooth positive density. We define the weighted perimeter measures of the chambers and of the cluster by
\[
 \mathfrak m_i=|D\mathbf1_{\Omega_i}|_\lambda,\qquad
 \mathfrak m=\tfrac12\sum_i\mathfrak m_i .
\]

\begin{lemma}\label{lem:partition-measures}
Let $\nu$ be a Radon measure.
If $\mathfrak m\le\nu\le\sum_{j\ne i}\mathfrak m_j$ for every $i$, then $\nu=\mathfrak m$.
\end{lemma}
\begin{proof}
We fix $i$ and let $E$ be a Borel subset of the reduced boundary of $\Omega_i$.
By the structure theorem for Caccioppoli partitions \cite[Chapter~4]{AFP00}, $\mathfrak m$-almost every point of $E$ belongs to the reduced boundary of exactly one other chamber.
We use the same density $d\lambda$ on both sides. Hence
\begin{equation}\label{eq:partition-measures}
 \mathfrak m(E)\le\nu(E)\le\sum_{j\ne i}\mathfrak m_j(E)
 =\mathfrak m_i(E)=\mathfrak m(E).
\end{equation}
Since $\nu\le2\mathfrak m$, both measures vanish outside the union of the reduced boundaries.
Thus $\nu=\mathfrak m$.
\end{proof}

In the rest of this section we take $d\lambda=dV_N$ and define
\begin{equation}\label{eq:common-density}
 F=\frac1{|\mathbb S^n|}\left(\frac{h'}h I(v)-\frac{\partial_t I(v)}{n-1}\right)
   =-\frac{h^{n-1}}{(n-1)|\mathbb S^n|}\partial_t\big(h^{1-n}I(v)\big).
\end{equation}
\begin{proposition}\label{prop:un-main}
For $0\le\phi\in C_c^\infty(N)$ and $t>0$,
\begin{equation}\label{eq:local-perimeter-identity}
 \begin{aligned}
 &\int_N\phi(x)F(t,x)\,dV_N(x)
 +\int_0^t\!\int_N\phi(x)\frac{\mathcal D(s,x)}{h(s)^2}\,dV_N(x)\,ds\\
 &=\int_N\phi\,d\mathfrak m
 +\frac1{(n-1)|\mathbb S^n|}\int_0^t\!\int_N I(v(s,x))\Delta_N\phi(x)\,dV_N(x)\,ds .
 \end{aligned}
\end{equation}
\end{proposition}
\begin{proof}
\firstproofpart{Step 1}{The lower bound as $t\downarrow0$}
Since $(h'/h)'=-h^{-2}$, \eqref{eq:un-conjugate} and \eqref{defn:mcD} give
\begin{equation}\label{eq:perimeter-derivative}
 (n-1)|\mathbb S^n|\partial_t F
 =-\frac{n-1}{h^2}I+(n-1)\frac{h'}h\partial_t I-\partial_t^2 I
 =\Delta_N I-\frac{(n-1)|\mathbb S^n|}{h^2}\mathcal D .
\end{equation}
By \eqref{eq:un-cap-inclusions}, $\langle\nu_{ij},\widehat v\rangle=\cot r_{ij}$.
In \eqref{eq:model-volume-differential} the contributions of each interface to $dv_i$ and $dv_j$ have opposite signs since $a_{ji}=a_{ij}$ and $\nu_{ji}=-\nu_{ij}$.
By \eqref{eq:schwarz-tensors}, we have
\[
 G_{ab}=\langle d\widehat v_a,d\widehat v_b\rangle_{g_{\mathcal X}}
 =h^2\langle d\widehat v_a,d\widehat v_b\rangle_{\bar g}.
\]
Thus \eqref{eq:facet-weights} gives
\[
 J:G=h^2\sum_{i<j}a_{ij}|d\cot r_{ij}|_{\bar g}^2,\qquad
 J:G_*(\widehat v)=\sum_{i<j}a_{ij}(1+\cot^2 r_{ij}).
\]
We apply \eqref{eq:model-profile-identities} and the Cauchy--Schwarz inequality to obtain
\begin{equation}\label{eq:perimeter-gradient}
 \begin{aligned}
 \frac12\sum_i|d_Nv_i|+\frac{|\partial_t I|}{n-1}
 &\le|\mathbb S^n|\sum_{i<j}a_{ij}\big(|d_N\cot r_{ij}|+|\cot r_{ij}\,\partial_t\cot r_{ij}|\big)\\
 &\le|\mathbb S^n|\Big(\sum_{i<j}a_{ij}(1+\cot^2 r_{ij})
                   \sum_{i<j}a_{ij}|d\cot r_{ij}|_{\bar g}^2\Big)^{1/2}\\
 &=\frac{|\mathbb S^n|}h\sqrt{(J:G_*(\widehat v))(J:G)}\le\frac Ih ,
 \end{aligned}
\end{equation}
where we have used \eqref{eq:schwarz-gram-deficit} and Lemma~\ref{lem:un-sign} in the last inequality.
Since $h'\ge1$, it follows from \eqref{eq:common-density} and \eqref{eq:perimeter-gradient} that
\begin{equation}\label{eq:a5}
 |\mathbb S^n|F=\frac{h'}h I(v)-\frac{\partial_t I(v)}{n-1}
 \ge\frac{I(v)}h-\frac{|\partial_t I(v)|}{n-1}
 \ge\frac12\sum_i|d_Nv_i| .
\end{equation}
We integrate \eqref{eq:perimeter-derivative} against $\phi$ and use $\mathcal D\ge0$ to obtain
\[
 \frac d{dt}\int_N\phi F\,dV_N
 \le\frac1{(n-1)|\mathbb S^n|}\int_N I\Delta_N\phi\,dV_N
 \le\frac{\|I\|_\infty\|\Delta_N\phi\|_{L^1(N)}}{(n-1)|\mathbb S^n|}
 =:C_\phi<\infty .
\]
Hence $\int_N\phi F(t)\,dV_N-C_\phi t$ is nonincreasing.
Thus $\lim_{t\downarrow0}\int_N\phi F(t)\,dV_N$ exists in $[0,\infty]$.
We use $v_i(t,\cdot)/|\mathbb S^n|\to\mathbf1_{\Omega_i}$ in $L^1_{\rm loc}(N)$,  the lower semicontinuity of the total variation and \eqref{eq:a5} to obtain
\begin{align*}
 \lim_{t\downarrow0}\int_N\phi F(t)\,dV_N
 &\ge\frac1{2|\mathbb S^n|}\sum_i\liminf_{t\downarrow0}\int_N\phi|d_Nv_i|\,dV_N\\
 &\ge\frac12\sum_i\int_N\phi\,d\mathfrak m_i=\int_N\phi\,d\mathfrak m .
\end{align*}

\proofpart{Step 2}{The upper bound as $t\downarrow0$}
We fix $b>1$. Since $\operatorname{supp}\phi$ is compact, we can choose $a>0$ so that $B_a(x)$ is a normal ball whenever $d_N(x,\operatorname{supp}\phi)\le a$.
In normal coordinates $y=\exp_x z$, we may assume that
\[
 b^{-1}\,dz\le dV_N(y)\le b\,dz,\qquad
 b^{-1}\,d\mathcal H^{n-1}(z)\le d\mathcal H_N^{n-1}(y)\le b\,d\mathcal H^{n-1}(z).
\]
By \eqref{eq:un-bounds} we may also assume that $|\mathbb S^n|\mathcal K\le bL_t^n$ on $B_a(x)$ for $0<t<a$, where $L_t=L_t(d_N(x,y))$.
On $2^\ell a\le d_N(x,y)<2^{\ell+1}a$ we have $L_t\le2t/(2^\ell a)^2$.
Hence \eqref{eq:un-bounds} and the Bishop--Gromov volume comparison imply
\[
 |\mathbb S^n|\int_{N\setminus B_a(x)}\mathcal K(t,x;y)\,dV_N(y)
 \le Ct^n\sum_{\ell\ge0}(2^\ell a)^{-n}\le C_at^n .
\]
We identify $T_xN$ with $e^\perp$ and set
\[
 E=\varrho_e\big(t^{-1}\exp_x^{-1}(\Omega_j\cap B_a(x))\big).
\]
By \eqref{eq:un-st}, the Jacobian of $z\mapsto\varrho_e(z/t)$ is $L_t(|z|)^n$. Thus
\begin{align*}
 |\mathbb S^n|\int_{\Omega_j\cap B_a(x)}\mathcal K(t,x;y)\,dV_N(y)&\le b^2|E|,\\
 |\mathbb S^n|\int_{B_a(x)\setminus\Omega_j}\mathcal K(t,x;y)\,dV_N(y)&\le b^2(|\mathbb S^n|-|E|).
\end{align*}
We add the estimate on $N\setminus B_a(x)$ to each inequality and obtain
\[
 \min\{v_j,|\mathbb S^n|-v_j\}\le b^2\min\{|E|,|\mathbb S^n|-|E|\}+C_at^n .
\]
Since $P_{\rm cap}'(\tau)=(n-1)\cot r(\tau)$, $P_{\rm cap}$ is nondecreasing and concave on $[0,|\mathbb S^n|/2]$.
As $P_{\rm cap}(0)=0$, it is also subadditive on this interval.
For $\tau,\tau'\in[0,|\mathbb S^n|/2]$ with $\tau\le b^2\tau'+C_at^n$, we therefore have
\[
 P_{\rm cap}(\tau)\le b^2P_{\rm cap}(\tau/b^2)
 \le b^2 P_{\rm cap}(\tau')+C_at^{n-1},
\]
where we used $(\tau/b^2-\tau')_+\le C_at^n$ and $P_{\rm cap}(s)=O(s^{(n-1)/n})$ at zero.
We take $\tau=\min\{v_j,|\mathbb S^n|-v_j\}$ and $\tau'=\min\{|E|,|\mathbb S^n|-|E|\}$.
By the symmetry of $P_{\rm cap}$ and the spherical isoperimetric inequality \cite{Levy,Schmidt43}, we obtain
\[
 P_{\rm cap}(v_j)\le b^2 P_{\rm cap}(|E|)+C_at^{n-1}
 \le b^2\operatorname{Per}_{\mathbb S^n}(E)+C_at^{n-1}.
\]
Here we use smooth approximation in volume and perimeter for sets of finite perimeter \cite[Chapter~3]{AFP00}.
By \eqref{eq:un-st} and the area comparison in normal coordinates, we have
\begin{align*}
 \operatorname{Per}_{\mathbb S^n}(E)
 &\le b\int_{B_a(x)}L_t^{n-1}\,d\mathfrak m_j
 +L_t(a)^{n-1}\mathcal H^{n-1}(\partial B_a(0))\\
 &\le b\int_{B_a(x)}L_t^{n-1}\,d\mathfrak m_j+C_at^{n-1}.
\end{align*}
Indeed, the interior trace of $\mathbf1_{\Omega_j}$ on $\partial B_a(x)$ is at most one and $L_t(a)\le2t/a^2$.
By \eqref{eq:binary-bound} and $h\ge t$, we have for every $i$
\[
 h^{1-n}I\le b^3\sum_{j\ne i}\int_{B_a(x)}(L_t/t)^{n-1}\,d\mathfrak m_j+C_a .
\]
We multiply by $\phi$, integrate over $N$ and obtain
\begin{align*}
 A(t):={}\int_N\phi h^{1-n}I\,dV_N
 -b^3\sum_{j\ne i}\int_N\phi(x)\int_{B_a(x)}(L_t/t)^{n-1}\,d\mathfrak m_j(y)\,dV_N(x)
 \le{}C_a\int_N\phi\,dV_N .
\end{align*}
For $L_t=2t/(t^2+d_N(x,y)^2)$, we have
\begin{equation}\label{eq:st-derivative}
 -\partial_t(L_t/t)^{n-1}=(n-1)t^{1-n}L_t^n,\qquad
 \int_{B_a(y)}\phi(x)L_t^n\,dV_N(x)\to|\mathbb S^n|\phi(y).
\end{equation}
The integral vanishes for $d_N(y,\operatorname{supp}\phi)>a$. For the remaining $y$ we use normal coordinates $x=\exp_y(t\xi)$ and obtain
\[
 \int_{B_a(y)}\phi(x)L_t^n\,dV_N(x)
 =\int_{|\xi|<a/t}\phi(\exp_y(t\xi))\left(\frac2{1+|\xi|^2}\right)^n
 \sqrt{\det g_N(t\xi)}\,d\xi .
\]
The integrand converges to $\phi(y)(2/(1+|\xi|^2))^n$ and is bounded by $C(2/(1+|\xi|^2))^n$ uniformly in $y$.
Thus \eqref{eq:st-derivative} follows from dominated convergence and \eqref{eq:un-st}.
We differentiate $A(t)$ and apply \eqref{eq:common-density}, Fubini's theorem and dominated convergence to obtain
\begin{align*}
 -\frac{t^{n-1}}{n-1}\frac d{dt}\int_N\phi h^{1-n}I\,dV_N
 &=|\mathbb S^n|(t/h)^{n-1}\int_N\phi F(t)\,dV_N,\\
 -\frac{t^{n-1}}{n-1}\frac d{dt}\int_N\phi(x)\int_{B_a(x)}(L_t/t)^{n-1}\,d\mathfrak m_j(y)\,dV_N(x)
 &=\int_N\int_{B_a(y)}\phi(x)L_t^n\,dV_N(x)\,d\mathfrak m_j(y)\\
 &\longrightarrow |\mathbb S^n|\int_N\phi\,d\mathfrak m_j .
\end{align*}
Since $h/t\to1$, Step~1 gives
\[
 \lim_{t\downarrow0}\frac{-t^{n-1}A'(t)}{(n-1)|\mathbb S^n|}
 =\lim_{t\downarrow0}\int_N\phi F(t)\,dV_N
 -b^3\sum_{j\ne i}\int_N\phi\,d\mathfrak m_j .
\]
If the right-hand side were positive, there would exist $c,t_0>0$ such that $-t^{n-1}A'(t)\ge c$ for $0<t<t_0$. Since $n\ge2$, we would have
\[
 A(t)=A(t_0)-\int_t^{t_0}A'(s)\,ds
 \ge A(t_0)+c\int_t^{t_0}s^{1-n}\,ds\longrightarrow\infty\qquad(t\downarrow0).
\]
This contradicts the upper bound for $A(t)$. We let $b\downarrow1$ and use Step~1 to obtain
\[
 \int_N\phi\,d\mathfrak m
 \le\lim_{s\downarrow0}\int_N\phi F(s)\,dV_N
 \le\sum_{j\ne i}\int_N\phi\,d\mathfrak m_j
 \qquad\text{for every }i .
\]
By linearity, the limit exists for every $\phi\in C_c^\infty(N)$.
Since $F\ge0$, the Riesz representation theorem gives a Radon measure $\nu$ on $N$ such that
\[
 \lim_{\varepsilon\downarrow0}\int_N\phi F(\varepsilon)\,dV_N
 =\int_N\phi\,d\nu .
\]
We have $\mathfrak m\le\nu\le\sum_{j\ne i}\mathfrak m_j$ for every $i$.
Hence $\nu=\mathfrak m$ by Lemma~\ref{lem:partition-measures}.

For $0<\varepsilon<t$ we integrate \eqref{eq:perimeter-derivative} against $\phi$ over $(\varepsilon,t)\times N$ and integrate by parts on $N$.
We have
\[
 \int_0^\varepsilon\!\int_N |I\Delta_N\phi|\,dV_N\,ds
 \le\varepsilon\|I\|_\infty\int_N|\Delta_N\phi|\,dV_N
 \longrightarrow0\qquad(\varepsilon\downarrow0).
\]
By the monotone convergence theorem, we have
\[
 \int_\varepsilon^t\!\int_N\phi\frac{\mathcal D}{h^2}\,dV_N\,ds
 \uparrow\int_0^t\!\int_N\phi\frac{\mathcal D}{h^2}\,dV_N\,ds
 \qquad(\varepsilon\downarrow0).
\]
This gives \eqref{eq:local-perimeter-identity}.
\end{proof}

\begin{lemma}\label{lem:perimeter-rigidity}
Suppose that the harmonic extension $v$ in \eqref{eq:un-kernel} satisfies $\mathcal D\equiv0$ on $\mathcal X$.
Then there is an isometry
\[
 N\longrightarrow
 \begin{cases}
  \mathbb S^n,& k=1,\\
  \mathbb R^n,& k=0,
 \end{cases}
\]
which maps $\Omega$ to a standard cluster up to null sets.
For $k=1$ we also have $\kappa=1$.
\end{lemma}
\begin{proof}
By \eqref{eq:local-zero-deficit}, $\widehat v=\Phi^{-1}\circ v$ satisfies \eqref{eq:schwarz-equality-system} on $\mathcal X$.
Since $g_{\mathcal X}=h^{-2}(dt^2+g_N)$ and $(h'/h)'=-h^{-2}$, we have
\[
 d\widehat v_t
 =\nabla^2_{\mathcal X}\widehat v(\partial_t,\cdot)-\frac{h'}h\,d\widehat v
 =\frac{\widehat v}{h^2}\,dt-\frac{h'}h\,d\widehat v
 =-d\left(\frac{h'}h\widehat v\right).
\]
Thus there is a constant vector $\mathbf c\in W$ such that
\[
 \partial_t(h\widehat v)
 =h\left(\widehat v_t+\frac{h'}h\widehat v\right)=h\mathbf c .
\]
We restrict the first equation in \eqref{eq:schwarz-equality-system} to $\{t\}\times N$ and use $(h')^2=1+kh^2$ to obtain
\[
 \nabla_N^2(h\widehat v)
 =\left(\frac{\widehat v}h+h'\widehat v_t\right)g_N
 =\left(h'\mathbf c+\frac{1-(h')^2}h\widehat v\right)g_N
 =(h'\mathbf c-kh\widehat v)\,g_N .
\]

For $k=1$ we use $h''=h$ and $\partial_t(h\widehat v)=h\mathbf c$ to obtain
\[
 \partial_t(h\widehat v-h'\mathbf c)=0,\qquad
 \nabla_N^2(h\widehat v-h'\mathbf c)=-(h\widehat v-h'\mathbf c)g_N .
\]
By Lemma~\ref{lem:un-kernels},
\[
 v_1(t,\cdot)\longrightarrow|\mathbb S^n|\mathbf1_{\Omega_1}
 \quad\text{a.e.\ on }N\qquad (t\downarrow0).
\]
Since $0<|\Omega_1|_N<|N|$, $v_1(t,\cdot)$ is nonconstant for all sufficiently small $t>0$. 
As $v=\Phi(\widehat v)$, at least one component of $h\widehat v-h'\mathbf c$ is nonconstant on $N$.
By Obata's theorem \cite{RicciObata}, $N$ is isometric to $\mathbb S^n$. Thus $\kappa=1$ by \eqref{eq:un-values}.

For $k=0$ and $i<q$, \eqref{eq:un-kernel} and \eqref{eq:un-bounds} give $v_i(t,x)\le Ct^{-n}w_i\to0$ as $t\to\infty$.
If $\mathbf c=0$, then $t\widehat v(t,x)=\widehat v(1,x)$ and hence $v(t,x)\to\Phi(0)\in\mathcal V_q$, a contradiction.
We choose $a$ with $c_a\ne0$. At $t=1$ we have $\nabla_N^2(\widehat v_a(1,\cdot)/c_a)=g_N$.
By Tashiro's theorem \cite{Tashiro}, $N$ is isometric to $\mathbb R^n$.

We fix $e\in\mathbb S^n$ and identify $N$ with $\mathbb S^n$ for $k=1$ and with $e^\perp$ for $k=0$.
We define $p=(p_0,\mathbf p)$ by
\[
 h(t)p(t,x)=
 \begin{cases}
  (\cosh t,x),& k=1,\\[2pt]
  (1,x)+\dfrac{|x|^2+t^2-1}{2}\,\ell_e,& k=0.
 \end{cases}
\]
For $k=0$ we have $\langle(1,x),\ell_e\rangle_L=-1$ and $\langle\ell_e,\ell_e\rangle_L=0$.
In both cases $p_0>0$ and $\langle hp,hp\rangle_L=-h^2$, so $p$ takes values in $\mathbb H^{n+1}$.
Since $\langle p,dp\rangle_L=0$ and $(h')^2=1+kh^2$, we obtain
\[
 h^2\langle dp,dp\rangle_L
 =\langle d(hp),d(hp)\rangle_L+(h')^2\,dt^2
 =g_N-kh^2\,dt^2+(h')^2\,dt^2=\bar g .
\]
Thus $p$ is a local isometry. We also have
\[
 \begin{aligned}
 \coth t&=p_0, & x&=(\sinh t)\mathbf p &&\text{for } k=1,\\
 t^{-1}&=p_0-\langle\mathbf p,e\rangle, & x&=t\pi_{e^\perp}\mathbf p &&\text{for } k=0.
 \end{aligned}
\]
These identities determine $t$ and $x$ uniquely, so $p$ is injective. The map $\widehat v\circ p^{-1}$ satisfies \eqref{eq:schwarz-equality-system} on the connected open set $p(\mathcal X)$.
By Lemma~\ref{lem:hyperbolic-equality-chambers}, there is a standard spherical cluster $S$ such that
\[
 v_i(t,x)=|\mathbb S^n|\,\omega_{p(t,x)}(S_i)
 \qquad\text{for all }(t,x)\in\mathcal X,\quad 1\le i\le q .
\]
We fix $x$ and let $t\downarrow0$. By the definition of $p$ and \eqref{eq:un-st}, we have
\[
 \begin{aligned}
 p_0&=\coth t\longrightarrow\infty,
 &\frac{\mathbf p}{p_0}&=\frac{x}{\cosh t}\longrightarrow x
 &&\text{for } k=1,\\[4pt]
 p_0&=\frac{1+|x|^2+t^2}{2t}\longrightarrow\infty,
 &\frac{\mathbf p}{p_0}&=\frac{2x+(|x|^2+t^2-1)e}{1+|x|^2+t^2}\longrightarrow\varrho_e(x)
 &&\text{for } k=0.
 \end{aligned}
\]
Since $\partial S_i$ is contained in a finite union of round spheres and $\varrho_e$ is a diffeomorphism onto $\mathbb S^n\setminus\{e\}$, the limiting point lies outside $\partial S_i$ for almost every $x$.
By \eqref{eq:visual-boundary-limit} and Lemma~\ref{lem:un-kernels}, up to null sets we have
$\Omega_i=S_i$ for $k=1$ and $\Omega_i=\varrho_e^{-1}S_i$ for $k=0$.
For $k=0$, we must have $e\in S_q$. Otherwise $e\in\overline{S_i}$
for some $i<q$. The local coordinates constructed in Step~2 of the proof of Proposition~\ref{prop:model-equations} give $|S_i\cap B_\delta(e)|\ge c\delta^n$ for all sufficiently small $\delta>0$.
Since the conformal factor of $\varrho_e^{-1}$ is at least $2/\delta^2$ there, we obtain
\[
 w_i\ge\left(\frac2{\delta^2}\right)^n|S_i\cap B_\delta(e)|
 \ge 2^nc\delta^{-n},
\]
a contradiction as $\delta\downarrow0$.
\end{proof}

\subsection{Proofs of Theorems~\ref{thm:ricci-positive} and~\ref{thm:ricci-zero}}\label{sec:sphere}\label{sec:euclid}
\begin{proof}[Proof of Theorem~\ref{thm:ricci-positive}]
We take $\phi=1$ in \eqref{eq:local-perimeter-identity}. By Lemma~\ref{lem:un-sign}, $v(t,\cdot)\to\bar v$ uniformly on $N$ as $t\to\infty$.
Since $h'/h\to1$ and \eqref{eq:perimeter-gradient} gives $|\partial_t I|\le(n-1)I/h\to0$, we have $F\to I(\bar v)/|\mathbb S^n|$ uniformly on $N$. Thus
\begin{equation}\label{eq:sphere-gap}
 P_N-\frac{|N|}{|\mathbb S^n|}I(\bar v)=\int_0^\infty\!\int_N\frac{\mathcal D}{\sinh^2t}\,dV_N\,dt\ge0 .
\end{equation}

By \eqref{eq:un-values}, we have $\bar v_i=|\Omega_i|$ and
\[
 P_N-\frac{|N|}{|\mathbb S^n|}I(\bar v)
 =\kappa^{(n-1)/2}\big(P(\Omega)-\sqrt\kappa\,I(\bar v)\big).
\]
Thus \eqref{eq:sphere-gap} gives \eqref{eq:ricci-partitions}, with equality if and only if $\mathcal D\equiv0$.
By Lemma~\ref{lem:perimeter-rigidity}, $\kappa=1$ and an isometry of $M$ onto $\mathbb S^n$ carries $\Omega$ to a standard spherical cluster up to null sets.
The converse follows from \eqref{eq:spherical-model-area}.
\end{proof}

\begin{proof}[Proof of Theorem~\ref{thm:ricci-zero}]
\firstproofpart{Step 1}{The asymptotic behavior of $v_i$ and $I(v)$ as $t\to\infty$}
We fix $x_0\in N$ and write
\[
 r=\frac{d_N(x_0,x)}{T},\qquad dV_T=T^{-n}dV_N .
\]
For each $a>0$ and $i<q$, we have
\begin{equation}\label{eq:flat-mass}
 \int_N\left|T^nv_i(aT,x)-\frac{w_i}{\theta}L_a(r)^n\right|dV_T\to0\qquad(T\to\infty).
\end{equation}
Since $|d_N(x,y)/T-r|\le d_N(x_0,y)/T$ and $|(\log L_a)'|\le1/a$, we have
\[
 \left|\log\frac{T L_{aT}(d_N(x,y))}{L_a(r)}\right|
 =|\log L_a(d_N(x,y)/T)-\log L_a(r)|\le\frac{d_N(x_0,y)}{aT}.
\]
Thus for fixed $y$ the quotient tends to one uniformly in $x$.
We claim that for every $\varepsilon>0$ and all sufficiently large $T$,
\[
 T^nv_i(aT,x)\ge\left(\frac{w_i}{\theta}-\varepsilon\right)L_a(r)^n
 \qquad\text{for all }x\in N .
\]
Otherwise, along a sequence $T\to\infty$ there would be points $x_T$ where the inequality fails.
By Fatou's lemma, \eqref{eq:un-kernel} and \eqref{eq:un-end-flat}, we would have
\begin{align*}
 \frac{w_i}{\theta}-\varepsilon
 &\ge\liminf_{T\to\infty}\frac{T^n v_i(aT,x_T)}{L_a(d_N(x_0,x_T)/T)^n}\\
 &\ge\int_{\Omega_i}\liminf_{T\to\infty}
 \frac{|\mathbb S^n|T^n\mathcal K(aT,x_T;y)}{L_a(d_N(x_0,x_T)/T)^n}\,dV_N(y)
 \ge\frac{w_i}{\theta},
\end{align*}
a contradiction.

By Bishop--Gromov volume comparison and \eqref{eq:asymptotic-volume-ratio}, we have 
$$T^{-n}|B_{bT}(x_0)|_N\le\omega_n b^n, \qquad T^{-n}|B_{bT}(x_0)|_N\to\theta\omega_n b^n.$$
We write $L_a(r)^n=\int_r^\infty -(L_a^n)'(b)\,db$. By Fubini's theorem and dominated convergence,
\begin{align*}
 \int_N L_a(r)^n\,dV_T
 &=\int_0^\infty\frac{|B_{bT}(x_0)|_N}{T^n}\big(-(L_a^n)'(b)\big)\,db
 \longrightarrow\theta\int_{\mathbb R^n}L_a(|x|)^n\,dx=\theta|\mathbb S^n|,\\
 \int_{r>R}L_a(r)^n\,dV_T
 &\le\omega_n\int_R^\infty b^n\big(-(L_a^n)'(b)\big)\,db
 \le C\int_R^\infty b^{-n-1}\,db\le CR^{-n}.
\end{align*}
For $1\le a\le2$ and $b>0$ we have
\[
 -b^n(L_a^n)'(b)=\frac{2n(2a)^n b^{n+1}}{(a^2+b^2)^{n+1}}
 \le C\min\{b^{n+1},b^{-n-1}\}.
\]

We fix $a>0$ and $i<q$. By the symmetry and normalization of $\mathcal K$, we have
\[
 \int_N\left(T^nv_i(aT,x)-\frac{w_i}{\theta}L_a(r)^n\right)dV_T
 =|\mathbb S^n|w_i-\frac{w_i}{\theta}\int_N L_a(r)^n\,dV_T\longrightarrow0 .
\]
Let $\varepsilon>0$. For all sufficiently large $T$, the lower bound for $T^nv_i(aT,x)$ gives
\[
 \left|T^nv_i(aT,x)-\frac{w_i}{\theta}L_a(r)^n\right|
 \le T^nv_i(aT,x)-\frac{w_i}{\theta}L_a(r)^n+2\varepsilon L_a(r)^n .
\]
We integrate this inequality over $N$ and obtain
\[
 \limsup_{T\to\infty}\int_N\left|T^nv_i(aT,x)-\frac{w_i}{\theta}L_a(r)^n\right|\,dV_T
 \le 2\varepsilon\theta|\mathbb S^n| .
\]
Since $\varepsilon>0$ is arbitrary, \eqref{eq:flat-mass} follows.

We fix $R\ge1$ and set $\lambda=L_a(r)/(T\theta^{1/n})$.
On $B_{RT}(x_0)$ we have $L_a(r)\ge L_a(R)>0$.
For every $\varepsilon>0$, Chebyshev's inequality and \eqref{eq:flat-mass} give
\begin{align*}
 \varepsilon V_T\big(B_{RT}(x_0)\cap\{|\lambda^{-n}v_i(aT,\cdot)-w_i|>\varepsilon\}\big)
 &\le\int_{B_{RT}(x_0)}|\lambda^{-n}v_i(aT,x)-w_i|\,dV_T\\
 &\le\frac{\theta}{L_a(R)^n}
 \int_N\left|T^nv_i(aT,x)-\frac{w_i}{\theta}L_a(r)^n\right|\,dV_T
 \longrightarrow0 .
\end{align*}
We set
\[
 f_T(x)=\left|T^{n-1}I(v(aT,x))-
 \theta^{1/n-1}I_{\mathbb R^n}(w)L_a(r)^{n-1}\right|
\]
and claim that
\begin{equation}\label{eq:flat-area}
 \int_{B_{RT}(x_0)} f_T\,dV_T\longrightarrow0\qquad(T\to\infty).
\end{equation}
Indeed, on $B_{RT}(x_0)$ we have $\lambda\to0$ uniformly and $$(T\lambda)^{n-1}=\theta^{1/n-1}L_a(r)^{n-1}\le\theta^{1/n-1}(2/a)^{n-1}.$$
We apply \eqref{eq:un-vertex} with $w'_i=\lambda^{-n}v_i(aT,x)$ for $i<q$.
For every $\varepsilon>0$ there is a $\delta>0$ such that, for all sufficiently large $T$,
\[
 V_T\big(B_{RT}(x_0)\cap\{f_T>\varepsilon\}\big)
 \le\sum_{i<q}V_T\big(B_{RT}(x_0)\cap\{|w'_i-w_i|>\delta\}\big)\longrightarrow0 .
\]
By \eqref{eq:un-bounds}, $T^nv_i(aT,x)\le C_aw_i$. Thus \eqref{eq:binary-bound} with $i=q$ and the bound for $P_{\rm cap}$ at zero give
\[
 T^{n-1}I(v(aT,x))\le C\sum_{i<q}\big(T^nv_i(aT,x)\big)^{(n-1)/n}
 \le C_a\sum_{i<q}w_i^{(n-1)/n}.
\]
Since $L_a(r)\le2/a$, it follows that $f_T\le C$ independently of $T$.
For any $\varepsilon>0$, volume comparison gives
\begin{align*}
 \int_{B_{RT}(x_0)}f_T\,dV_T
 &\le\varepsilon V_T(B_{RT}(x_0))
 +C V_T\big(B_{RT}(x_0)\cap\{f_T>\varepsilon\}\big)\\
 &\le\varepsilon\omega_n R^n+o(1).
\end{align*}
We let $T\to\infty$ and then $\varepsilon\downarrow0$ to obtain \eqref{eq:flat-area}.
\proofpart{Step 2}{The perimeter identity}
We fix $R\ge1$. For all sufficiently large $T$, we choose a smooth cutoff function $0\le\phi\le1$ as in Appendix~\ref{app:kernel-estimates}, with $\phi=1$ on $B_{RT}(x_0)$, $\operatorname{supp}\phi\subset B_{CRT}(x_0)$ and $|\Delta_N\phi|\le C/(RT)^2$.

By \eqref{eq:binary-bound} and volume comparison, we have
\[
 I\le C\sum_{i<q}v_i^{1-1/n},\qquad |B_{CRT}(x_0)|\le C(RT)^n .
\]
Since $\int_N v_i\,dV_N=|\mathbb S^n|w_i$ for $i<q$, H\"older's inequality gives
\begin{align*}
 \int_{B_{CRT}(x_0)} I\,dV_N
 &\le C|B_{CRT}(x_0)|^{1/n}\sum_{i<q}\left(\int_Nv_i\,dV_N\right)^{1-1/n}\\
 &\le CRT\sum_{i<q}(|\mathbb S^n|w_i)^{1-1/n}\le CRT .
\end{align*}
The bound on $|\Delta_N\phi|$ now gives
\[
 \left|\int_0^{aT}\!\int_N I\Delta_N\phi\,dV_N\,dt\right|
 \le\frac{C}{(RT)^2}\int_0^{aT}RT\,dt
 \le\frac CR,\qquad 1\le a\le2 .
\]
We set $t=aT$ in \eqref{eq:local-perimeter-identity}. We multiply both sides by $a^{1-n}$ and integrate in $a$ from $1$ to $2$.
Since $h(t)=t$, \eqref{eq:common-density} gives
\begin{align*}
 a^{1-n}F(aT,x)
 &=-\frac{T^{n-1}}{(n-1)|\mathbb S^n|}
 \left.\partial_t\big(t^{1-n}I(v(t,x))\big)\right|_{t=aT}\\
 &=-\frac1{(n-1)|\mathbb S^n|T}
 \partial_a\big(a^{1-n}I(v(aT,x))\big).
\end{align*}
We integrate in $a$ and use $dV_N=T^n\,dV_T$ to obtain
\begin{align*}
 \int_1^2 a^{1-n}\int_N\phi F(aT)\,dV_N\,da
 &=\frac{T^{n-1}}{(n-1)|\mathbb S^n|}
\int_N\phi\big(I(v(T,x))-2^{1-n}I(v(2T,x))\big)\,dV_T \\
&=\frac{\theta^{1/n-1}I_{\mathbb R^n}(w)}{(n-1)|\mathbb S^n|}
 \int_N\phi\big(L_1(r)^{n-1}-2^{1-n}L_2(r)^{n-1}\big)\,dV_T+o_{T\to\infty}(1).
\end{align*}
For the second equality we used \eqref{eq:flat-area} with $a=1,2$ and the inclusion $\operatorname{supp}\phi\subset B_{CRT}(x_0)$.
By \eqref{eq:st-derivative},
\[
 L_1(r)^{n-1}-2^{1-n}L_2(r)^{n-1}=(n-1)\int_1^2 a^{1-n}L_a(r)^n\,da .
\]
By Step~1 the difference is integrable even for $n=2$. Since $\phi=1$ for $r\le R$ and $0\le\phi\le1$, we have
\begin{align*}
 &0\le\int_N(1-\phi)\big(L_1(r)^{n-1}-2^{1-n}L_2(r)^{n-1}\big)\,dV_T\\
 &\qquad\le(n-1)\int_1^2 a^{1-n}\int_{\{r>R\}}L_a(r)^n\,dV_T\,da\le CR^{-n}.
\end{align*}
We have $L_a(r)=a^{-1}L_1(r/a)$ and $dV_{aT}=a^{-n}dV_T$. Thus Step~1 gives
\[
 \int_N L_a(r)^n\,dV_T
 =\int_N L_1(r/a)^n\,dV_{aT}
 \longrightarrow\theta|\mathbb S^n|\qquad(T\to\infty).
\]
Since $aT\ge T$, the convergence is uniform for $1\le a\le2$.
By Fubini's theorem and the estimate on $\{r>R\}$, we have
\begin{align*}
 &\int_1^2 a^{1-n}\int_N\phi F(aT)\,dV_N\,da\\
 &\quad=\frac{\theta^{1/n-1}I_{\mathbb R^n}(w)}{|\mathbb S^n|}
 \int_1^2 a^{1-n}\int_N L_a(r)^n\,dV_T\,da+O(R^{-n})+o_{T\to\infty}(1)\\
 &\quad=\theta^{1/n}I_{\mathbb R^n}(w)\int_1^2a^{1-n}\,da+O(R^{-n})+o_{T\to\infty}(1).
\end{align*}

We take $t=T$ in \eqref{eq:local-perimeter-identity}.
Since $F,\mathcal D\ge0$ and $\phi=1$ on $B_{RT}(x_0)$, we have
\[
 \int_0^T\!\int_{B_{RT}(x_0)}\frac{\mathcal D}{t^2}\,dV_N\,dt
 \le\int_0^T\!\int_N\phi\frac{\mathcal D}{t^2}\,dV_N\,dt
 \le\int_N\phi\,d\mathfrak m+\frac CR\le P_N+\frac CR .
\]
By the monotone convergence theorem, we may let $T\to\infty$ on the left-hand side and conclude that $\mathcal D/t^2$ is integrable on $(0,\infty)\times N$.
For fixed $R$, $\phi\to1$ pointwise as $T\to\infty$.
We apply dominated convergence to the integrals of $\phi$ with respect to $\mathfrak m$ and of $\phi\mathcal D/t^2$ with respect to $dt\,dV_N$.
By \eqref{eq:local-perimeter-identity} and the bounds $O(R^{-1})$ and $O(R^{-n})$, we obtain
\begin{align*}
 P_N\int_1^2 a^{1-n}\,da
 &=\theta^{1/n}I_{\mathbb R^n}(w)\int_1^2 a^{1-n}\,da\\
 &\quad+\left(\int_1^2 a^{1-n}\,da\right)
 \int_0^\infty\!\int_N\frac{\mathcal D}{t^2}\,dV_N\,dt\\
 &\quad+O(R^{-1})+O(R^{-n})+o_{T\to\infty}(1).
\end{align*}
We let $T\to\infty$ and then $R\to\infty$. We divide by $\int_1^2a^{1-n}\,da$ and obtain
\begin{equation}\label{eq:euclid-gap}
 P_N-\theta^{1/n} I_{\mathbb R^n}(w)=\int_0^\infty\!\int_N\frac{\mathcal D}{t^2}\,dV_N\,dt\ge0 .
\end{equation}

Suppose that an isometry of $M$ onto $\mathbb R^n$ carries $\Omega$ to a standard Euclidean cluster $E$ up to null sets.
Then $\theta=1$ and $|E_i|=w_i$ for $i<q$. By \eqref{eq:euclidean-model-area}, we have
\[
 P(\Omega)=P(E)=I_{\mathbb R^n}(w)=\theta^{1/n}I_{\mathbb R^n}(w).
\]
If equality holds in \eqref{eq:ricci-zero}, then \eqref{eq:euclid-gap} gives $\mathcal D\equiv0$.
By Lemma~\ref{lem:perimeter-rigidity}, such an isometry exists.

By \eqref{eq:ricci-zero}, the infimum in \eqref{eq:horn-best-constant} is at least $\theta^{1/n}$.
To prove the reverse inequality, we fix geodesic balls $B_\rho(x_i)$ $(2\le i<q)$ with smooth boundaries such that
\[
 \overline{B_\rho(x_i)}\subset B_1(x_0)\quad(2\le i<q),\qquad
 \overline{B_\rho(x_i)}\cap\overline{B_\rho(x_j)}=\varnothing\quad(2\le i<j<q).
\]
We take $r>1$ and let $\Omega$ be the partition of $M$ into the sets
\[
 B_r(x_0)\setminus\bigcup_{2\le i<q}B_\rho(x_i),\qquad
 B_\rho(x_i)\quad(2\le i<q),\qquad
 M\setminus B_r(x_0).
\]
The coarea formula for $d_N(x_0,\cdot)$ gives
\[
 \operatorname{Per}(B_r(x_0))=\frac{d}{dr}|B_r(x_0)|
 \qquad\text{for almost every }r>1.
\]
Since the balls $B_\rho(x_i)$ have pairwise disjoint closures in $B_r(x_0)$, we have
\[
 \operatorname{Per}\left(B_r(x_0)\setminus\bigcup_{2\le i<q}B_\rho(x_i)\right)
 =\operatorname{Per}(B_r(x_0))+\sum_{i=2}^{q-1}\operatorname{Per}(B_\rho(x_i)).
\]
The right-hand side is also the sum of the perimeters of the other chambers.
Thus \eqref{eq:cluster-perimeter} gives
\[
 P(\Omega)=\operatorname{Per}(B_r(x_0))+\sum_{i=2}^{q-1}\operatorname{Per}(B_\rho(x_i))
 =\frac{d}{dr}|B_r(x_0)|+O(1).
\]
By Bishop--Gromov volume comparison, $|B_r(x_0)|/r^n$ is nonincreasing. Hence
\[
 \frac{d}{dr}|B_r(x_0)|\le\frac nr|B_r(x_0)|\qquad\text{for almost every }r>1.
\]
Let $E$ be a standard Euclidean cluster with the same finite chamber volumes $w$ as $\Omega$.
Since $|\mathbb R^n\setminus E_q|=\sum_{i<q}w_i=|B_r(x_0)|$, the Euclidean isoperimetric inequality gives
\[
 I_{\mathbb R^n}(w)\ge\operatorname{Per}(E_q)\ge n\omega_n^{1/n}|B_r(x_0)|^{(n-1)/n}.
\]
Thus for almost every $r>1$ we have
\[
 \theta^{1/n}\le\frac{P(\Omega)}{I_{\mathbb R^n}(w)}
 \le\left(\frac{|B_r(x_0)|}{\omega_n r^n}\right)^{1/n}
 +O\big(|B_r(x_0)|^{-(n-1)/n}\big)\longrightarrow\theta^{1/n}.\qedhere
\]
\end{proof}

\section{Bakry--Ledoux isoperimetric comparison for clusters}\label{sec:gaussian}

\subsection{A parabolic Schwarz lemma}\label{sec:parabolic-heat}
Let $q\ge2$ and let $W$ be a Euclidean space of dimension $q-1$. We choose $\mathbf a_1,\ldots,\mathbf a_q$ in $W$ satisfying \eqref{eq:simplex-sites} and define $C_i$ by \eqref{eq:reference-cones}.
We write $\phi_j(\mathbf x)=(2\pi)^{-j/2}e^{-|\mathbf x|^2/2}$ and $d\gamma=\phi_{q-1}\,d\mathbf x$ on $W$.
As in Section~\ref{sec2}, we set
\begin{equation}\label{eq:weights}
 V_i(\mathbf z)=\gamma(C_i-\mathbf z),\qquad
 J(\mathbf z)=-\sum_i\mathbf a_i\otimes\nabla V_i(\mathbf z) .
\end{equation}
By Lemma~\ref{lem:fan-volume-inverse}, $V:W\to\Delta_q^\circ$ is a diffeomorphism and $J$ is a positive definite Hessian.
The weights $a_{ij}$ are given by \eqref{eq:facet-weights} with $\rho_{n,q-1}$ replaced by $\phi_{q-1}$.
After an orthogonal change of coordinates, the vertices of any regular simplex with $q$ vertices in $W$ have the form
\[
 -\lambda\mathbf a_i-\mathbf z,\qquad i=1,\ldots,q,
\]
where $\lambda>0$ and $\mathbf z\in W$.
Since the $\mathbf a_i$ have the same norm,
\[
 |\mathbf x+\mathbf z+\lambda\mathbf a_i|^2-|\mathbf x+\mathbf z+\lambda\mathbf a_j|^2
 =2\lambda\langle\nu_{ij},\mathbf x+\mathbf z\rangle.
\]
Thus $C_i-\mathbf z$ is the corresponding Voronoi cell by \eqref{eq:reference-cones}.
Since $V$ is injective and $\gamma$ is orthogonally invariant, the perimeter depends only on $v=V(\mathbf z)$.
By \eqref{eq:weighted-per} and \eqref{eq:facet-weights}, we have
\[
 I_q(v)=\sum_{i<j}a_{ij}=\operatorname{tr}J .
\]
On $F_{ij}$ we have $\langle\mathbf x,\nu_{ij}\rangle=0$. Hence
\begin{equation}\label{eq:gaussian-facet-integral}
 a_{ij}(\mathbf z)=\phi_1(\langle\nu_{ij},\mathbf z\rangle)
 \int_{F_{ij}}\phi_{q-2}(\mathbf x-\pi_{\nu_{ij}^\perp}\mathbf z)\,d\mathcal H^{q-2}(\mathbf x).
\end{equation}
If $q=2$, we have
\[
 F_{12}=\{0\},\qquad \phi_0(0)=1,\qquad
 a_{12}(\mathbf z)=\phi_1(\langle\nu_{12},\mathbf z\rangle).
\]
Since $F_{ij}$ is convex, Pr\'ekopa's theorem \cite{Pre73,BL} implies that the integral in \eqref{eq:gaussian-facet-integral} is log-concave in $\mathbf z$ for $q>2$.
We differentiate \eqref{eq:gaussian-facet-integral} and use $\pi_{\nu_{ij}^\perp}\nu_{ij}=0$ to obtain
\[
 Da_{ij}[\nu_{ij}]=-a_{ij}\langle\nu_{ij},\mathbf z\rangle,\qquad
 -D^2\log a_{ij}\ge\nu_{ij}\otimes\nu_{ij}.
\]
The symmetry of $DJ$ and \eqref{eq:facet-weights} imply
\begin{equation}\label{eq:heat-trace-derivative}
 \nabla\operatorname{tr}J=\operatorname{div}J
 =\sum_{i<j}Da_{ij}[\nu_{ij}]\nu_{ij}
 =-\sum_{i<j}a_{ij}\langle\nu_{ij},\mathbf z\rangle\nu_{ij}
 =-J\mathbf z .
\end{equation}

We write $\Phi_{\rm G}(r)=\int_{-\infty}^r\phi_1(s)\,ds$ and
$I_\gamma=\phi_1\circ\Phi_{\rm G}^{-1}$, with $I_\gamma(0)=I_\gamma(1)=0$.
By \eqref{eq:weights}, $V_j(\mathbf z)=\int_{C_j}\phi_{q-1}(\mathbf x-\mathbf z)\,d\mathbf x$. We differentiate in $\mathbf z$ and obtain
\[
 \nabla V_j(\mathbf z)=\int_{C_j}(\mathbf x-\mathbf z)\phi_{q-1}(\mathbf x-\mathbf z)\,d\mathbf x
 =\int_{C_j-\mathbf z}\mathbf x\,d\gamma .
\]
Since $\sum_j\nabla V_j=0$, we may replace $\mathbf a_j$ by $\mathbf a_j-\mathbf a_i$ in
$\operatorname{tr}J=-\sum_j\langle\mathbf a_j,\nabla V_j\rangle$. For each $i$ we obtain
\begin{equation}\label{eq:heat-binary}
 I_q(v)=\sum_{j\ne i}\langle\nu_{ij},\nabla V_j\rangle
 \le\sum_{j\ne i}I_\gamma(v_j)\le\frac{q-1}{\sqrt{2\pi}} .
\end{equation}
For the first inequality we fix $j\ne i$ and choose $H=\{\mathbf x:\langle\nu_{ij},\mathbf x\rangle\ge b\}$ with $\gamma(H)=v_j$.
By the definition of $H$, we have
\[
 (\langle\nu_{ij},\mathbf x\rangle-b)(\mathbf1_H-\mathbf1_{C_j-\mathbf z})\ge0 .
\]
We integrate this inequality with respect to $\gamma$. Since $\gamma(H)=\gamma(C_j-\mathbf z)$, the terms involving $b$ cancel. Hence
\[
 \langle\nu_{ij},\nabla V_j\rangle\le\int_H\langle\nu_{ij},\mathbf x\rangle\,d\gamma
 =\int_b^\infty s\phi_1(s)\,ds=\phi_1(b)=I_\gamma(v_j).
\]
The last inequality in \eqref{eq:heat-binary} follows from $\phi_1\le1/\sqrt{2\pi}$.

Let $(M,g,\mu)$ be as in Theorem~\ref{thm:main}. We denote the weighted Laplacian by
\[
 L_fu=\Delta u-\langle\nabla f,\nabla u\rangle .
\]
For $t\ge0$ we set
\[
 s(t)=\sqrt{\frac{1-e^{-2\rho t}}{\rho}} .
\]
Then $s(0)=0$. For $t>0$, one can check
\begin{equation}\label{eq:sigma-s}
 \sigma(t):=\frac{s'(t)}{s(t)}=\frac{\rho}{e^{2\rho t}-1},\qquad
 \sigma'=-\frac{2\rho^2e^{2\rho t}}{(e^{2\rho t}-1)^2}=-2\sigma(\sigma+\rho).
\end{equation}
For a smooth solution $v:(0,\infty)\times M\to\Delta_q^\circ$ of $\partial_t v=L_fv$,
as before we consider $\widehat v=V^{-1}\circ v$ and $\mathbf u=-\sum_i v_i\mathbf a_i$.
We use the notation and summation convention of Section~\ref{sec:schwarz-analysis}. Here $d$, $\nabla$ and $\nabla^2$ denote spatial derivatives.
In particular, $G_{ab}=\langle\nabla\widehat v_a,\nabla\widehat v_b\rangle$.
We now evaluate $J$ and its derivatives at $\widehat v$. By \eqref{eq:model-volume-differential},
\[
 d\mathbf u=J\,d\widehat v,\qquad \partial_t\mathbf u=J\partial_t\widehat v .
\]
As in \eqref{eq:volume-laplacian-chain}, the chain rule gives
\[
 L_f\mathbf u=\Delta\mathbf u-d\mathbf u(\nabla f)
 =J\Delta\widehat v+DJ:G-J\,d\widehat v(\nabla f)
 =JL_f\widehat v+DJ:G .
\]
Since $\partial_t\mathbf u=L_f\mathbf u$, we obtain
\[
 0=(\partial_t-L_f)\mathbf u=J(\partial_t-L_f)\widehat v-DJ:G .
\]
By \eqref{eq:heat-trace-derivative}, we have
\[
 dI_q(v)=-\widehat v_a\,du_a,\qquad
 \partial_t I_q(v)=-\widehat v_a\partial_t u_a .
\]
We take the weighted divergence of the first identity and obtain
\[
 L_fI_q(v)=-\langle d\widehat v_a,du_a\rangle-\widehat v_a L_fu_a .
\]
Since $\partial_tu_a=L_fu_a$, we have
\begin{equation}\label{eq:heat-profile}
 (\partial_t-L_f)I_q(v)=\langle d\widehat v_a,du_a\rangle=J:G .
\end{equation}

Let $\mathcal D_\gamma:=\sigma I_q(v)-J:G .$

\begin{lemma}[Parabolic Schwarz lemma]\label{thm:parabolic}
Let $v:(0,\infty)\times M\to\Delta_q^\circ$ be a smooth solution of $\partial_tv=L_fv$.
Then $\mathcal D_\gamma\ge0$. If $\mathcal D_\gamma\equiv0$, then
\begin{equation}\label{eq:heat-parallel}
 \nabla^2\widehat v_a=0,\qquad G=\sigma\,{\rm Id},\qquad
 ({\rm Ric}_f-\rho g)(\nabla\widehat v_a,\cdot)=0 .
\end{equation}
\end{lemma}
\begin{proof}
We apply the polarized Bochner formula to $\widehat v_a$ and $u_a$ and sum over $a$.
Since $(\partial_t-L_f)\mathbf u=0$, we obtain
\begin{align*}
 (L_f-\partial_t)(J:G)-2J_{ab}{\rm Ric}_f(\nabla\widehat v_a,\nabla\widehat v_b)
 &=2\langle\nabla^2\widehat v_a,\nabla^2u_a\rangle-\langle d((\partial_t-L_f)\widehat v_a),du_a\rangle\\
 &=2|\nabla^2\widehat v|_J^2+\langle DJ:G,J^{-1}(DJ:G)\rangle-(D^2J:G):G .
\end{align*}
For the second equality we have used \eqref{eq:bochner-cancellation} with $\mathbf w=(\partial_t-L_f)\widehat v=J^{-1}(DJ:G)$.
Let $T=G+\mathsf S$ be as in Lemma~\ref{lem:facet-matching}. By \eqref{eq:match-norm} and \eqref{eq:schw-contractions},
\begin{align*}
 \langle DJ:G,J^{-1}(DJ:G)\rangle-(D^2J:G):G
 &=\sum_{i<j}\left(\frac{Da_{ij}[T\nu_{ij}]^2}{a_{ij}}-D^2a_{ij}[T\nu_{ij},T\nu_{ij}]\right)\\
 &=-\sum_{i<j}a_{ij}D^2\log a_{ij}[T\nu_{ij},T\nu_{ij}] .
\end{align*}
Here we used $-a_{ij}D^2\log a_{ij}=a_{ij}^{-1}Da_{ij}\otimes Da_{ij}-D^2a_{ij}$.
Since $\mathsf S$ is skew-symmetric, we have
\[
 \langle T\nu_{ij},\nu_{ij}\rangle
 =\langle G\nu_{ij},\nu_{ij}\rangle+\langle\mathsf S\nu_{ij},\nu_{ij}\rangle
 =G[\nu_{ij},\nu_{ij}] .
\]
From $-D^2\log a_{ij}\ge\nu_{ij}\otimes\nu_{ij}$, we obtain
\begin{align*}
 (L_f-\partial_t)(J:G)-2J_{ab}{\rm Ric}_f(\nabla\widehat v_a,\nabla\widehat v_b)
 &=2|\nabla^2\widehat v|_J^2-\sum_{i<j}a_{ij}D^2\log a_{ij}[T\nu_{ij},T\nu_{ij}]\\
 &\ge2|\nabla^2\widehat v|_J^2+\sum_{i<j}a_{ij}G[\nu_{ij},\nu_{ij}]^2 .
\end{align*}
By \eqref{eq:sigma-s} and \eqref{eq:heat-profile}, we have
$$(\partial_t-L_f)(\sigma I_q(v))=-2\sigma(\sigma+\rho)I_q(v)+\sigma(J:G).$$
By the identities
\[
 J:G=\sum_{i<j}a_{ij}G[\nu_{ij},\nu_{ij}],\qquad
 I_q(v)=\sum_{i<j}a_{ij},
\]
we have
\[
 \sum_{i<j}a_{ij}G[\nu_{ij},\nu_{ij}]^2-2\sigma(J:G)+\sigma^2 I_q(v)
 =\sum_{i<j}a_{ij}\big(G[\nu_{ij},\nu_{ij}]-\sigma\big)^2 .
\]
We add $(3\sigma+2\rho)\mathcal D_\gamma$ to $(\partial_t-L_f)\mathcal D_\gamma$ and obtain
\begin{equation}\label{eq:bochner}
 \begin{aligned}
 (\partial_t-L_f+3\sigma+2\rho)\mathcal D_\gamma
 &=(L_f-\partial_t)(J:G)-2(\rho+\sigma)(J:G)+\sigma^2 I_q(v)\\
 &\ge2|\nabla^2\widehat v|_J^2
 +2J_{ab}({\rm Ric}_f-\rho g)(\nabla\widehat v_a,\nabla\widehat v_b)\\
 &\quad+\sum_{i<j}a_{ij}\big(G[\nu_{ij},\nu_{ij}]-\sigma\big)^2
 \ge\frac{\mathcal D_\gamma^2}{I_q(v)} .
 \end{aligned}
\end{equation}
At each point we choose an orthonormal basis of $W$ diagonalizing $J$ as in \eqref{eq:bochner-nonnegative-terms}. By \eqref{eq:weighted-curvature},
\[
 \sum_{a,b}J_{ab}({\rm Ric}_f-\rho g)(\nabla\widehat v_a,\nabla\widehat v_b)
 =\sum_a J_{aa}({\rm Ric}_f-\rho g)(\nabla\widehat v_a,\nabla\widehat v_a)\ge0 .
\]
For the last inequality we use Cauchy--Schwarz and $\sum_{i<j}a_{ij}=I_q(v)$ to obtain
\[
 \mathcal D_\gamma^2
 =\Big(\sum_{i<j}a_{ij}(\sigma-G[\nu_{ij},\nu_{ij}])\Big)^2
 \le I_q(v)\sum_{i<j}a_{ij}(\sigma-G[\nu_{ij},\nu_{ij}])^2 .
\]
Suppose that $\mathcal D_\gamma\equiv0$. Since $J>0$ and $a_{ij}>0$, \eqref{eq:bochner} gives
\[
 \nabla^2\widehat v_a=0,\qquad
 ({\rm Ric}_f-\rho g)(\nabla\widehat v_a,\cdot)=0,\qquad
 G[\nu_{ij},\nu_{ij}]=\sigma\quad(i<j).
\]
By polarization as in \eqref{eq:match-polar}, we obtain $G=\sigma\,{\rm Id}$.

Fix $0<b<T$ and set
\[
 w=J:G-\sigma(t-b)I_q(v),\qquad t>b .
\]
At time $\tau=t-b$, the solution $(\tau,x)\mapsto v(b+\tau,x)$ has deficit $-w(t,x)$.
By \eqref{eq:bochner} and \eqref{eq:heat-binary}, we have on $\{w>0\}$
\[
 (\partial_t-L_f)w
 \le-\big(3\sigma(t-b)+2\rho\big)w-\frac{w^2}{I_q(v)}
 \le-cw^2,\qquad c=\frac{\sqrt{2\pi}}{q-1}.
\]
For $o\in M$ and $0<r\le R$, we set
\[
 \chi_R(x)=\min\{1,(2-d(o,x)/R)_+\},\qquad
 |d\chi_R|\le R^{-1}\quad\text{a.e.}
\]
Since $I_q(v)>0$ on the compact set $[b,T]\times\operatorname{supp}\chi_R$, we have
\[
 \frac{w}{I_q(v)}=\frac{J:G}{I_q(v)}-\sigma(t-b)\longrightarrow-\infty
 \qquad(t\downarrow b)
\]
uniformly on $\operatorname{supp}\chi_R$.
Thus $\chi_Rw_+(t,\cdot)=0$ for $t$ sufficiently close to $b$.
We compute
\[
 \langle dw,d(\chi_R^6w_+)\rangle
 =|d(\chi_R^3w_+)|^2-9\chi_R^4w_+^2|d\chi_R|^2
 \ge-\frac9{R^2}\chi_R^4w_+^2 .
\]
We multiply the inequality for $w$ by $\chi_R^6w_+$ and integrate by parts over $M$ to obtain
\begin{equation}\label{eq:heat-test}
 \frac12\frac d{dt}\int_M\chi_R^6w_+^2\,d\mu
 +c\int_M\chi_R^6w_+^3\,d\mu
 \le\frac9{R^2}\int_M\chi_R^4w_+^2\,d\mu .
\end{equation}
Integrating \eqref{eq:heat-test} over $(b,T)$ and using H\"older's inequality and $\mu(M)=1$, we obtain
\begin{align*}
 \frac12\int_M\chi_R^6w_+(T)^2\,d\mu+c\|\chi_R^2w_+\|_3^3
 &\le\frac9{R^2}\|\chi_R^2w_+\|_2^2\le\frac{9(T-b)^{1/3}}{R^2}\|\chi_R^2w_+\|_3^2 .
\end{align*}
Since $\chi_R=1$ on $B_r(o)$, we have
\[
 \|w_+\|_{L^3((b,T)\times B_r(o))}\le\|\chi_R^2 w_+\|_3
 \le\frac{9(T-b)^{1/3}}{cR^2} .
\]
Letting $R\to\infty$ we obtain $w\le0$ on $(b,T)\times B_r(o)$ for every $T>b$ and $r>0$.
We then let $b\downarrow0$ to obtain $\mathcal D_\gamma\ge0$.
\end{proof}

As in \eqref{eq:perimeter-gradient}, we count each facet twice in \eqref{eq:model-volume-differential} and obtain
\begin{equation}\label{eq:chamber-gradient}
 \frac12\sum_i|dv_i|\le\sum_{i<j}a_{ij}|d\langle\nu_{ij},\widehat v\rangle|\le\sqrt{I_q(v)(J:G)}\le\sqrt\sigma I_q(v) .
\end{equation}
For $q=2$ we have $v_1=\Phi_{\rm G}(-\langle\nu_{12},\widehat v\rangle)$ by \eqref{eq:reference-cones} and \eqref{eq:weights}.
Since $\phi_1$ is even, \eqref{eq:gaussian-facet-integral} gives
\[
 I_2(v)=a_{12}(\widehat v)=\phi_1(\langle\nu_{12},\widehat v\rangle)=I_\gamma(v_1).
\]
As $dv_2=-dv_1$, it follows from \eqref{eq:chamber-gradient} that $|dv_1|\le\sqrt\sigma I_\gamma(v_1)$.

\subsection{Proof of Theorem~\ref{thm:main}}
\begin{proof}
\firstproofpart{Step 1}{The perimeter identity}
Set $P_t=e^{tL_f}$, $v_i=P_t\mathbf1_{\Omega_i}$ and $F=I_q(v)/s$.
By Appendix~\ref{app:heat-semigroup}, $P_t$ has a positive kernel and satisfies
\[
 P_t1=1,\qquad \int_M P_th\,d\mu=\int_M h\,d\mu
 \quad\text{for }h\in L^2(\mu).
\]
Since $\mu(\Omega_i)>0$, we have $v_i>0$ for $t>0$. Also $\sum_i v_i=P_t1=1$, so $v\in\Delta_q^\circ$.
For a finite measure $\nu$ on $M$ we define $P_t\nu$ by
\[
 \int_M h\,d(P_t\nu)=\int_M P_th\,d\nu \]
 for every bounded Borel function $h$ on  $M$.

By Appendix~\ref{app:heat-semigroup}, for every set $E$ of finite weighted perimeter we have
\begin{equation}\label{eq:heat-bv}
 \frac{I_\gamma(P_t\mathbf1_E)}{s(t)}\,d\mu\le P_t|D\mathbf1_E|_\mu .
\end{equation}
We use the notation of Lemma~\ref{lem:partition-measures} with $d\lambda=d\mu$.
We apply \eqref{eq:chamber-gradient}, \eqref{eq:heat-binary} and \eqref{eq:heat-bv} with $E=\Omega_j$. Since $s\sqrt\sigma=e^{-\rho t}$, we obtain for every $i$
\[
 \frac{e^{\rho t}}2\sum_j|dv_j|\,d\mu\le F\,d\mu
 \le\frac1{s(t)}\sum_{j\ne i}I_\gamma(v_j)\,d\mu
 \le\sum_{j\ne i}P_t\mathfrak m_j .
\]
For $h\in C_c^\infty(M)$ we integrate $\partial_sP_sh=P_sL_fh$ from $0$ to $t$. Since $P_s$ is positive and $P_s1=1$, we obtain
\[
 P_th-h=\int_0^t P_sL_fh\,ds,\qquad
 \|P_th-h\|_\infty\le\int_0^t\|P_sL_fh\|_\infty\,ds\le t\|L_fh\|_\infty .
\]
By the definition of $P_t\mathfrak m_j$ and $P_t1=1$, we have
\[
 \int_M(1-h)\,d(P_t\mathfrak m_j)
 =\int_M(1-P_th)\,d\mathfrak m_j\longrightarrow\int_M(1-h)\,d\mathfrak m_j .
\]
Given $\varepsilon>0$, we choose $0\le h\le1$ in $C_c^\infty(M)$ such that $\int_M(1-h)\,d\mathfrak m_j<\varepsilon$ for all $j$.
Thus the measures $P_t\mathfrak m_j$ are tight as $t\downarrow0$ and have mass $\mathfrak m_j(M)$.
Since $F(t)\,d\mu\le\sum_{j\ne i}P_t\mathfrak m_j$, the measures $F(t)\,d\mu$ are also tight and have uniformly bounded mass.

Let $t_k\downarrow0$. After passing to a subsequence, we may assume that $F(t_k)\,d\mu$ converges weakly to a finite measure $\nu$.
Fix $0\le h\in C_c^\infty(M)$. We have $v_j(t_k)\to\mathbf1_{\Omega_j}$ in $L^2(\mu)$ and $P_{t_k}h\to h$ uniformly.
By lower semicontinuity, we obtain for each $i$
\begin{align*}
 \int_M h\,d\mathfrak m
 &\le\frac12\sum_j\liminf_{k\to\infty}\int_M h|dv_j(t_k)|\,d\mu\\
 &\le\lim_{k\to\infty}\int_M hF(t_k)\,d\mu=\int_M h\,d\nu\\
 &\le\lim_{k\to\infty}\sum_{j\ne i}\int_M P_{t_k}h\,d\mathfrak m_j
 =\sum_{j\ne i}\int_M h\,d\mathfrak m_j .
\end{align*}
Thus $\mathfrak m\le\nu\le\sum_{j\ne i}\mathfrak m_j$ for every $i$.
Lemma~\ref{lem:partition-measures} implies $\nu=\mathfrak m$.
Hence we have
\[
 \lim_{t\downarrow0}\int_M hF(t)\,d\mu=\int_M h\,d\mathfrak m
 \qquad\text{for every bounded continuous }h\text{ on }M .
\]
We take $h\equiv1$ and obtain
\[
 \lim_{t\downarrow0}\int_M F(t)\,d\mu=\mathfrak m(M)=P_\mu(\Omega).
\]

By \eqref{eq:heat-profile} and $s'=\sigma s$, we have
\[
 (\partial_t-L_f)F
 =\frac{J:G}{s}-\frac{s'}{s^2}I_q(v)
 =\frac{J:G-\sigma I_q(v)}s
 =-\frac{\mathcal D_\gamma}s .
\]
Since $F_{ij}\subset\nu_{ij}^\perp$, we have
\begin{align*}
 a_{ij}(\widehat v)
 &=\int_{F_{ij}}\phi_{q-1}(\mathbf x-\widehat v)\,d\mathcal H^{q-2}(\mathbf x)\\
 &\le\int_{\nu_{ij}^\perp}\phi_{q-1}(\mathbf x-\widehat v)\,d\mathcal H^{q-2}(\mathbf x)
 =\phi_1(\langle\nu_{ij},\widehat v\rangle).
\end{align*}
By Lemma~\ref{thm:parabolic} and \eqref{eq:heat-binary}, we have
$J:G\le\sigma I_q(v)\le C(q)\sigma$.
Since $s\,dF=-\widehat v_a\,du_a$ and $d\mathbf u=J\,d\widehat v$, the Cauchy--Schwarz inequality gives
\begin{align*}
 s^2|dF|^2
 &=|\langle\widehat v,J\,d\widehat v\rangle|^2
 \le (J:G)\langle J\widehat v,\widehat v\rangle\\
 &=(J:G)\sum_{i<j}a_{ij}\langle\nu_{ij},\widehat v\rangle^2
 \le C(q)\sigma\sup_{r\in\mathbb R}r^2\phi_1(r)\le C(q)\sigma .
\end{align*}
Fix $0<b<T$ and take $\chi_R$ as in the proof of Lemma~\ref{thm:parabolic}.
We multiply the equation for $F$ by $\chi_R$, integrate over $[b,T]\times M$ and integrate by parts on $M$ to obtain
\begin{align*}
 &\left|\int_M\chi_R\big(F(T)-F(b)\big)\,d\mu
 +\int_b^T\!\int_M\chi_R\frac{\mathcal D_\gamma}{s}\,d\mu\,dt\right|\\
 &\qquad=\left|\int_b^T\!\int_M\langle d\chi_R,dF\rangle\,d\mu\,dt\right|
 \le\frac{C(q)}R\int_b^T\frac{\sqrt{\sigma(t)}}{s(t)}\,dt
 \le\frac{C_b(T-b)}R .
\end{align*}
Since $\chi_R\uparrow1$ as $R\to\infty$, the monotone convergence theorem yields
\[
 \int_M F(T)\,d\mu+\int_b^T\!\int_M\frac{\mathcal D_\gamma}{s}\,d\mu\,dt
 =\int_M F(b)\,d\mu .
\]
We then let $b\downarrow0$ and use the limit of $\int_M F(b)\,d\mu$ to obtain
\[
 \int_M F(T)\,d\mu+\int_0^T\!\int_M\frac{\mathcal D_\gamma}{s}\,d\mu\,dt=P_\mu(\Omega).
\]
Since $M$ is connected, the kernel of $L_f$ in $L^2(\mu)$ consists of the constant functions.
By the spectral theorem and $\mu(M)=1$,
\[
 v_i(T)=P_T\mathbf1_{\Omega_i}\longrightarrow
 \int_M\mathbf1_{\Omega_i}\,d\mu=\mu(\Omega_i)
 \quad\text{in }L^2(\mu)\quad(T\to\infty).
\]
The function $I_q$ is continuous at $\mu(\Omega)$ and bounded by \eqref{eq:heat-binary}.
Thus $I_q(v(T))\to I_q(\mu(\Omega))$ in $L^1(\mu)$, and we have
\[
 \int_M F(T)\,d\mu
 =\sqrt{\frac{\rho}{1-e^{-2\rho T}}}\int_M I_q(v(T))\,d\mu
 \longrightarrow\sqrt\rho\,I_q(\mu(\Omega))
 \qquad(T\to\infty).
\]
By the monotone convergence theorem, we obtain
\begin{equation}\label{eq:heat-perimeter}
 P_\mu(\Omega)-\sqrt\rho\,I_q(\mu(\Omega))
 =\int_0^\infty\!\int_M\frac{\mathcal D_\gamma}{s}\,d\mu\,dt\ge0 .
\end{equation}

\proofpart{Step 2}{The equality case}
Suppose that equality holds in \eqref{eq:main}. Then  $\mathcal D_\gamma\equiv0$
from \eqref{eq:heat-perimeter}.
We set $\mathbf Y=s\widehat v$ and use \eqref{eq:heat-parallel} to obtain
\[
 \nabla^2\mathbf Y=0,\qquad
 d\mathbf Y\,(d\mathbf Y)^*=s^2G=s^2\sigma\,{\rm Id}=e^{-2\rho t}{\rm Id}.
\]
By \eqref{eq:heat-trace-derivative} and $G=\sigma\,{\rm Id}$, we have
\begin{align*}
 DJ:G&=\sigma(DJ:{\rm Id})=-\sigma J\widehat v,\\
 (\partial_t-L_f)\mathbf Y
 &=s'\widehat v+sJ^{-1}(DJ:G)
 =(s'-s\sigma)\widehat v=0 .
\end{align*}
Since $\nabla Y_a$ is parallel, $\Delta Y_a=0$ and $\mathrm{Ric}(\nabla Y_a,\cdot)=0$.
By \eqref{eq:heat-parallel}, $\nabla^2 f(\nabla Y_a,\cdot)=\rho\,dY_a$. Thus
\[
 d\partial_tY_a=dL_fY_a=-d\langle\nabla f,\nabla Y_a\rangle
 =-\nabla^2f(\nabla Y_a,\cdot)=-\rho\,dY_a .
\]
Hence $d((\partial_t+\rho)\mathbf Y)=0$. Since $L_f$ is independent of $t$ and annihilates spatial constants, we also have
\[
 \partial_t((\partial_t+\rho)\mathbf Y)
 =(\partial_t+\rho)L_f\mathbf Y=L_f((\partial_t+\rho)\mathbf Y)=0 .
\]
Thus $(\partial_t+\rho)\mathbf Y=\rho\mathbf y_0$ for some constant vector $\mathbf y_0\in W$.
We solve this equation and obtain, for some smooth $\mathbf y:M\to W$,
\[
 \mathbf Y(t,x)=\mathbf y_0+e^{-\rho t}(\mathbf y(x)-\mathbf y_0).
\]
It follows that
\begin{align*}
 0=\nabla^2\mathbf Y&=e^{-\rho t}\nabla^2\mathbf y,\\
 e^{-2\rho t}{\rm Id}=d\mathbf Y\,(d\mathbf Y)^*
 &=e^{-2\rho t}d\mathbf y\,(d\mathbf y)^* .
\end{align*}
Since $e^{-\rho t}L_f\mathbf y=\partial_t\mathbf Y=-\rho e^{-\rho t}(\mathbf y-\mathbf y_0)$, we obtain
\[
 \nabla^2\mathbf y=0,\qquad d\mathbf y\,(d\mathbf y)^*={\rm Id},\qquad L_f\mathbf y=-\rho(\mathbf y-\mathbf y_0).
\]
Since $d\mathbf y$ has rank $q-1$, we have $q-1\le n$. By Lemma~\ref{lem:coordinate-split} with
$\kappa=0$, $M$ is isometric to $W\times N_0$. Under this isometry, $\mathbf y$ is the projection onto $W$.
Since $y_a$ is a coordinate function on $W$, we have $\Delta y_a=0$ and
\[
 \partial_{y_a}f=-L_fy_a=\rho(y_a-y_{0,a}).
\]
We integrate with respect to $\mathbf y$ and obtain
\[
 f(\mathbf y,p)=\tfrac\rho2|\mathbf y-\mathbf y_0|^2+f(\mathbf y_0,p).
\]
Let  $f_{N_0}(p)=f(\mathbf y_0,p)-\tfrac{q-1}2\log\frac{2\pi}{\rho}$.
By \eqref{eq:gaussian-factor-density}, we obtain
\[
 e^{-f(\mathbf y,p)}
 =\left(\frac{\rho}{2\pi}\right)^{(q-1)/2}e^{-\rho|\mathbf y-\mathbf y_0|^2/2}e^{-f_{N_0}(p)}.
\]
Hence $d\mu=d\gamma_\rho^{\mathbf y_0}\,d\mu_{N_0}$, where $d\mu_{N_0}=e^{-f_{N_0}}dV_{g_{N_0}}$.
By Fubini's theorem, $\mu_{N_0}(N_0)=1$. The restriction of \eqref{eq:weighted-curvature} to $TN_0$ gives \eqref{eq:gaussian-complement}.

Since $\mathbf y_\#\mu=\gamma_\rho^{\mathbf y_0}$, the set $\mathbf y^{-1}(\bigcup_i\partial C_i)$ has $\mu$-measure zero.
For $x$ outside this set, $\mathbf Y(t,x)+s(t)\boldsymbol\xi\to\mathbf y(x)$ as $t\downarrow0$ for every $\boldsymbol\xi\in W$.
By \eqref{eq:weights} and $sC_i=C_i$, we have
\[
 v_i(t,x)=\int_W\mathbf1_{C_i}\big(\mathbf Y(t,x)+s(t)\boldsymbol\xi\big)
             \,d\gamma(\boldsymbol\xi)
 \longrightarrow\mathbf1_{C_i}(\mathbf y(x))
\]
by the dominated convergence theorem. Since $v_i(t,\cdot)\to\mathbf1_{\Omega_i}$ in $L^2(\mu)$,
we conclude that $\Omega_i=\mathbf y^{-1}(C_i)$ up to a set of $\mu$-measure zero.

Conversely, let $E=(E_i)_{i=1}^q$ be a standard simplicial cluster in $W$. Suppose that \eqref{eq:gauss-split} holds and that $\Omega_i=E_i\times N_0$ up to null sets.
We take the $E_i$ to be the closed Voronoi cells of the given regular simplex. Thus the interface between $E_i$ and $E_j$ is $E_i\cap E_j$ up to an $\mathcal H^{q-2}$-null set.
Since $|D\mathbf1_{\Omega_i}|_\mu=|D\mathbf1_{E_i}|_{\gamma_\rho^{\mathbf y_0}}\otimes\mu_{N_0}$ and $\mu_{N_0}(N_0)=1$,
we have $P_\mu(\Omega)=P_{\gamma_\rho^{\mathbf y_0}}(E)$.
Let $S(\mathbf y)=\sqrt\rho(\mathbf y-\mathbf y_0)$. Then $S_\#\gamma_\rho^{\mathbf y_0}=\gamma$ and
\[
 \gamma(S(E_i))=\gamma_\rho^{\mathbf y_0}(E_i)=\mu(\Omega_i).
\]
Thus $S(E)$ is a simplicial cluster with Gaussian volume vector $\mu(\Omega)$.
On each facet $E_i\cap E_j$ we have
\[
 d\mathcal H^{q-2}(\mathbf z)=\rho^{(q-2)/2}\,d\mathcal H^{q-2}(\mathbf y)
 \qquad\text{for }\mathbf z=S(\mathbf y).
\]
By \eqref{eq:gaussian-factor-density}, we obtain
\begin{align*}
 P_\mu(\Omega)
 &=\sum_{i<j}\int_{E_i\cap E_j}\rho^{(q-1)/2}\phi_{q-1}(S(\mathbf y))\,d\mathcal H^{q-2}(\mathbf y)\\
 &=\rho^{(q-1)/2}\rho^{-(q-2)/2}
 \sum_{i<j}\int_{S(E_i\cap E_j)}\phi_{q-1}(\mathbf z)\,d\mathcal H^{q-2}(\mathbf z)\\
 &=\sqrt\rho\,P_\gamma(S(E))=\sqrt\rho\,I_q(\mu(\Omega)).\qedhere
\end{align*}
\end{proof}

\section{Multi-bubble theorems}\label{sec:multibubble}
\begin{corollary}[Multi-bubble theorems]\label{cor:multibubble}
Let $n\ge2$.
\begin{enumerate}
\item For $2\le q\le n+2$, standard spherical clusters minimize perimeter
among $q$-clusters on $\mathbb S^n$ with the same volumes, and they are the
only minimizers up to isometries and null sets.
\item For $2\le q\le n+2$, standard Euclidean clusters minimize perimeter
among $q$-clusters in $\mathbb R^n$ with the same finite volumes, and they are
the only minimizers up to isometries and null sets.
\item For $2\le q\le n+1$, simplicial clusters in $\mathbb R^n$ minimize Gaussian perimeter among $q$-clusters with the same Gaussian measures.
Every minimizing cluster agrees with a simplicial cluster up to null sets.
\end{enumerate}
\end{corollary}

\begin{proof}[Proof of Corollary~\ref{cor:multibubble}]
For (1) we apply Theorem~\ref{thm:ricci-positive} with $M=\mathbb S^n$ and $\kappa=1$.
Uniqueness up to isometries follows from \cite[Corollary~10.12]{MN}.
For (2) we take $M=\mathbb R^n$ in Theorem~\ref{thm:ricci-zero}. Then $\theta=1$ by \eqref{eq:asymptotic-volume-ratio}.
Uniqueness up to isometries follows from Proposition~\ref{prop:euclid-profile}.

For (3) we apply Theorem~\ref{thm:main} with $\rho=1$, since the standard Gaussian on $\mathbb R^n$ has $\mathrm{Ric}_f=g$.
In the equality case, let
$b_i\in\mathbb R^{q-1}$ generate the Voronoi cells $C_i$ in
\eqref{eq:gauss-split}. We fix $p\in N_0$. Since
\begin{equation}\label{eq:voronoi-product-distance}
 d\big((y,z),(b_i,p)\big)^2=|y-b_i|^2+d_{N_0}(z,p)^2,
\end{equation}
the equidistant sites $(b_i,p)$ generate the cells $C_i\times N_0$.
Their preimages under the isometry in \eqref{eq:gauss-split} generate $\Omega$.

Conversely, the differences of $q$ equidistant sites in $\mathbb R^n$
span a $(q-1)$-plane by \eqref{eq:site-gram} after centering and rescaling.
In orthogonal coordinates the sites are $(b_i,b^\perp)$ with the same
$b^\perp\in\mathbb R^{n-q+1}$. By \eqref{eq:voronoi-product-distance} with
$p=b^\perp$, the chambers are $C_i\times\mathbb R^{n-q+1}$. The standard
Gaussian splits into the two standard Gaussian factors, so
\eqref{eq:gauss-split} gives equality.
\end{proof}
\appendix
\section{Kernel and heat semigroup estimates}\label{app:kernels}
\subsection{The cone integral}
\begin{proof}[Proof of Lemma~\ref{lem:cone-integral}]
We define $\rho_{n,n+1}$ on $\mathbb R^{n+1}$ as in \eqref{eq:fan-density}.
We use polar coordinates $x=r\xi$ and set
\[
 t=\sqrt r-\frac{p_0}{\sqrt r},
\]
and $2\sqrt r=t+\sqrt{t^2+4p_0}.$
Since $p_0^2=1+|\mathbf p|^2$, we have
\[
 1+|r\xi-\mathbf p|^2=r\big(t^2+2/K(p,\xi)\big),\qquad
 \frac{dr}{\sqrt r}=\left(1+\frac{t}{\sqrt{t^2+4p_0}}\right)dt .
\]
By symmetry, we have 
\begin{align*}
 \int_0^\infty\frac{r^n\,dr}{(1+|r\xi-\mathbf p|^2)^{n+1/2}}
 &=\int_{\mathbb R}\frac{1+t/\sqrt{t^2+4p_0}}
 {(t^2+2/K(p,\xi))^{n+1/2}}\,dt\\
 &=\int_{\mathbb R}\frac{dt}{(t^2+2/K(p,\xi))^{n+1/2}}\\
 &=K(p,\xi)^n\int_{\mathbb R}\frac{ds}{(s^2+2)^{n+1/2}},
\end{align*}
where $s=\sqrt{K(p,\xi)}\,t$. At $p=o$, we have $K(o,\xi)=1$ and
\[
 |\mathbb S^n|\int_0^\infty\rho_{n,n+1}(r\xi)r^n\,dr=1.
\]
Hence
\[
 \int_0^\infty\rho_{n,n+1}(r\xi-\mathbf p)r^n\,dr
 =\frac{K(p,\xi)^n}{|\mathbb S^n|}.
\] 

Since $\nu_{ij}\in W$, we have $\langle\nu_{ij},\mathbf x+w\rangle=\langle\nu_{ij},\mathbf x\rangle$
for $\mathbf x\in W$ and $w\in W^\perp$.
As $\operatorname{int}C_i$ is given by the strict inequalities in \eqref{eq:reference-cones},
\eqref{eq:reference-chambers} yields
\[
 \{r\xi:r>0,\ \xi\in\mathcal C_i\}
 =\{\mathbf x+w:\mathbf x\in\operatorname{int}C_i,\ w\in W^\perp\}.
\]
The boundary of $C_i$ has measure zero by Lemma~\ref{lem:reference-faces}. By \eqref{eq:visual-measure} and \eqref{eq:visual-volume-definition}, we have
\begin{align*}
 v_{\mathcal C_i}(p)
 &=\int_{\mathcal C_i}K(p,\xi)^n\,d\sigma(\xi)\\
 &=|\mathbb S^n|\int_{\mathcal C_i}\int_0^\infty
 \rho_{n,n+1}(r\xi-\mathbf p)r^n\,dr\,d\sigma(\xi)\\
 &=|\mathbb S^n|\int_{C_i}\int_{W^\perp}
 \rho_{n,n+1}(\mathbf x+w-\mathbf p)\,dw\,d\mathbf x.
\end{align*}
In the inner integral  we set
\[
 w=\pi_{W^\perp}\mathbf p+\sqrt{1+|\mathbf x-\mathbf z|^2}\,u,\qquad u\in W^\perp.
\]
Then
\begin{align*}
 1+|\mathbf x+w-\mathbf p|^2&=(1+|\mathbf x-\mathbf z|^2)(1+|u|^2),\\
 dw&=(1+|\mathbf x-\mathbf z|^2)^{(n+2-q)/2}\,du.
\end{align*}
By \eqref{eq:fan-density}, the inner integral is proportional to
$(1+|\mathbf x-\mathbf z|^2)^{-(n+q-1)/2}$. Its integral over $W$ is $1$, so
\[
 \int_{W^\perp}\rho_{n,n+1}(\mathbf x+w-\mathbf p)\,dw
 =\rho_{n,q-1}(\mathbf x-\mathbf z).
\]
Hence {by }\eqref{eq:model-volume-map} we obtain
\begin{align*}
 v_{\mathcal C_i}(p)
 &=|\mathbb S^n|\int_{C_i}\rho_{n,q-1}(\mathbf x-\mathbf z)\,d\mathbf x\\
 &=v_{\mathcal C_i}(p(\mathbf z))=[\Phi(\mathbf z)]_i\qquad. \qedhere
\end{align*}
\end{proof}

\subsection{The harmonic extension kernel}\label{app:kernel-estimates}
\begin{proof}[Proof of Lemma~\ref{lem:un-kernels}]
\firstproofpart{Step 1}{Construction of the kernel.}
For $h$ as in Section~\ref{sec:extension} we set $H(t)=n\int_0^t h(s)^{n-1}\,ds$.
In polar coordinates on $L=\mathbb R^{n+2}$ we define the metric
\[
 g_L=dt^2+\left(\frac{H(t)^2}{h(t)^{n-1}}\right)^{2/(n+1)}g_{\mathbb S^{n+1}},
 \qquad t=|\eta|,\quad \eta\in L\setminus\{0\}.
\]
Clearly, $h(t)/t$ and $H(t)/t^n$ extend to smooth even functions that equal $1$ at $t=0$.
Hence $(H^2/h^{n-1})^{1/(n+1)}$ has a smooth odd extension with derivative $1$ at $0$.
This shows that $g_L$ is smooth at the origin.
Since $d_L(0,\eta)=|\eta|$, every closed ball centered at $0$ is compact. Hence $L$ is complete.
For $k=0$ we have $H(t)=t^n$ and $g_L=dt^2+t^2g_{\mathbb S^{n+1}}$.

We identify $U\in C^2(\mathcal X)$ with the function $(x,\eta)\mapsto U(|\eta|,x)$ on $N\times(L\setminus\{0\})$.
We use $H'/h^{n-1}=n$ and \eqref{eq:un-conjugate} to compute
\begin{align*}
 H\Delta_{N\times L}(U/H)
 &=\frac{h^{n-1}}{H}\partial_t\!\left(\frac{HU_t-H'U}{h^{n-1}}\right)+\Delta_NU\\
 &=h^{n-1}\partial_t\!\left(h^{1-n}U_t\right)+\Delta_NU
 =h^{-2}\Delta_{\mathcal X}U .
\end{align*}

We choose relatively compact domains $N_j\uparrow N$ and $L_j\uparrow L$.
The Dirichlet heat kernels satisfy
\[
 p_s^{N_j\times L_j}((x,\eta),(y,\zeta))
 =p_s^{N_j}(x,y)\,p_s^{L_j}(\eta,\zeta).
\]
As $j\to\infty$, the three kernels increase pointwise to the corresponding minimal heat kernels \cite{Dodziuk,Gri09}. Hence
\[
 p_s^{N\times L}((x,\eta),(y,\zeta))=p_s^N(x,y)\,p_s^L(\eta,\zeta).
\]
We set $G=\int_0^\infty p_s^{N\times L}\,ds$.
Let $G_A(\cdot,0)$ be the Dirichlet Green function on $B_A(0)\subset L$.
By radial symmetry and the divergence theorem, we have
\[
 -|\mathbb S^{n+1}|\frac{H(t)^2}{h(t)^{n-1}}\partial_tG_A(t,0)=1
 \qquad(0<t<A).
\]
Since $G_A(A,0)=0$ and $(H^{-1})'=-nh^{n-1}/H^2$, we have
\[
 G_A(t,0)=\frac1{|\mathbb S^{n+1}|}\int_t^A\frac{h(s)^{n-1}}{H(s)^2}\,ds
 =\frac{H(t)^{-1}-H(A)^{-1}}{n|\mathbb S^{n+1}|}.
\]
The heat kernel on $N$ satisfies $\int_Np_s^N(x,y)\,dV_N(y)=1$ \cite{YauHeat}.
By Tonelli's theorem, we have for $t>0$
\[
 \int_NG((x,\eta),(y,0))\,dV_N(y)
 =\int_0^\infty p_s^L(\eta,0)\,ds
 =\lim_{A\to\infty}G_A(t,0)=\frac1{n|\mathbb S^{n+1}|H(t)} .
\]
In particular, $G\not\equiv+\infty$.
By \cite[Exercise~13.24 and Theorem~13.17]{Gri09}, $G$ is the minimal positive Green function of $-\Delta_{N\times L}$.

Since $p_s^L(\cdot,0)$ is radial, we define
\[
 \mathcal K(t,x;y)=n|\mathbb S^{n+1}|H(t)G((x,\eta),(y,0)),\qquad |\eta|=t>0 .
\]
The symmetry of $p_s^N$ gives $\mathcal K(t,x;y)=\mathcal K(t,y;x)>0$.
We integrate in $y$ and obtain
\[
 \int_N\mathcal K(t,x;y)\,dV_N(y)
 =n|\mathbb S^{n+1}|H(t)\int_N G((x,\eta),(y,0))\,dV_N(y)=1 .
\]
By \eqref{eq:un-kernel}, $v_i>0$ and $\sum_i v_i=|\mathbb S^n|$.
For fixed $y$, $\mathcal K/H$ is harmonic on $N\times(L\setminus\{0\})$. Hence
\[
 \Delta_{\mathcal X}\mathcal K=h^2H\Delta_{N\times L}(\mathcal K/H)=0 .
\]

Let $K\subset\mathcal X$ be compact. Harnack's inequality and the standard interior elliptic estimates give
\[
 \int_N\|\mathcal K(\cdot,\cdot;y)\|_{C^2(K)}\,dV_N(y)
 \le C_K\int_N\mathcal K(t,x;y)\,dV_N(y)=C_K,\qquad (t,x)\in K .
\]
We differentiate \eqref{eq:un-kernel} under the integral sign and obtain $\Delta_{\mathcal X}v_i=0$.
\proofpart{Step 2}{Kernel estimates and boundary convergence.}
We set
\[
 P=(y,0),\qquad Z=(x,\eta),\qquad r=d_N(x,y),\qquad R=d(Z,P)=\sqrt{t^2+r^2}.
\]
Since $L_t(r)=2t/R^2$ and $|\mathbb S^n|\,|\mathbb S^{n+1}|=2^{n+1}|\mathbb S^{2n+1}|$, we have
\begin{equation}\label{eq:kernel-green-ratio}
 \frac{|\mathbb S^n|\mathcal K(t,x;y)}{L_t(r)^n}
 =2n|\mathbb S^{2n+1}|\frac{H(t)}{t^n}R^{2n}G(Z,P).
\end{equation}
The standard local expansion of $G$ gives
\[
 2n|\mathbb S^{2n+1}|R^{2n}G(Z,P)=1+o(1)\qquad(R\downarrow0),
\]
uniformly for $P$ in compact sets.
Since $H(t)/t^n\to1$ as $t\downarrow0$, \eqref{eq:kernel-green-ratio} gives the limit in \eqref{eq:un-bounds}.
For $k=1$, the quotient in \eqref{eq:kernel-green-ratio} extends continuously to the compact set $[0,1]\times N\times N$ and is therefore bounded.

Suppose $k=0$. Since $|\eta|\le R$, the product metric and volume comparison give
\[
 \begin{gathered}
 B^N_{R/4}(x)\times B^{\mathbb R^{n+2}}_{R/4}(\eta)
 \subset B_{R/2}(Z)\subset N\times B^{\mathbb R^{n+2}}_{2R}(0),\\
 |B_{R/2}(Z)|\ge |B_{R/4}^N(x)|_N\,\omega_{n+2}(R/4)^{n+2}\ge c\theta R^{2n+2}.
 \end{gathered}
\]
By the symmetry of $p_s^N$ and Step~1, for $\zeta\ne0$ we have
\[
 \int_N G((x',\zeta),(y,0))\,dV_N(x')
 =\int_0^\infty p_s^L(\zeta,0)\,ds
 =\frac1{n|\mathbb S^{n+1}|\,|\zeta|^n}.
\]
Since $G(\cdot,P)$ is positive and harmonic on $B_R(Z)$,  Cheng--Yau's  Harnack inequality \cite{RicciCY} implies
\begin{align*}
 \theta R^{2n+2}G(Z,P)&\le C\int_{B_{R/2}(Z)}G(Q,P)\,dV(Q)\\
 &\le C\int_{|\zeta|<2R}|\zeta|^{-n}\,d\zeta\le CR^2 .
\end{align*}
Thus $G(Z,P)\le C/(\theta R^{2n})$, which proves \eqref{eq:un-bounds}.

For $A\ge1$ and $0<t\le1$, we use \eqref{eq:un-bounds} and volume comparison on the annuli $2^jAt\le r<2^{j+1}At$ to obtain
\[
 \int_{N\setminus B_{At}(x)}\mathcal K(t,x;y)\,dV_N(y)
 \le C\sum_{j\ge0}(2^jA)^{-n}\le CA^{-n}.
\]
By \eqref{eq:un-kernel} and \eqref{eq:un-bounds}, we have
\[
 \left|\frac{v_i(t,x)}{|\mathbb S^n|}-\mathbf1_{\Omega_i}(x)\right|
 \le Ct^{-n}\int_{B_{At}(x)}|\mathbf1_{\Omega_i}(y)-\mathbf1_{\Omega_i}(x)|\,dV_N(y)+CA^{-n}.
\]
At each Lebesgue point $x$ of $\mathbf1_{\Omega_i}$, the first term tends to zero as $t\downarrow0$ for fixed $A$. Hence
\[
 \limsup_{t\downarrow0}\left|\frac{v_i(t,x)}{|\mathbb S^n|}-\mathbf1_{\Omega_i}(x)\right|
 \le CA^{-n}\longrightarrow0\qquad(A\to\infty).
\]
\proofpart{Step 3}{The lower bound at infinity for $k=0$.}
We fix $y\in N$ and set
\[
 u_A(Z)=
 \begin{cases}
 A^{-2n}+nA^{-2n-2}(A^2-R^2),&R\le A,\\
 R^{-2n},&R>A,
 \end{cases}
 \qquad A>0 .
\]
The radial derivative $\partial_R u_A=-2nR/\max\{A,R\}^{2n+2}$ is continuous and nonpositive.
By Laplacian comparison, we have in the sense of distributions
\[
 -\Delta u_A\le-\frac1{R^{2n+1}}\partial_R\!\left(R^{2n+1}\partial_R u_A\right)
 =\frac{2n(2n+2)}{A^{2n+2}}\mathbf1_{B_A(P)} .
\]
Let $s>\max\{A,R\}$. We have $u_A=s^{-2n}$ on $\partial B_s(P)$.
Since $G\ge0$ and $-\Delta_ZG(Z,Q)=\delta_Q$, the weak maximum principle on $B_s(P)$ gives
\[
 u_A(Z)-\frac{2n(2n+2)}{A^{2n+2}}\int_{B_A(P)}G(Z,Q)\,dV(Q)
 \le s^{-2n}\longrightarrow0\qquad(s\to\infty).
\]
For $R>A$ and $Q\in B_A(P)$, $G(Z,\cdot)$ is positive and harmonic on $B_{d(Z,Q)}(Q)$.
By the Cheng--Yau gradient estimate \cite{RicciCY}, we have
\[
 |d_Q\log G(Z,Q)|\le\frac C{d(Z,Q)}\le\frac C{R-A}.
\]
We integrate this inequality along a minimizing geodesic from $P$ to $Q$ and find
\[
 \left|\log\frac{G(Z,Q)}{G(Z,P)}\right|
 \le\frac{C\,d(P,Q)}{R-A}\le\frac{CA}{R-A}.
\]
Thus
\[
 R^{-2n}=u_A(Z)\le 2n(2n+2)\frac{|B_A(P)|}{A^{2n+2}}\,e^{CA/(R-A)}G(Z,P).
\]
By \eqref{eq:asymptotic-volume-ratio}, volume comparison and dominated convergence, we have
\begin{align*}
 \frac{|B_A(P)|}{A^{2n+2}}
 &=\int_{B_1^{\mathbb R^{n+2}}(0)}
 \frac{|B^N_{A\sqrt{1-|\zeta|^2}}(y)|_N}{A^n}\,d\zeta\\
 &\longrightarrow\theta\omega_n\int_{B_1^{\mathbb R^{n+2}}(0)}(1-|\zeta|^2)^{n/2}\,d\zeta
 =\theta\omega_{2n+2}\qquad(A\to\infty).
\end{align*}
We take $A=\sqrt R$. It is trivial to see $A\to\infty$ and $A/(R-A)\to0$ as $R\to\infty$. Hence
\[
 \liminf_{R\to\infty}R^{2n}G(Z,P)
 \ge\frac{1}{2n(2n+2)\theta\omega_{2n+2}}
 =\frac{1}{2n\theta|\mathbb S^{2n+1}|}.
\]
Since $H(t)=t^n$, \eqref{eq:un-end-flat} follows from \eqref{eq:kernel-green-ratio}.
\end{proof}

\noindent\textbf{Cutoff functions.}\enspace
Suppose $k=0$. For all sufficiently large $A$ we construct $\phi\in C_c^\infty(N)$ such that
\[
 0\le\phi\le1,\qquad \phi=1\ \text{on }B_A(x_0),\qquad
 \operatorname{supp}\phi\subset B_{CA}(x_0),\qquad |\Delta_N\phi|\le C/A^2 .
\]
In Step~2 of the proof of Theorem~\ref{thm:ricci-zero}, we use
$|\Delta_N\phi|\le C/A^2$ to bound the last term in \eqref{eq:local-perimeter-identity}.

We fix $\eta\in\mathbb R^{n+2}$ with $|\eta|=A$ and set
\[
 P=(x_0,0),\qquad Z=(x,\eta),\qquad u(x)=A^{2n}G(Z,P).
\]
Since $R^2=d(Z,P)^2=A^2+d_N(x,x_0)^2\ge A^2$, Steps~2 and~3 give
\[
 c\left(\frac A R\right)^{2n}\le u(x)\le C\left(\frac A R\right)^{2n}.
\]
We decrease $c$ and increase $C$ so that $u\ge c$ on $B_A(x_0)$ and $u<c/2$ outside $B_{CA}(x_0)$.
Step~2 and the Cheng--Yau estimate give
\[
 G(\cdot,P)\le CA^{-2n}\ \text{on }B_{A/2}(Z),\qquad
 |dG(\cdot,P)|\le CA^{-2n-1}\ \text{on }B_{A/4}(Z).
\]
Since $L$ is Euclidean, $\partial_{\eta_j}G(\cdot,P)$ is harmonic on $B_{A/4}(Z)$.
The interior gradient estimate gives
\[
 |d\partial_{\eta_j}G(Z,P)|\le\frac CA\sup_{B_{A/4}(Z)}|\partial_{\eta_j}G(\cdot,P)|\le CA^{-2n-2}.
\]
Thus $\Delta_NG=-\Delta_{\mathbb R^{n+2}}G$ gives $A|du|+A^2|\Delta_Nu|\le C$.
We take $\phi=\psi(u)$, where $\psi$ is smooth, $0\le\psi\le1$, $\psi=0$ on $(-\infty,c/2]$ and $\psi=1$ on $[c,\infty)$.
By the chain rule, we have
\[
 |\Delta_N\phi|=\big|\psi''(u)|du|^2+\psi'(u)\Delta_Nu\big|\le C/A^2 .
\]
\subsection{The weighted heat semigroup}\label{app:heat-semigroup}
Let $(M,g,\mu)$ be as in Theorem~\ref{thm:main}. The heat kernel of $L_f$ is smooth and positive \cite[Sections~7.2--7.5 and~8.3]{Gri09}.
By \eqref{eq:weighted-curvature} and \cite[Corollary~3.2.2 and Theorem~3.2.6]{BGL14}, $P_t=e^{tL_f}$ is self-adjoint on $L^2(\mu)$ and $P_t1=1$.
Thus for $h\in L^2(\mu)$ we have
\[
 \int_M P_th\,d\mu=\int_M h\,P_t1\,d\mu=\int_M h\,d\mu .
\]

\noindent\textbf{Comparison principle.}\enspace
Let $w\in C([0,T];L^2(\mu))\cap C((0,T)\times M)$ be smooth on $\{w>0\}$.
If
\[
 w(0)\le0\quad\mu\text{-a.e.},\qquad
 (\partial_t-L_f)w\le0\quad\text{on }\{w>0\},
\]
then $w\le0$ on $(0,T)\times M$.

We fix $0<\varepsilon<t<T$ and $\delta>0$. Let $\chi_R$ be the cutoff function in the proof of Lemma~\ref{thm:parabolic}.
As in \eqref{eq:heat-test}, we multiply the inequality by $\chi_R^2(w-\delta)_+$ and integrate over $(\varepsilon,t)\times M$.
Integration by parts on $M$ and $|d\chi_R|\le R^{-1}$ give
\[
 \|\chi_R(w-\delta)_+(t)\|_2^2
 \le\|w_+(\varepsilon)\|_2^2+\frac2{R^2}\int_\varepsilon^t\|w(r)\|_2^2\,dr .
\]
We let $R\to\infty$ and $\delta\downarrow0$. Since $w(0)\le0$, we have
\[
 \|w_+(t)\|_2\le\|w_+(\varepsilon)\|_2
 \le\|w(\varepsilon)-w(0)\|_2\longrightarrow0\qquad(\varepsilon\downarrow0).
\]
Thus $w\le0$.

\begin{proof}[Proof of \eqref{eq:heat-bv}]
Let $\varphi\in C_c^\infty(M)$ be nonconstant with $0\le\varphi\le1$.
Then $u=P_t\varphi$ satisfies $0<u<1$ for $t>0$.
Under \eqref{eq:weighted-curvature}, the gradient estimate \cite[Corollary~3.2.2 and Theorem~3.3.18]{BGL14} gives
\[
 |du|=|dP_t\varphi|\le e^{-\rho t}P_t|d\varphi| .
\]
By \eqref{eq:chamber-gradient} for $(u,1-u)$, we also have $|du|\le\sqrt\sigma I_\gamma(u)$.
We use $I_\gamma''=-1/I_\gamma$ and $s'=\sqrt\sigma e^{-\rho t}$ to compute
\[
 (\partial_t-L_f)\big(I_\gamma(u)-sP_t|d\varphi|\big)
 =\frac{|du|^2}{I_\gamma(u)}-s'P_t|d\varphi|
 \le\sqrt\sigma\big(|du|-e^{-\rho t}P_t|d\varphi|\big)\le0 .
\]
Since $u\to\varphi$ in $L^2(\mu)$, $I_\gamma\in C([0,1])$ and $s(t)\to0$, we have
\[
 I_\gamma(u)-P_tI_\gamma(\varphi)-sP_t|d\varphi|\longrightarrow0
 \quad\text{in }L^2(\mu)\qquad(t\downarrow0).
\]
We compare with $P_tI_\gamma(\varphi)$ and obtain $I_\gamma(P_t\varphi)\le P_tI_\gamma(\varphi)+sP_t|d\varphi|$, with equality for constant $\varphi$.

Let $E\subset M$ have finite weighted perimeter. The estimate $|d\chi_R|\le R^{-1}$ implies
\[
 |D(\chi_R\mathbf1_E)|_\mu(M)\le\operatorname{Per}_\mu(E)+R^{-1},\qquad
 \|\chi_R\mathbf1_E-\mathbf1_E\|_2^2\le\mu(E\setminus B_R(o))\to0\quad(R\to\infty).
\]
By standard $BV$ approximation in local coordinates \cite[Chapter~3]{AFP00}, we can choose $\varphi_j\in C_c^\infty(M)$ with $0\le\varphi_j\le1$ such that
\[
 \varphi_j\to\mathbf1_E\quad\text{in }L^2(\mu),\qquad
 \int_M|d\varphi_j|\,d\mu\to\operatorname{Per}_\mu(E).
\]

Fix $t>0$ and $0\le h\in C_c^\infty(M)$. By lower semicontinuity for the two nonnegative functions $P_th$ and $\|h\|_\infty-P_th$, we obtain
\[
 \lim_{j\to\infty}\int_M P_th\,|d\varphi_j|\,d\mu
 =\int_M P_th\,d|D\mathbf1_E|_\mu .
\]
Similarly, as $j\to\infty$, we have
\[
 I_\gamma(\varphi_j)\to0,\qquad
 I_\gamma(P_t\varphi_j)\to I_\gamma(P_t\mathbf1_E)
 \quad\text{in }L^1(\mu).
\]
Multiply ingthe inequality for $\varphi_j$ by $h$ and using the self-adjointness of $P_t$, we have
\begin{align*}
 \int_M h I_\gamma(P_t\mathbf1_E)\,d\mu
 &\le\lim_{j\to\infty}\int_M P_th\big(I_\gamma(\varphi_j)+s(t)|d\varphi_j|\big)\,d\mu\\
 &=s(t)\int_M P_th\,d|D\mathbf1_E|_\mu .\qedhere
\end{align*}
\end{proof}
\section{Facet weights, splitting and a minimum principle}\label{app:standard}
\subsection{Faces of the reference cones}
\begin{proof}[Proof of Lemma~\ref{lem:reference-faces}]
We fix $i$. By \eqref{eq:site-gram}, $\langle-2\nu_{ij},\mathbf a_k\rangle=\delta_{jk}$ for $j,k\ne i$.
Thus every $\mathbf x\in W$ has the expansion
\[
 \mathbf x=\sum_{j\ne i}t_j\mathbf a_j,\qquad
 t_j=-2\langle\nu_{ij},\mathbf x\rangle .
\]
By \eqref{eq:reference-cones}, we have
\[
 \begin{aligned}
 C_i&=\{\mathbf x\in W:t_j\ge0\ \forall j\ne i\},\\
 F_{ij}&=C_i\cap\{t_j=0\}\qquad(j\ne i),\\
 F_{ij}\cap C_k&=C_i\cap\{t_j=t_k=0\}\qquad(k\ne i,j).
 \end{aligned}
\]
Hence $C_i$ has nonempty interior and $\bigcap_j C_j=\{0\}$.
These identities give \eqref{eq:triple-faces}. In particular,
\[
 |\partial C_i|=0,\qquad
 \mathcal H^{q-2}(F_{ij}\cap C_k)=0\qquad(k\ne i,j).
\]
The outward unit normal to $C_i$ along $F_{ij}$ is $\nu_{ij}$.

Let $x\in(C_i\oplus W^\perp)\cap\mathbb S^n$.
For $t>0$ and $j\ne i$ we have $\langle\nu_{ij},x-t\mathbf a_i\rangle\le-t/2$. Hence
\[
 \frac{x-t\mathbf a_i}{|x-t\mathbf a_i|}\in\mathcal C_i,\qquad
 \frac{x-t\mathbf a_i}{|x-t\mathbf a_i|}\longrightarrow x\qquad(t\downarrow0).
\]
The reverse inclusion in \eqref{eq:reference-closure} follows by continuity.
\end{proof}

\subsection{Convexity of inverse powers of the facet weights}\label{app:facet-convexity}
We fix $i<j$ and write $\mathbf z=r\nu_{ij}+\mathbf z'$ with $\mathbf z'\perp\nu_{ij}$.
For $t>0$ and $\mathbf z'\in\nu_{ij}^\perp$, we define
\begin{equation}\label{eq:facet-inverse-power}
 b(t,\mathbf z')=\left(c_{n,q-1}\int_{F_{ij}}
 \frac{d\mathcal H^{q-2}(\mathbf x)}{(t^2+|\mathbf x-\mathbf z'|^2)^{(n+q-1)/2}}\right)^{-1/(n+1)} .
\end{equation}
By \eqref{eq:facet-weights}, $a_{ij}(\mathbf z)^{-1/(n+1)}=b(\sqrt{1+r^2},\mathbf z')$.
If $q=2$, then $b(t,0)=c_{n,1}^{-1/(n+1)}t$.
For $q>2$, the convexity of $(t,\mathbf z',\mathbf x)\mapsto\sqrt{t^2+|\mathbf x-\mathbf z'|^2}$ implies that the integrand in \eqref{eq:facet-inverse-power} is $-1/(n+q-1)$-concave.
The facet $F_{ij}$ is convex and has dimension $q-2$. By the Borell--Brascamp--Lieb inequality \cite{Borell75b,BL}, the integral in \eqref{eq:facet-inverse-power} is $-1/(n+1)$-concave, since
\[
 \frac{-1/(n+q-1)}{1-(q-2)/(n+q-1)}=-\frac1{n+1}.
\]
Thus $b$ is convex in $(t,\mathbf z')$.

Differentiating under the integral as in \eqref{eq:fan-density-derivatives}, we can check  $b_t>0$.
For $t=\sqrt{1+r^2}$ we have $d^2t/dr^2=t^{-3}$. Thus the chain rule gives, for $\mathbf v\in W$,
\begin{equation}\label{eq:facet-hessian}
 \begin{aligned}
 \frac{n+2}{n+1}\frac{Da_{ij}[\mathbf v]^2}{a_{ij}}-D^2a_{ij}[\mathbf v,\mathbf v]
 &=(n+1)a_{ij}^{(n+2)/(n+1)}D^2(a_{ij}^{-1/(n+1)})[\mathbf v,\mathbf v]\\
 &\ge(n+1)a_{ij}^{(n+2)/(n+1)}\frac{b_t}{t^3}\langle\mathbf v,\nu_{ij}\rangle^2\ge0 .
 \end{aligned}
\end{equation}
If the left-hand side of \eqref{eq:facet-hessian} vanishes, then $\langle\mathbf v,\nu_{ij}\rangle=0$.

\subsection{A linear system for the derivatives of the facet weights}
Let $\psi$ be either $\rho_{n,q-1}$ or the Gaussian density $\phi_{q-1}$ of Section~\ref{sec:gaussian}.
We define $a_{ij}$ and $J$ by \eqref{eq:facet-weights} with $\psi$ in place of $\rho_{n,q-1}$.

\begin{lemma}\label{lem:facet-matching}
Let $\mathbf z\in W$ and let $Y$ be a symmetric bilinear form on $W$.
There is a unique pair $(\mathsf S,\mathbf w)$ with $\mathsf S:W\to W$ skew-symmetric and $\mathbf w\in W$ such that
\begin{equation}\label{eq:facet-matching}
 Da_{ij}[T\nu_{ij}]=a_{ij}\left<\nu_{ij},\mathbf w\right>
 \quad\forall i<j ,
\end{equation}
with $ T=Y+\mathsf S$.
Moreover,
\begin{align}
 J\mathbf w&=DJ:Y,\\
 \sum_{i<j}\frac{Da_{ij}[T\nu_{ij}]^2}{a_{ij}}
 &=\left<DJ:Y,J^{-1}(DJ:Y)\right>,\label{eq:match-norm}\\
 \sum_{i<j}D^2a_{ij}[T\nu_{ij},T\nu_{ij}]
 &=(D^2J:Y):Y .\label{eq:schw-contractions}
\end{align}
\end{lemma}
\begin{proof}
Suppose that $(\mathsf S,\mathbf w)$ satisfies \eqref{eq:facet-matching}. 
By \eqref{eq:model-jacobian-symmetry}, $DJ$ and $D^2J$ are fully symmetric.
Since $\mathsf S$ is skew-symmetric, \eqref{eq:facet-weights} and \eqref{eq:model-gram-contraction} give
\begin{align*}
 (J\mathbf w)_a&=\sum_{i<j}Da_{ij}[T\nu_{ij}](\nu_{ij})_a
 =\partial_cJ_{ab}T_{cb}=\partial_aJ_{bc}Y_{bc}=(DJ:Y)_a,\\
 \sum_{i<j}D^2a_{ij}[T\nu_{ij},T\nu_{ij}]
 &=\partial_c\partial_eJ_{ab}T_{ca}T_{eb}
 =\partial_c\partial_eJ_{ab}Y_{ca}Y_{eb}=(D^2J:Y):Y .
\end{align*}
By \eqref{eq:fan-j-positive}, $\mathbf w=J^{-1}(DJ:Y)$. Thus
\[
 \sum_{i<j}\frac{Da_{ij}[T\nu_{ij}]^2}{a_{ij}}
 =\sum_{i<j}a_{ij}\langle\nu_{ij},\mathbf w\rangle^2
 =\langle J\mathbf w,\mathbf w\rangle
 =\langle DJ:Y,J^{-1}(DJ:Y)\rangle .
\]

The linear system \eqref{eq:facet-matching} has $\binom q2$ equations
in $\mathsf S_{ab}$ $(a<b)$ and $w_a$.
Since $\binom{q-1}{2}+(q-1)=\binom q2$, it suffices to show that the homogeneous
system has only the trivial solution.
We set $Y=0$. Then $\mathbf w=J^{-1}(DJ:Y)=0$.
If $q=2$, then $\dim W=1$ and $\mathsf S=0$.
For $q\ge3$ we set
\[
 h_{ij}=\langle\mathbf a_j,\mathsf S\mathbf a_i\rangle=-h_{ji},\qquad
 H_{ijk}=h_{ij}+h_{jk}+h_{ki}.
\]
The outward unit conormal to $F_{ij}$ along $F_{ij}\cap C_k$ is $\pi_{\nu_{ij}^\perp}\nu_{ik}/|\pi_{\nu_{ij}^\perp}\nu_{ik}|$.
By \eqref{eq:site-gram}, we have
\[
 \langle\frac{\pi_{\nu_{ij}^\perp}\nu_{ik}}{|\pi_{\nu_{ij}^\perp}\nu_{ik}|},\mathsf S\nu_{ij}\rangle
 =\langle\frac{2\nu_{ik}-\nu_{ij}}{\sqrt3},\mathsf S\nu_{ij}\rangle
 =\frac2{\sqrt3}\langle\nu_{ik},\mathsf S\nu_{ij}\rangle
 =\frac2{\sqrt3}(h_{ij}+h_{jk}+h_{ki})
 =\frac2{\sqrt3}H_{ijk}.
\]
With $T=\mathsf S$ and $\mathbf w=0$, \eqref{eq:facet-matching} and \eqref{eq:density-translation} imply
\[
 0=-Da_{ij}[\mathsf S\nu_{ij}]
 =\int_{F_{ij}}\langle\nabla_{\mathbf x}\psi(\mathbf x-\mathbf z),
 \mathsf S\nu_{ij}\rangle\,d\mathcal H^{q-2}(\mathbf x).
\]
Since $\mathsf S\nu_{ij}\perp\nu_{ij}$, we use the divergence theorem on $F_{ij}\cap B_R(0)$.
By \eqref{eq:fan-density-derivatives}, the integral over $F_{ij}\cap\partial B_R(0)$ is bounded in absolute value by
$CR^{q-3}\sup_{|\mathbf x|=R}\psi(\mathbf x-\mathbf z)=o(1)$ for either density.
We let $R\to\infty$ and use \eqref{eq:triple-faces} to obtain
\[
 0=\frac2{\sqrt3}\sum_{k\ne i,j}H_{ijk}
 \int_{F_{ij}\cap C_k}\psi(\mathbf x-\mathbf z)\,d\mathcal H^{q-3}.
\]
Multiplying by $\sqrt3\,h_{ij}/2$ and summing  over $i<j$,   we have for $i<j<k$
\[
 h_{ij}H_{ijk}+h_{ik}H_{ikj}+h_{jk}H_{jki}
 =(h_{ij}-h_{ik}+h_{jk})H_{ijk}=H_{ijk}^2 .
\]
Thus
\begin{equation}\label{eq:triple-squares}
 0=\sum_{i<j<k}H_{ijk}^2
 \int_{C_i\cap C_j\cap C_k}\psi(\mathbf x-\mathbf z)\,d\mathcal H^{q-3}.
\end{equation}
Since each integral in \eqref{eq:triple-squares} is positive, we  have $0=H_{ijq}=\langle\nu_{jq},\mathsf S\nu_{iq}\rangle$ for $i<j<q$.
Since $(\nu_{iq})_{i<q}$ is a basis of $W$ and $\mathsf S$ is skew-symmetric, it follows $\mathsf S=0$.
\end{proof}

\subsection{The spherical quadratic form}\label{app:fan-positive}
\begin{proof}[Proof of Lemma~\ref{lem:fan-positive}]
We take $T=Y+\mathsf S$ as in Lemma~\ref{lem:facet-matching}.
By \eqref{eq:fan-quadratic}, \eqref{eq:match-norm} and \eqref{eq:schw-contractions}, we have
\begin{equation}
 \begin{aligned}
 \mathcal Q_{\mathbf z}(Y)={}&\sum_{i<j}\Big(\frac{n+2}{n+1}\frac{Da_{ij}[T\nu_{ij}]^2}{a_{ij}}
 -D^2a_{ij}[T\nu_{ij},T\nu_{ij}]\Big)\\
 &+\frac{1}{n+1}\langle DJ:Y,J^{-1}(DJ:Y)\rangle.
 \end{aligned}
\end{equation}
By \eqref{eq:facet-hessian} and $J>0$, we have $\mathcal Q_{\mathbf z}(Y)\ge0$.
Equality requires $Y[\nu_{ij},\nu_{ij}]=\langle T\nu_{ij},\nu_{ij}\rangle=0$ for every $i<j$.
Since $\nu_{iq}-\nu_{jq}=\nu_{ij}$, we have
\begin{equation}\label{eq:match-polar}
 2Y[\nu_{iq},\nu_{jq}]
 =Y[\nu_{iq},\nu_{iq}]+Y[\nu_{jq},\nu_{jq}]-Y[\nu_{ij},\nu_{ij}]=0
 \quad(i<j<q).
\end{equation}
Since $(\nu_{iq})_{i<q}$ is a basis of $W$, we conclude that $Y=0$.
\end{proof}

\subsection{A splitting lemma}
\begin{lemma}\label{lem:coordinate-split}
Let $(M,g)$ be a complete connected Riemannian manifold without boundary and let $\mathbf y:M\to W$ be smooth.
Suppose that for some $\kappa\in\{0,1\}$ we have
\begin{equation}\label{eq:coordinate-split-hypotheses}
 \nabla^2 y_a=\kappa y_a g,\qquad
 \langle\nabla y_a,\nabla y_b\rangle=\delta_{ab}+\kappa y_a y_b.
\end{equation}
Then $F=\mathbf y^{-1}(0)$ is complete and connected.
Let $H(\mathbf w)=\sqrt{1+\kappa|\mathbf w|^2}$. There is a diffeomorphism $\mathcal T:W\times F\to M$ such that
\begin{equation}
 \mathbf y(\mathcal T(\mathbf w,p))=\mathbf w,\qquad
 \mathcal T^*g=|d\mathbf w|^2-dH\otimes dH+H^2g_F .
\end{equation}
\end{lemma}
\begin{proof}
Set $X_a=\nabla y_a-y_a\nabla(\log H\circ\mathbf y)$. By \eqref{eq:coordinate-split-hypotheses}, we have
\[
 \langle\nabla(\log H\circ\mathbf y),\nabla y_b\rangle
 =\frac{\kappa}{H(\mathbf y)^2}\sum_c y_c(\delta_{bc}+\kappa y_by_c)=\kappa y_b .
\]
It follows that
\[
 X_a y_b=\delta_{ab},\qquad
 \langle X_a,X_b\rangle=\delta_{ab}-\frac{\kappa y_a y_b}{H(\mathbf y)^2},\qquad
 X_a=\sum_c\langle X_a,X_c\rangle\nabla y_c .
\]
By \eqref{eq:coordinate-split-hypotheses}, $[\nabla y_a,\nabla y_b]=\kappa(y_b\nabla y_a-y_a\nabla y_b)$.
Thus
\[
 [X_a,X_b]\in\operatorname{span}\{\nabla y_c:1\le c\le q-1\},\qquad
 \langle[X_a,X_b],\nabla y_c\rangle=X_a(X_b y_c)-X_b(X_a y_c)=0.
\]
Hence $[X_a,X_b]=0$.

For each $\mathbf w\in W$, the vector field $\sum_a w_aX_a$ generates a flow $\tau_{t\mathbf w}$.
Since $M$ is complete and $|\sum_a w_aX_a|\le|\mathbf w|$, the flow exists for all $t\in\mathbb R$.
By $[X_a,X_b]=0$ and $X_a y_b=\delta_{ab}$, we have
\[
 \tau_{\mathbf w}\circ\tau_{\mathbf z}=\tau_{\mathbf w+\mathbf z},\qquad
 d\mathbf y\big(\textstyle\sum_a w_aX_a\big)=\mathbf w,\qquad
 \mathbf y(\tau_{t\mathbf w}x)=\mathbf y(x)+t\mathbf w .
\]
Thus $\mathbf y$ is a submersion and $\tau_{-\mathbf y(x)}x\in F$ for every $x\in M$.
Since $F=\mathbf y^{-1}(0)$ is closed in $M$, the induced metric $g_F$ is complete.
For $\mathbf w\in W$ and $p\in F$ we have
\[
 x=\tau_{\mathbf w}p
 \quad\Longleftrightarrow\quad
 \mathbf w=\mathbf y(x)\quad\text{and}\quad p=\tau_{-\mathbf y(x)}x .
\]
Thus $\mathcal T(\mathbf w,p)=\tau_{\mathbf w}p$ defines a diffeomorphism $W\times F\to M$.
In particular, $F$ is connected.

We extend a vector field $V$ on $F$ to $M$ by
\[
 V(\mathcal T(\mathbf w,p))=(d\tau_{\mathbf w})_p V(p),\qquad
 (\mathbf w,p)\in W\times F.
\]
Then $[X_a,V]=0$ and $Vy_b=0$.
On $\mathbf y^{-1}(\mathbf w)$ we have
\[
 \nabla_{X_a}V=\nabla_VX_a=\frac{\kappa w_a}{H(\mathbf w)^2}V,\qquad
 X_a(|V|^2)=2\langle\nabla_{X_a}V,V\rangle=\frac{2\kappa w_a}{H(\mathbf w)^2}|V|^2 .
\]
Since $X_a(H^2\circ\mathbf y)=2\kappa y_a$ and $H(\mathbf0)=1$, we obtain
\[
 X_a\left(\frac{|V|^2}{H^2\circ\mathbf y}\right)=0,\qquad
 |d\tau_{\mathbf w}(V)|_g^2=H(\mathbf w)^2|V|_{g_F}^2\qquad(V\in TF).
\]
The vectors $\mathcal T_*\partial_{w_a}=X_a$ are normal to the fibers. Hence
\[
 \mathcal T^*g=|d\mathbf w|^2-dH\otimes dH+H^2g_F .\qedhere
\]
\end{proof}

\begin{proof}[Proof of Lemma~\ref{lem:schwarz-splitting}]
We take $\kappa=1$ and $\mathbf y=\widehat v$ in Lemma~\ref{lem:coordinate-split}.
The splitting is a special case of the hyperbolic Obata rigidity of Wu and Ye
\cite[Theorem~5.6]{WY} (and of \cite[Theorem~5.4]{WY} when $q=n+2$). Here we give a direct proof. By \eqref{eq:model-volume-map}, we have
\[
 H=\sqrt{1+|\mathbf y|^2}=\cosh d_{\mathbb H}(o,p(\mathbf y)),\qquad
 p^*g_{\mathbb H}=|d\mathbf y|^2-dH\otimes dH .
\]
We obtain \eqref{eq:schwarz-warped-model} with $\ell=\dim F=n+2-q$. If $\ell=0$, then $F$ is a point. Since $H\ge1$, we have
\begin{equation}\label{eq:warped-B35}
 g=g_{\mathbb H}+H^2g_F\ge g_{\mathbb H}+g_F .
\end{equation}
Thus $g$ is complete.
By \eqref{eq:tangent-lorentz-pairing} and \eqref{eq:lorentz-linear-hessian}, we have
\[
 \nabla_{\mathbb H}^2H=Hg_{\mathbb H},\qquad |dH|^2=H^2-1,\qquad
 \langle dH,dy_a\rangle=Hy_a .
\]
The standard formulas for a warped product give
\[
 \langle dy_a,dy_b\rangle_g=\delta_{ab}+y_a y_b,\qquad
 \Delta_g y_a=(q-1)y_a+\ell H^{-1}\langle dH,dy_a\rangle=(n+1)y_a .
\]
If $\ell>0$, the Ricci curvature formula \cite[Lemma~7.4]{BO} gives
\begin{equation}\label{eq:warped-B38}
 \begin{aligned}
 {\rm Ric}_g+ng
 &={\rm Ric}_F+[nH^2-H\Delta_{\mathbb H}H-(\ell-1)|dH|^2]g_F\\
 &={\rm Ric}_F+(n+1-q)g_F .
 \end{aligned}
\end{equation}
Thus $\mathrm{Ric}_g\ge-ng$ if and only if $\mathrm{Ric}_F\ge-(n+1-q)g_F$ for $q\le n+1$.
\end{proof}

\subsection{A miaximum principle}
\begin{lemma}\label{lem:schwarz-sign}
Let $M$ be a complete Riemannian manifold without boundary whose Ricci curvature is bounded below.
If $u\in C^2(M)$ satisfies $\Delta u\ge cu^2$ on $\{u>0\}$ for some
$c>0$, then $u\le0$.
\end{lemma}
\begin{proof}
Suppose that $\sup_M u>0$. We define $\psi\in C^2(M)$ by
\[
 \psi=\begin{cases}
 (1+u)^{-1/2},&u>0,\\
 1-u/2+3u^2/8,&u\le0 .
 \end{cases}
\]
Then $0\le\inf_M\psi<1$. The Omori--Yau minimum principle \cite{Omori67,Yau75} gives a sequence $x_j$ with
\[
 \psi(x_j)\to\inf_M\psi,\qquad |d\psi|(x_j)\to0,\qquad \Delta\psi(x_j)\ge-1/j .
\]
Since $\inf_M\psi<1$, we have $\psi(x_j)<1$ and hence $u(x_j)>0$ for large $j$. At $x_j$ we obtain
\[
 -\frac1j\le\psi\Delta\psi
 =3|d\psi|^2-\frac{\Delta u}{2(1+u)^2}
 \le3|d\psi|^2-\frac c2(1-\psi^2)^2 .
\]
We let $j\to\infty$ and obtain the contradiction
\[
 0\le-\frac c2\big(1-(\inf_M\psi)^2\big)^2<0 .\qedhere
\]
\end{proof}


\begin{thebibliography}{LWXZ26}
\setlength{\itemsep}{1pt}
\bibitem[AFM]{AFM20}
V.~Agostiniani, M.~Fogagnolo and L.~Mazzieri, \emph{Sharp geometric
  inequalities for closed hypersurfaces in manifolds with nonnegative Ricci
  curvature}. Invent. Math. \textbf{222} (2020), 1033--1101.
\bibitem[AFP00]{AFP00}
L.~Ambrosio, N.~Fusco and D.~Pallara, \emph{Functions of bounded variation and
  free discontinuity problems}. Oxford University Press, 2000.
\bibitem[APPS]{APPS24}
G.~Antonelli, E.~Pasqualetto, M.~Pozzetta and D.~Semola, \emph{Asymptotic
  isoperimetry on non collapsed spaces with lower Ricci bounds}. Math. Ann.
  \textbf{389} (2024), 1677--1730.
\bibitem[AX]{AX}
B.~Andrews and C.~Xiong, \emph{Gradient estimates via two-point functions for
  elliptic equations on manifolds}. Adv. Math. \textbf{349} (2019), 1151--1197.
\bibitem[Ba]{Bayle}
V.~Bayle, \emph{Propri\'et\'es de concavit\'e du profil isop\'erim\'etrique et
  applications}. Th\`ese de doctorat, Universit\'e Grenoble~I, 2003.
\bibitem[BGL14]{BGL14}
D.~Bakry, I.~Gentil and M.~Ledoux, \emph{Analysis and geometry of Markov
  diffusion operators}. Grundlehren Math. Wiss.~348, Springer, Cham, 2014.
\bibitem[BK23]{BK}
Z.~M.~Balogh and A.~Krist\'aly, \emph{Sharp isoperimetric and Sobolev
  inequalities in spaces with nonnegative Ricci curvature}. Math. Ann.
  \textbf{385} (2023), 1747--1773.
\bibitem[BL76]{BL}
H.~J.~Brascamp and E.~H.~Lieb, \emph{On extensions of the Brunn--Minkowski and
  Pr\'ekopa--Leindler theorems, including inequalities for log concave
  functions, and with an application to the diffusion equation}.
  \href{https://doi.org/10.1016/0022-1236(76)90004-5}{J. Funct. Anal.
  \textbf{22} (1976), 366--389.}
\bibitem[BL96]{BL96}
D.~Bakry and M.~Ledoux, \emph{L\'evy--Gromov's isoperimetric inequality for an
  infinite dimensional diffusion generator}. Invent. Math. \textbf{123} (1996),
  259--281.
\bibitem[BO]{BO}
R.~L.~Bishop and B.~O'Neill, \emph{Manifolds of negative curvature}.
  \href{https://doi.org/10.1090/S0002-9947-1969-0251664-4}{Trans. Amer. Math.
  Soc. \textbf{145} (1969), 1--49.}
\bibitem[Bor2]{Borell75}
C.~Borell, \emph{The Brunn--Minkowski inequality in Gauss space}. Invent. Math.
  \textbf{30} (1975), 207--216.
\bibitem[Bor75]{Borell75b}
C.~Borell, \emph{Convex set functions in $d$-space}. Period. Math. Hungar.
  \textbf{6} (1975), 111--136.
\bibitem[Bre23]{Brendle}
S.~Brendle, \emph{Sobolev inequalities in manifolds with nonnegative
  curvature}. Comm. Pure Appl. Math. \textbf{76} (2023), 2192--2218.
\bibitem[Bu]{Burgeth}
B.~Burgeth, \emph{A Schwarz lemma for harmonic and hyperbolic-harmonic
  functions in higher dimensions}. Manuscripta Math. \textbf{77} (1992),
  283--291.
\bibitem[Che]{Cheng75}
S.-Y.~Cheng, \emph{Eigenvalue comparison theorems and its geometric
  applications}. Math. Z. \textbf{143} (1975), 289--297.
\bibitem[CK]{CK01}
E.~A.~Carlen and C.~Kerce, \emph{On the cases of equality in Bobkov's
  inequality and Gaussian rearrangement}. Calc. Var. Partial Differential
  Equations \textbf{13} (2001), 1--18.
\bibitem[CM]{CM17}
F.~Cavalletti and A.~Mondino, \emph{Sharp and rigid isoperimetric inequalities
  in metric-measure spaces with lower Ricci curvature bounds}. Invent. Math.
  \textbf{208} (2017), 803--849.
\bibitem[CMa]{CMan}
F.~Cavalletti and D.~Manini, \emph{Rigidities of isoperimetric inequality under
  nonnegative Ricci curvature}. J. Eur. Math. Soc. \textbf{28} (2026),
  3235--3294.
\bibitem[Co]{Colonna}
F.~Colonna, \emph{The Bloch constant of bounded harmonic mappings}. Indiana
  Univ. Math. J. \textbf{38} (1989), 829--840.
\bibitem[CY]{RicciCY}
S.-Y.~Cheng and S.-T.~Yau, \emph{Differential equations on Riemannian manifolds
  and their geometric applications}.
  \href{https://doi.org/10.1002/cpa.3160280303}{Comm. Pure Appl. Math.
  \textbf{28} (1975), 333--354.}
\bibitem[Dod83]{Dodziuk}
J.~Dodziuk, \emph{Maximum principle for parabolic inequalities and the heat
  flow on open manifolds}. Indiana Univ. Math. J. \textbf{32} (1983), 703--716.
\bibitem[FM]{FM22}
M.~Fogagnolo and L.~Mazzieri, \emph{Minimising hulls, $p$-capacity and
  isoperimetric inequality on complete Riemannian manifolds}. J. Funct. Anal.
  \textbf{283} (2022), Paper No.~109638.
\bibitem[GIP]{GIP}
S.~I.~Goldberg, T.~Ishihara and N.~C.~Petridis, \emph{Mappings of bounded
  dilatation of Riemannian manifolds}. J. Differential Geom. \textbf{10}
  (1975), 619--630.
\bibitem[Gri09]{Gri09}
A.~Grigor'yan, \emph{Heat kernel and analysis on manifolds}. AMS/IP Studies in
  Advanced Mathematics~47, Amer. Math. Soc., 2009.
\bibitem[Gro80]{Gromov}
M.~Gromov, \emph{Paul L\'evy's isoperimetric inequality}. Preprint, IHES, 1980.
  Reprinted as Appendix~C in \emph{Metric structures for Riemannian and
  non-Riemannian spaces}, Progr. Math.~152, Birkh\"auser, Boston, 1999.
\bibitem[HC]{HChen}
H.~Chen, \emph{The Schwarz--Pick lemma and Julia lemma for real planar harmonic
  mappings}. Sci. China Math. \textbf{56} (2013), 2327--2334.
\bibitem[He]{Heinz}
E.~Heinz, \emph{On one-to-one harmonic mappings}. Pacific J. Math. \textbf{9}
  (1959), 101--105.
\bibitem[KMM]{KMM}
A.~Khalfallah, M.~Mateljevi\'c and M.~Mhamdi, \emph{Some properties of mappings
  admitting general Poisson representations}. Mediterr. J. Math. \textbf{18}
  (2021), Paper No.~193.
\bibitem[KMP]{KPM}
A.~Khalfallah, M.~Mateljevi\'c and B.~Purti\'c, \emph{Schwarz--Pick lemma for
  harmonic and hyperbolic harmonic functions}. Results Math. \textbf{77}
  (2022), Paper No.~167.
\bibitem[KV]{KV}
D.~Kalaj and M.~Vuorinen, \emph{On harmonic functions and the Schwarz lemma}.
  Proc. Amer. Math. Soc. \textbf{140} (2012), 161--165.
\bibitem[Lev51]{Levy}
P.~L\'evy, \emph{Probl\`emes concrets d'analyse fonctionnelle}.
  Gauthier-Villars, Paris, 1951.
\bibitem[Lic58]{Lichnerowicz}
A.~Lichnerowicz, \emph{G\'eom\'etrie des groupes de transformations}. Travaux
  et Recherches Math\'ematiques~III, Dunod, Paris, 1958.
\bibitem[LW]{LiWang}
P.~Li and J.~Wang, \emph{Complete manifolds with positive spectrum, II}. J.
  Differential Geom. \textbf{62} (2002), 143--162.
\bibitem[LWXZ26]{MB}
C.~Lu, G.~Wang, C.~Xia and X.~Zhang, \emph{Spherical and Euclidean multi-bubble
  problem: critical case}. Preprint, 2026.
  \href{https://arxiv.org/abs/2612.11573v1}{arXiv:2612.11573v1}.
\bibitem[Mi1]{MilmanJEMS}
E.~Milman, \emph{Sharp isoperimetric inequalities and model spaces for the
  curvature-dimension-diameter condition}. J. Eur. Math. Soc. \textbf{17}
  (2015), 1041--1078.
\bibitem[MN22]{MNG}
E.~Milman and J.~Neeman, \emph{The Gaussian double-bubble and multi-bubble
  conjectures}. Ann. of Math. (2) \textbf{195} (2022), 89--206.
\bibitem[MN25]{MN}
E.~Milman and J.~Neeman, \emph{The structure of isoperimetric bubbles on
  $\mathbb R^n$ and $\mathbb S^n$}. Acta Math. \textbf{234} (2025), 71--188.
  \href{https://arxiv.org/abs/2205.09102v4}{arXiv:2205.09102v4}.
\bibitem[Mon]{Montesinos}
A.~Montesinos~Amilibia, \emph{Existence and uniqueness of standard bubble
  clusters of given volumes in $\mathbb R^N$}. Asian J. Math. \textbf{5}
  (2001), 25--31.
\bibitem[Oba62]{RicciObata}
M.~Obata, \emph{Certain conditions for a Riemannian manifold to be isometric
  with a sphere}. \href{https://doi.org/10.2969/jmsj/01430333}{J. Math. Soc.
  Japan \textbf{14} (1962), 333--340.}
\bibitem[Om]{Omori67}
H.~Omori, \emph{Isometric immersions of Riemannian manifolds}. J. Math. Soc.
  Japan \textbf{19} (1967), 205--214.
\bibitem[Pre73]{Pre73}
A.~Pr\'ekopa, \emph{On logarithmic concave measures and functions}. Acta Sci.
  Math. (Szeged) \textbf{34} (1973), 335--343.
\bibitem[Ro]{Royden}
H.~L.~Royden, \emph{The Ahlfors--Schwarz lemma in several complex variables}.
  Comment. Math. Helv. \textbf{55} (1980), 547--558.
\bibitem[Sch43]{Schmidt43}
E.~Schmidt, \emph{Beweis der isoperimetrischen Eigenschaft der Kugel im
  hyperbolischen und sph\"arischen Raum jeder Dimensionenzahl}. Math. Z.
  \href{https://doi.org/10.1007/BF01174192}{\textbf{49} (1943/44), 1--109.}
\bibitem[Sh]{Shen}
C.-L.~Shen, \emph{A generalization of the Schwarz--Ahlfors lemma to the theory
  of harmonic maps}. J. Reine Angew. Math. \textbf{348} (1984), 23--33.
\bibitem[SM]{SM}
J.~M.~Sullivan and F.~Morgan, \emph{Open problems in soap bubble geometry}.
  Internat. J. Math. \textbf{7} (1996), 833--842.
\bibitem[ST]{ST}
V.~N.~Sudakov and B.~S.~Tsirel'son, \emph{Extremal properties of half-spaces
  for spherically invariant measures}. Zap. Nau\v{c}n. Sem. Leningrad. Otdel.
  Mat. Inst. Steklov. (LOMI) \textbf{41} (1974), 14--24. J. Soviet Math.
  \textbf{9} (1978), 9--18.
\bibitem[Tas65]{Tashiro}
Y.~Tashiro, \emph{Complete Riemannian manifolds and some vector fields}.
  \href{https://doi.org/10.1090/S0002-9947-1965-0174022-6}{Trans. Amer. Math.
  Soc. \textbf{117} (1965), 251--275.}
\bibitem[Wan26a]{Wang1}
Z.~Wang, \emph{Noncritical multi-bubbles and hyperbolic double bubbles}.
  \href{https://arxiv.org/abs/2611.00252}{Preprint arXiv:2611.00252}, 2026.
\bibitem[Wan26b]{Wang2}
Z.~Wang, \emph{Sullivan's multi-bubble isoperimetric conjecture and its
  spherical analogue}. Preprint, 2026.
  \href{https://arxiv.org/abs/2612.10723}{arXiv:2612.10723}.
\bibitem[WY14]{WY}
G.~Wu and R.~Ye, \emph{A note on Obata's rigidity theorem}.
  \href{https://doi.org/10.1007/s40304-014-0038-6}{Commun. Math. Stat.
  \textbf{2} (2014), 231--252.}
\bibitem[Xu26]{Xu}
Z.-F.~Xu, \emph{The critical case of the spherical and Euclidean multi-bubble
  inequalities}. Preprint, 2026.
  \href{https://arxiv.org/abs/2612.13811}{arXiv:2612.13811}.
\bibitem[Y3]{Yau75}
S.-T.~Yau, \emph{Harmonic functions on complete Riemannian manifolds}. Comm.
  Pure Appl. Math. \textbf{28} (1975), 201--228.
\bibitem[Yau78a]{Yau}
S.-T.~Yau, \emph{A general Schwarz lemma for K\"ahler manifolds}.
  \href{https://doi.org/10.2307/2373880}{Amer. J. Math. \textbf{100} (1978),
  197--203.}
\bibitem[Yau78b]{YauHeat}
S.-T.~Yau, \emph{On the heat kernel of a complete Riemannian manifold}. J.
  Math. Pures Appl. (9) \textbf{57} (1978), 191--201.
\end{thebibliography}
\end{document}